\documentclass[a4paper,11pt]{amsart}

\usepackage[T1]{fontenc}
\usepackage{lmodern}
\usepackage{amsmath}
\usepackage{amssymb}
\usepackage{amsthm}
\usepackage{mathrsfs}
\usepackage[a4paper,margin=2.5cm]{geometry}
\usepackage[foot]{amsaddr}
\usepackage{enumitem}
\usepackage{cite}
\usepackage{hyperref}

\theoremstyle{plain}
\newtheorem{thm}{Theorem}[section]
\newtheorem{lem}[thm]{Lemma}
\newtheorem{prop}[thm]{Proposition}
\newtheorem{cor}[thm]{Corollary}
\theoremstyle{definition}
\newtheorem{defn}[thm]{Definition}
\newtheorem{example}[thm]{Example}
\theoremstyle{remark}
\newtheorem{rem}[thm]{Remark}

\numberwithin{equation}{section}

\newcommand{\R}{\mathbb{R}}
\newcommand{\N}{\mathbb{N}}
\newcommand{\eps}{\varepsilon}
\newcommand{\vp}{\varphi}
\newcommand{\Leb}{\mathscr{L}^n}
\newcommand{\Haus}{\mathscr{H}^{n-1}}
\newcommand{\RNn}{\R^{N\times n}}
\newcommand{\cOmega}{\overline{\Omega}}
\newcommand{\BV}{\mathrm{BV}}
\newcommand{\M}{\mathcal{M}}
\newcommand{\bc}{\mathrm{b}}
\newcommand{\Dir}{\mathrm{D}}
\newcommand{\Neu}{\mathrm{N}}
\newcommand{\Tr}{\operatorname{Tr}}

\renewcommand{\div}{\operatorname{div}}
\newcommand{\wsto}{\overset{\ast}{\rightharpoonup}}
\newcommand{\weakto}{\rightharpoonup}
\newcommand{\hvp}{\hat{\vp}}
\newcommand{\mol}[2]{[\![#1]\!]_{#2}}

\newcommand{\Lip}{\mathrm{Lip}}
\newcommand{\cI}{\mathcal I}

\begin{document}

\title[Variational convergence with linear and $(p,q)$-growth]{Variational convergence of parabolic problems with linear and $(p,q)$-growth}

\author[J. M. T\"olle]{Jonas M. T\"olle}

\address{Aalto University\\
Department of Mathematics and Systems Analysis\\
PO Box 11100 (Otakaari 1, Espoo)\\
00076 Aalto\\
Finland}

\email{jonas.tolle@aalto.fi}

\subjclass[2020]{Primary 49J45; Secondary 26B30, 35B35, 35K65, 35K67, 35K92, 47H05, 47J35, 49J40}

\keywords{Mosco convergence, linear growth functional, $(p,q)$-growth, functions of bounded variation, relaxation, Lavrentiev phenomenon, gradient flow, variational solution, stability}

\begin{abstract}
Let $\varphi_k(x,z)$ be convex integrands with $(p_k,q_k)$-growth, where $p_k=q_k=1$ or $1<p_k\leq q_k\leq Q$, such that $p_k\to p\in[1,\infty)$ and $\varphi_k\to\varphi$ pointwise almost everywhere. For homogeneous Dirichlet and Neumann boundary conditions, we prove Mosco convergence of the associated energies in $L^1$ and in $L^2$ under two conditions. The first is needed only for $p=1$, where $\varphi$ is assumed to have linear growth: the recession function of $\varphi$ is an asymptotic lower bound for $\varphi_k$. The second is the density in energy of Lipschitz maps for the limit, which excludes the Lavrentiev phenomenon. It holds for linear growth, for standard growth, for autonomous integrands on domains which are star-shaped with respect to a ball, and for double phase integrands $|z|^p+a(x)|z|^q$ with $1<p\leq q\leq p+\alpha\max\{1,p/n\}$ and $0\leq a\in C^{0,\alpha}$. As a consequence, the solutions of the $L^2$-gradient flows converge uniformly in time. For double phase flows, the perturbed weights need only be uniformly bounded and converge almost everywhere.
\end{abstract}

\maketitle

{\footnotesize\tableofcontents}

\section{Introduction}

\subsection{Setting}
Let $\Omega\subset\R^n$ be a bounded Lipschitz domain, let $N\in\N$, and let $\vp\colon\Omega\times\RNn\to\R$ be a Borel function which is convex in its second variable and satisfies the growth bounds
\begin{equation}\label{eq:intro-growth}
\nu|z|^p-\psi(x)\leq\vp(x,z)\leq\psi(x)+L|z|^q,\qquad1\leq p\leq q<\infty\,,
\end{equation}
where $\nu>0$, $L\geq0$ and $0\leq\psi\in L^1(\Omega)$. The precise hypotheses are stated in Section~\ref{sec:functionals}; for Dirichlet conditions they admit an additional linear term in the lower bound. We study the $L^2$-gradient flow of the energy $\int_\Omega\vp(x,\nabla u)\,dx$,
\begin{equation}\label{eq:intro}
\partial_t u-\div D_z\vp(x,\nabla u)=g\quad\text{in }\Omega\times(0,T),\qquad u(\cdot,0)=u_0\quad\text{in }\Omega\,,
\end{equation}
with homogeneous Dirichlet or Neumann boundary conditions. Our question is whether the solutions depend continuously on the integrand: if $\vp_k\to\vp$, possibly with growth exponents which change with $k$, do the solutions for $\vp_k$ converge to the solution for $\vp$? Three model cases are:
\begin{itemize}
\item the parabolic $p$-Laplace equation $\partial_tu-\div(|\nabla u|^{p-2}\nabla u)=g$, for $\vp(z)=\frac1p|z|^p$;
\item the total variation flow~\cite{ABCM01a,ABCM01b,ACM04,BCN02}, for $\vp(z)=|z|$;
\item the time-dependent minimal surface equation~\cite{LT78,HZ94,SS11}, for $\vp(z)=\sqrt{1+|z|^2}$.
\end{itemize}

\subsection{Solutions and relaxation}
Since $\vp(x,\cdot)$ need not be differentiable, problem~\eqref{eq:intro} is understood through its energy $\Phi$, which equals $\int_\Omega\vp(x,\nabla u)\,dx$ on Sobolev maps satisfying the boundary condition and is extended to $L^2(\Omega;\R^N)$ in Section~\ref{sec:functionals}. In the sense of Brezis~\cite{Bre73}, problem~\eqref{eq:intro} is the evolution equation
\begin{equation*}
\partial_tu+\partial\Phi(u)\ni g\quad\text{in }L^2(\Omega;\R^N)\,,
\end{equation*}
where $\partial\Phi$ is the subdifferential of $\Phi$. Equivalently (Proposition~\ref{prop:identification}), $u$ is a \emph{variational solution} in the sense of Lichnewsky and Temam~\cite{LT78}, see also~\cite{BDM13,BDM14,BDM15,BDS16,BDSS19,Sch19,KS22,Sin16}: for every comparison map $z\in W^{1,1}(0,T;L^2(\Omega;\R^N))$ with $\Phi\circ z\in L^1(0,T)$ and for a.e.\ $\tau\in(0,T)$,
\begin{equation*}
\frac12\|u(\tau)-z(\tau)\|^2+\int_0^\tau\Phi(u)\,dt\leq\frac12\|u_0-z(0)\|^2+\int_0^\tau\Phi(z)\,dt+\int_0^\tau\big(g-\partial_tz,u-z\big)\,dt\,,
\end{equation*}
where $\|\cdot\|$ and $(\cdot,\cdot)$ denote the norm and the inner product of $L^2(\Omega;\R^N)$. This variational inequality is obtained formally by testing~\eqref{eq:intro} with $u-z$ and using the convexity of $\Phi$. It involves only the values of $\Phi$, not its subdifferential, and this makes it convenient for passing to limits.

Two features of the growth bounds~\eqref{eq:intro-growth} need care.

\emph{Linear growth.} If $p=q=1$, bounded sequences in $W^{1,1}$ converge, after passing to a subsequence, only to functions of bounded variation, which may have jumps. The energy is therefore replaced by its relaxation, the lower semicontinuous envelope with respect to $L^1$-convergence~\cite{GS64,GMS79,DT84,Anz86,FM93,Bil03,KR10b,BS15}. Under the regularity condition (R) of Section~\ref{sec:functionals}, it reads, for Neumann conditions,
\begin{equation*}
\Phi(u)=\int_\Omega\vp(x,\nabla u)\,dx+\int_\Omega\vp^\infty\Big(x,\frac{dD^su}{d|D^su|}\Big)\,d|D^su|\qquad\text{for }u\in\BV(\Omega;\R^N)\,,
\end{equation*}
where $Du=\nabla u\,\Leb+D^su$ is the decomposition of the derivative into its absolutely continuous and its singular part, and $\vp^\infty(x,z)=\lim_{t\to\infty}\vp(x,tz)/t$ is the recession function, extended continuously to $x\in\partial\Omega$, which determines the cost of the singular part, such as jumps. For Dirichlet conditions, the boundary values need not be attained, and the jump from $\Tr u$ to $0$ across $\partial\Omega$ is charged by the additional term $\int_{\partial\Omega}\vp^\infty(x,-\Tr u\otimes\nu_\Omega)\,d\Haus$. For $\vp(z)=|z|$, the energy is the total variation $|Du|(\Omega)$, plus $\int_{\partial\Omega}|\Tr u|\,d\Haus$ for Dirichlet conditions.

\emph{$(p,q)$-growth.} If $1<p<q$, maps with finite energy need not be approximable by smooth maps with convergent energies; even the infimum of a variational problem over smooth maps can be strictly larger than the infimum over Sobolev maps. This is the Lavrentiev phenomenon~\cite{Mar86,Zhi87,ELM04,BDS20}. It can occur, for instance, for double phase integrands $|z|^p+a(x)|z|^q$ whose weight $a\geq0$ is not regular enough compared with $q-p$ (Remark~\ref{rem:Dgeneral}).

\subsection{Perturbed integrands}
Stability with respect to $\vp$ is natural because integrands are often known only approximately or are replaced by approximations.

One source of such problems is image restoration. Rudin, Osher and Fatemi~\cite{ROF92} restore an image $f$ corrupted by noise as the minimizer of
\begin{equation}\label{eq:ROF}
u\mapsto\Phi(u)+\frac1{2\lambda}\|u-f\|^2_{L^2(\Omega;\R^N)}\,,
\end{equation}
where $\Phi$ is the total variation and $\lambda>0$ is a parameter, see also~\cite{CL97}. The total variation is used as the regularization term because it preserves edges: a jump of $u$ costs no more than a smooth transition of the same height, so that edges of $f$ can be kept as discontinuities of the restored image~\cite{SC03}. A quadratic term such as $\int_\Omega|\nabla u|^2\,dx$, in contrast, is infinite for functions with jumps and blurs edges. The minimizers of~\eqref{eq:ROF} are also the implicit time steps of the total variation flow with step size $\lambda$ and previous iterate $f$, and the flow itself is used in image restoration as well. In practice, the flow and the problems~\eqref{eq:ROF} are used with spatially varying weights $a(x)|z|$, which are computed approximately from local statistics~\cite{DHR11} or by bilevel optimization~\cite{KP13,DSV16,HR17,HRWL17,CDS17}; see~\cite{CCCNP10,CP16,SWBMW04,BC98} for background.

The following perturbations are covered by our results (Example~\ref{ex:appl}).
\begin{itemize}
\item \emph{Weights.} Our results give the continuous dependence of the restored images and of the flows on weights $a_k,a\in C(\cOmega)$ which are bounded and bounded away from zero, uniformly in $k$, provided that
\begin{equation*}
a_k\to a\ \text{ a.e.}\qquad\text{and}\qquad\sup_\Omega(a-a_k)^+\to0\,.
\end{equation*}
The second, one-sided condition cannot be dropped: thin dips of the weights next to an edge can change the limit problem (Example~\ref{ex:counter}). For weighted energies $a_k(x)|z|^p$ with $p>1$, Borel measurable weights with values in a fixed interval $[1,\Lambda]$ and $a_k\to a$ a.e.\ suffice (Example~\ref{ex:appl}\,(f)).
\item \emph{Regularization.} The total variation is regularized by $\sqrt{\delta^2+|z|^2}$ or by Huber functions~\cite{AV94,VO96,HS06}, and its flow is approximated by the corresponding flows~\cite{FP03,FvOP05}, see~\cite{BNS14} for discretizations without regularization.
\item \emph{Superlinear approximation.} Flows with linear growth are approximated by flows with $p$-growth as $p\downarrow1$, for instance with $\frac1p|z|^p\to|z|$ or $f^p\to f$ for $f$ of linear growth~\cite{Toe26,BDSS19,Sch19,GK19,Mey26}.
\item \emph{Minimal surfaces.} The area integrand may be perturbed or weighted. For $N=1$, $\int_\Omega a(x)\sqrt{1+|\nabla u|^2}\,dx$ is the area of the graph of $u$ in the metric $a(x)^{2/n}(|dx|^2+dt^2)$, and for Dirichlet conditions solutions need not attain their boundary values~\cite{Giu84,ABCM01a}.
\end{itemize}
In the cases with linear growth, the limit is the relaxed functional, including its jump part and, for Dirichlet conditions, its boundary term.

\subsection{Main result}
We prove convergence of the energies in the sense of Mosco~\cite{Mos69}. Recall that functionals $\Phi_k$ converge to $\Phi$ in the sense of Mosco in a Banach space $X$ if two bounds hold:
\begin{itemize}
\item \emph{lower bound:} $\Phi(u)\leq\liminf_k\Phi_k(u_k)$ whenever $u_k\weakto u$ weakly in $X$;
\item \emph{upper bound:} every $u\in X$ is the strong limit of some $u_k$ with $\limsup_k\Phi_k(u_k)\leq\Phi(u)$.
\end{itemize}
By a theorem of Attouch~\cite{Att78,Att84}, Mosco convergence in a Hilbert space of convex, lower semicontinuous and proper functionals implies the convergence of their gradient flows, for convergent initial data and right-hand sides. This is why we work with Mosco convergence in $L^2$.

Our main result, Theorem~\ref{thm:mosco}, concerns integrands $\vp_k$ with $(p_k,q_k)$-growth, uniformly in $k$: they satisfy~\eqref{eq:intro-growth} with $p_k\leq q_k$ in place of $p\leq q$ and with the same $\nu$, $L$ and $\psi$, where
\begin{equation*}
1\leq p_k\leq q_k\leq Q\,,\qquad q_k=1\text{ if }p_k=1\,,\qquad p_k\to p\in[1,\infty)\,,
\end{equation*}
and they converge pointwise almost everywhere to $\vp$; for $p=1$ we require that $\vp$ has linear growth. All integrands with linear growth are assumed to satisfy the regularity condition (R) of Section~\ref{sec:functionals}, which provides a continuous recession function $\vp^\infty$ on $\cOmega\times\RNn$. The theorem states that the energies $\Phi_k$ converge in the sense of Mosco in $L^1(\Omega;\R^N)$ and in $L^2(\Omega;\R^N)$ to the energy $\Phi$ of $\vp$, for Dirichlet and for Neumann conditions, provided that the following holds.
\begin{enumerate}[label=(\roman*)]
\item If $p=1$, then the following asymptotic lower bound holds, with $\psi$ as in~\eqref{eq:intro-growth}: for every $\eta>0$ there are $c_\eta\geq0$ and $k_\eta\in\N$ such that, for all $k\geq k_\eta$,
\begin{equation*}
\vp_k(x,z)\geq\vp^\infty(x,z)-\eta|z|-c_\eta-\psi(x)\qquad\text{for a.e.\ }x\in\Omega\text{ and all }z\in\RNn\,.
\end{equation*}
\item Lipschitz maps are dense in energy for the limit, with approximation in $L^1$, and in $L^2$ for maps in $L^2$; in particular, the Lavrentiev phenomenon does not occur.
\end{enumerate}
In the main part of the paper, condition (i) is hypothesis (H2) of Section~\ref{sec:mosco}, and condition (ii) is hypothesis (D) of Definition~\ref{def:density}.

Condition (i) is used only for the lower bound. It holds for integrands which do not depend on $x$ and for $f^{p_k}$ with $p_k\downarrow1$ (Proposition~\ref{prop:H2}, Example~\ref{ex:appl}), and Example~\ref{ex:counter} shows that it cannot be dropped, since energy may be lost on jump sets. It is not necessary, however: for $n\geq2$, a dip of the weights which shrinks to a point does not change the limit (see the discussion after Example~\ref{ex:counter}).

Condition (ii) is used only for the upper bound. It holds for linear growth, for standard growth $q=p$, and, with arbitrary $1<p\leq q$, for autonomous integrands on domains which are star-shaped with respect to a ball (Proposition~\ref{prop:density}). It also holds for double phase integrands $|z|^p+a(x)|z|^q$ with $0\leq a\in C^{0,\alpha}(\cOmega)$ and $q\leq p+\alpha\max\{1,p/n\}$ (Proposition~\ref{prop:doublephase}), but it may fail for general $x$-dependent $(p,q)$-growth (Remark~\ref{rem:Dgeneral}); see~\cite{BBCLM} for recent conditions which exclude the Lavrentiev phenomenon in the scalar Dirichlet case. Condition (ii) cannot be dropped either: if it fails for an integrand $\vp$ with $1<p<q$, then, in at least one of the spaces $L^1$ and $L^2$, the energies of $\vp+\frac1k|z|^q$ do not converge to $\Phi$ in the sense of Mosco (Remark~\ref{rem:lavrentiev}).

The exponents $p_k$ may approach $p$ from above or from below, and the $q_k$ need not converge.

\subsection{Highlights and new results}
The main new results are the following.
\begin{itemize}
\item \emph{Limits of linear growth.} For $p=1$, we prove Mosco convergence in $L^1$ and in $L^2$ of the energies of $x$-dependent integrands $\vp_k\to\vp$ under condition (i), for vector-valued maps and for Dirichlet and Neumann conditions (Theorem~\ref{thm:mosco}). Approximants of linear and of superlinear growth are treated together, and no structural relation between $\vp_k$ and $\vp$ is assumed.
\item \emph{An asymptotic lower bound which cannot be dropped.} Condition (i) compares $\vp_k$ only with the recession function of the limit. It holds for all pointwise convergent sequences of integrands which do not depend on $x$, and for $f^{p_k}$ with $p_k\downarrow1$ (Proposition~\ref{prop:H2}, Example~\ref{ex:appl}). Without it, the lower bound may fail (Example~\ref{ex:counter}). For integrands which satisfy a linear growth condition uniformly, a counterexample to the lower bound and a two-sided sufficient condition were given by Jesenko~\cite{Jes23}.
\item \emph{Density in energy for double phase integrands, including Neumann conditions.} Condition (ii) holds for all integrands which are comparable to $|z|^p+a(x)|z|^q$ with $1<p\leq q$, $0\leq a\in C^{0,\alpha}(\cOmega)$ and $q\leq p+\alpha\max\{1,p/n\}$ (Proposition~\ref{prop:doublephase}). For Dirichlet conditions, the density of smooth maps in this range of exponents is due to~\cite{BGS22}, for scalar and for vector-valued maps and for a class of integrands $\psi(x,|z|)$ which contains the double phase integrand; see also~\cite{BCDM24} for scalar maps and more general weights. Proposition~\ref{prop:doublephase} adds Neumann conditions and the approximation in $L^2$. It is stated for vector-valued maps, for the weights of~\cite{BCDM24}, and for integrands which are comparable to a double phase integrand.
\item \emph{Stability of double phase flows under rough perturbations.} Let $|z|^p+a(x)|z|^q$ be as in the previous item. If $1<p_k\leq q_k$ with $p_k\to p$ and $q_k\to q$, and if Borel measurable weights $0\leq a_k\leq\Lambda$ converge to $a$ almost everywhere, then the solutions of the flows for $|z|^{p_k}+a_k(x)|z|^{q_k}$ converge uniformly in time. Only the limit has to satisfy a condition on the regularity of the weight and on $q-p$ (Example~\ref{ex:appl}\,(h), Theorem~\ref{thm:flows}).
\item \emph{Time-dependent approximation.} Condition (ii) concerns only maps which do not depend on time. By convexity, it also provides the approximations of time-dependent comparison maps which are needed for the flows, without any further restriction on the integrand or on the exponents (Lemma~\ref{lem:timeapprox}).
\item \emph{A direct proof for the flows.} The convergence of the variational solutions for every $t$, and of the time-integrated energies, is proved from the variational inequality, without Attouch's theorem (Theorem~\ref{thm:stability}).
\end{itemize}

The following parts are known or rest on known results. For $p>1$, the lower bound in Theorem~\ref{thm:mosco} follows from~\cite[Theorem~1]{JDT76}; our contribution in this case is the upper bound under condition (ii), together with the verification of this condition. If $p_k=q_k=p>1$ for all $k$ and $\psi$ is bounded, then the $\Gamma$-convergence in $L^p$ of the energies also follows from the closure theorem of Jesenko and Schmidt~\cite{JS14}. If $p_k=q_k=1$ for all $k$ and $\psi$ is bounded, then, for Neumann conditions, the $\Gamma$-convergence in $L^1$ follows from~\cite[Theorem~3.1]{Jes23}, provided that $\vp_k$ and $\vp$ satisfy the two-sided condition stated there, which implies condition (i). The uniform convergence of the flows (Theorem~\ref{thm:flows}) and Corollary~\ref{cor:attouch} are consequences of Theorem~\ref{thm:mosco} and Attouch's theorem~\cite{Att78}. For linear growth, the Lipschitz approximations rest on~\cite{BS15,Sch19}; for standard growth and for autonomous integrands on star-shaped domains, they are obtained by the classical arguments of mollification and dilation. For stationary double phase problems with Dirichlet conditions, the absence of the Lavrentiev phenomenon in the above range of exponents is due to~\cite{BGS22,BCDM24}, see also~\cite{KRS25}. The proof of Proposition~\ref{prop:doublephase} uses the two main steps of~\cite{BGS22}: the reduction to bounded maps by truncation, and a bound for the gradients of the regularized maps in terms of the supremum norm.

\subsection{Ideas of the proof}
For $p>1$, the bound on $\int_\Omega|\nabla u_k|^{p_k}\,dx$ makes the gradients equi-integrable. The lower bound is then a consequence of a theorem of Joly and de Th\'elin~\cite{JDT76} on convex integral functionals on $L^s$-spaces, applied to the gradients with a fixed $s\in(1,p)$.

For $p=1$, this argument is not available, since the gradients converge only as measures and may concentrate on the jump set of the limit. This is a null set, on which the pointwise convergence $\vp_k\to\vp$ gives no information. Condition (i) compensates for this: it bounds $\vp_k(x,z)$ for large $|z|$ from below, uniformly in all large $k$ and up to $\psi$ and an arbitrarily small multiple of $|z|$, by the continuous and $k$-independent integrand $\vp^\infty$, to which Reshetnyak's semicontinuity theorem applies. Example~\ref{ex:counter} shows what goes wrong without (i). There, the weights $a_k$ in $\vp_k(x,z)=a_k(x)|z|$ equal $2$, except for a thin dip down to $1$, which moves toward the point $\frac12$. The indicator functions $u_k$ of $(-\frac12,y_k)$, where $y_k$ is the bottom of the dip, have energy $2+1=3$, whereas their limit, the indicator function of $(-\frac12,\frac12)$, has energy $2+2=4$.

Apart from condition (ii), the upper bound requires only the pointwise convergence and the uniform bound $q_k\leq Q$, because the recovery sequences are built from Lipschitz maps which do not depend on $k$. Indeed, for a fixed Lipschitz map $w$, with $w=0$ on $\partial\Omega$ for Dirichlet conditions, the integrands $\vp_k(x,\nabla w)$ are bounded by $\psi+L\max\{1,\|\nabla w\|_{L^\infty}\}^Q$, so that $\Phi_k(w)\to\Phi(w)$ by dominated convergence; condition (ii) and a diagonal argument then give recovery sequences for every $u$. The Lipschitz approximations are obtained, for linear growth, from approximation results of~\cite{BS15,Sch19}, and, for $p>1$, from translations, mollifications, dilations and truncations.

\subsection{Gradient flows}
In Section~\ref{sec:evolution} we apply Theorem~\ref{thm:mosco} to the flows. Let $u_k$ and $u$ be the solutions of~\eqref{eq:intro} for $\vp_k$ and $\vp$, with initial data $u_{0,k}\to u_0$ in $L^2$ and right-hand sides $g_k\to g$ in $L^2(0,T;L^2)$. Under conditions (i) and (ii), we obtain the following.
\begin{itemize}
\item By Attouch's theorem, the solutions converge uniformly in time (Theorem~\ref{thm:flows}):
\begin{equation*}
\sup_{t\in[0,T]}\|u_k(t)-u(t)\|_{L^2(\Omega)}\to0\,.
\end{equation*}
\item Attouch's theorem~\cite[Th\'eor\`eme~2.1]{Att78} also gives the convergence of the $\sqrt t$-weighted time derivatives and of the energies at positive times, and, if also $\Phi_k(u_{0,k})\to\Phi(u_0)<\infty$, without weights in $t$ (Corollary~\ref{cor:attouch}).
\item A direct proof based on the variational inequality, in the spirit of~\cite{BDSS19,Sch19}, gives $u_k(t)\to u(t)$ for every $t$ and the convergence of the time-integrated energies $\int_0^t\Phi_k(u_k)\,ds\to\int_0^t\Phi(u)\,ds$ (Theorem~\ref{thm:stability}).
\end{itemize}
The direct proof uses maximal monotone operator theory only for the existence of solutions and through Moreau--Yosida approximations. Its key step is the approximation of comparison maps by maps that are Lipschitz in space, with convergence of the energies (Lemma~\ref{lem:timeapprox}). This step is needed because, for a fixed irregular comparison map, the energies need not converge (Example~\ref{ex:comparison}). Continuity and uniqueness of variational solutions are obtained by adapting~\cite[Lemmas~A.3 and~A.5]{Sch19}.

\subsection{Related work}
The convergence of convex integral functionals is a classical topic. Joly and de Th\'elin~\cite{JDT76} proved Mosco convergence of functionals $v\mapsto\int f_k(x,v)\,dx$ on $L^p$-spaces for integrands which converge almost everywhere, by means of convex duality. For linear growth, Bouchitt\'e~\cite{Bou87} proved the $\Gamma$-convergence in $L^1$ of $\int_\Omega j(x/\eps,Du)\,dx$ as $\eps\downarrow0$ for integrands $j$ which are periodic in the first variable, by the duality between measures and continuous functions, and described the relaxation of Dirichlet conditions in the limit. Further $\Gamma$-limits of linear growth integrals are studied in~\cite{DM80,But89}. For weighted total variations of scalar functions, Moll, Shirakawa and Watanabe~\cite{MSW17} proved the $\Gamma$-convergence in $L^2(\Omega)$ of the regularized energies $\int_\Omega\beta_\eps|\nabla v|_\eps\,dx+\frac\eps2\int_\Omega|\nabla v|^2\,dx$ to the total variation with weight $\beta$ as $\eps\downarrow0$. Here $|\cdot|_\eps$ are approximations of the Euclidean norm, which include $\frac1{p(\eps)}|\xi|^{p(\eps)}$ with $p(\eps)\downarrow1$, the weights $\beta_\eps\geq0$ converge to $\beta$ in $L^2(\Omega)$ and weakly in $H^1(\Omega)$, and $\beta$ is bounded from below by a positive constant. For such weights, condition (i) may fail (see the discussion after Example~\ref{ex:counter}). In spaces of generalized Orlicz growth, Eleuteri, Harjulehto and H\"ast\"o~\cite{EHH24} proved the $\Gamma$-convergence of $\int_\Omega\phi(x,|\nabla u|)^p\,dx$ as $p\downarrow1$, with fixed boundary values or with a fidelity term, to the relaxation of the energy with $p=1$. For image restoration, Harjulehto and H\"ast\"o~\cite{HH21} approximated the energy with the double phase integrand $|z|+(a(x)|z|)^2$ by the energies with $|z|^{1+\eps}+(a(x)|z|)^2$; limits of this kind, with $p=1<q$, are not covered here.

The stability of $\Gamma$-limits under perturbations of the integrands was studied by Jesenko and Schmidt~\cite{JS14} for a fixed exponent $p\in(1,\infty)$. If the integrands satisfy a standard $p$-growth condition uniformly, then the $\Gamma$-limit in $L^p$ does not change under perturbations $g_\eps$ of the integrands $f_\eps$ with $\int_\Omega\sup_{|z|\leq R}|f_\eps(x,z)-g_\eps(x,z)|\,dx\to0$ for every $R>0$; convexity is not assumed, and prescribed boundary values are included. Jesenko~\cite{Jes23} showed by a counterexample that this fails for linear growth: the perturbed functionals may $\Gamma$-converge to a different limit. By~\cite[Theorem~3.1]{Jes23}, the $\Gamma$-limit in $L^1$, without boundary conditions, does not change if in addition $\operatorname*{ess\,sup}_{x\in\Omega}\sup_{|z|\geq R}|f_\eps(x,z)-g_\eps(x,z)|/|z|$ tends to zero as $\eps\downarrow0$ and then $R\to\infty$. For the integrands considered here, this additional condition implies condition (i). If $\psi$ is bounded, then condition (i) is equivalent to the same condition for $(\vp-\vp_k)^+$ in place of $|f_\eps-g_\eps|$, which is the part used for the lower bound in the proof of~\cite[Theorem~3.1]{Jes23}; see the discussion after Example~\ref{ex:counter} and Remark~\ref{rem:comparison}. The part with $(\vp_k-\vp)^+$ is not needed here, since the upper bound follows from condition (ii). In~\cite{JS14,Jes23}, the growth conditions hold with a fixed exponent, uniformly along the family. Here the exponents may vary, the approximants of a limit of linear growth may have superlinear growth, and for $(p,q)$-growth the convergence depends on condition (ii).

Mosco convergence of convex, lower semicontinuous and proper functionals on a Hilbert space implies convergence of the associated evolutions by the theorem of Attouch~\cite{Att78,Att84}. The author used this in~\cite{Toe26} for the parabolic $p$-Laplace equation as $p\to p_0\in[1,\infty)$, and Meyer~\cite{Mey26} used it for flows of $\int_\Omega f(x,\mathbb Au)\,dx$, with a first-order constant-coefficient operator $\mathbb A$, approximated by flows of $f^q$ as $q\downarrow1$; stochastic counterparts are in~\cite{CT12,CT13,GT16}.

Stability methods based on the variational inequality were developed in~\cite{BDSS19} for Cauchy--Dirichlet problems with $f^p\to f$ as $p\downarrow1$, in~\cite{Sch19} for the corresponding Neumann problems, and in~\cite{GK19} for the total variation flow, see also~\cite{SW15}. Stability as $p\to p_0>1$ was studied in~\cite{KP10,FHKM14,LP15}, and stationary problems in~\cite{Juu05,MRS14}. To our knowledge, the stability of the flows with respect to general sequences of integrands $\vp_k\to\vp$ with varying exponents, including limits of linear growth, has not been treated; the works~\cite{BDSS19,Sch19,EHH24,Mey26} consider the specific approximation of an integrand by its powers. Our results contain the stability results of~\cite{Toe26} and, for homogeneous boundary data and without lower-order terms, those of~\cite{BDSS19,Sch19}.

Section~\ref{sec:prelim} collects preliminaries, Section~\ref{sec:functionals} introduces the integrands, their energies and the density condition, Section~\ref{sec:mosco} contains the main result, examples and proofs, and Section~\ref{sec:evolution} treats the flows.

\section{Preliminaries}\label{sec:prelim}

\subsection{Notation and measures}
Throughout, $n,N\in\N$, $\Omega\subset\R^n$ is a bounded domain with Lipschitz boundary, and $T\in(0,\infty)$. We denote by $\Leb$ the Lebesgue measure on $\R^n$ (also written $dx$), by $\Haus$ the $(n-1)$-dimensional Hausdorff measure, by $B_r(x)$ the open ball with center $x$ and radius $r$, and by $\nu_\Omega$ the outer unit normal to $\Omega$, which is defined $\Haus$-a.e.\ on $\partial\Omega$. We identify $\RNn$ with $\R^{Nn}$, write $z:w:=\sum_{i,j}z_{ij}w_{ij}$ and $|z|:=(z:z)^{1/2}$ for $z,w\in\RNn$, and $a\otimes b:=(a_ib_j)_{i,j}\in\RNn$ for $a\in\R^N$, $b\in\R^n$. Note that $\Leb(\partial\Omega)=0$.

Let $U$ be either an open subset of $\R^n$ or $U=\cOmega$, and let $d\in\N$. We denote by $\M(U;\R^d)$ the space of finite $\R^d$-valued Radon measures on $U$ and by $\M^+(U)$ the cone of finite positive Radon measures. For $\mu\in\M(U;\R^d)$, $|\mu|$ is its total variation measure, $\mu\llcorner A$ its restriction to a Borel set $A$, $\mu=(d\mu/d|\mu|)\,|\mu|$ its polar decomposition, and $\mu=\mu^a+\mu^s$ its Lebesgue decomposition with respect to $\Leb$, where $\mu^a=(d\mu/d\Leb)\,\Leb$. We write $\mu_k\wsto\mu$ in $\M(U;\R^d)$ if $\int_U\zeta\,d\mu_k\to\int_U\zeta\,d\mu$ for every $\zeta\in C_0(U)$; for $U=\cOmega$ this means $\zeta\in C(\cOmega)$. Bounded sequences in $\M(U;\R^d)$ have weakly$^*$ convergent subsequences. If $\lambda_k\wsto\lambda$ in $\M^+(U)$, then
\begin{equation}\label{eq:portmanteau}
\limsup_{k\to\infty}\lambda_k(K)\leq\lambda(K)\quad\text{and}\quad\liminf_{k\to\infty}\lambda_k(V)\geq\lambda(V)
\end{equation}
for every compact set $K\subset U$ and every relatively open set $V\subset U$, see~\cite[Proposition~1.62]{AFP00}; if $U=\cOmega$, then moreover $\lambda_k(\cOmega)\to\lambda(\cOmega)$. By the Besicovitch differentiation theorem~\cite[Theorem~2.22]{AFP00}, every $\lambda\in\M^+(\R^n)$ satisfies
\begin{equation}\label{eq:besicovitch}
\lim_{r\downarrow0}\frac{\lambda(\overline{B}_r(x))}{\Leb(B_r(x))}=\frac{d\lambda^a}{d\Leb}(x)\quad\text{for }\Leb\text{-a.e.\ }x\in\R^n\,.
\end{equation}

We shall use the following version of Reshetnyak's lower semicontinuity theorem~\cite{Res68}, see~\cite[Theorem~2.38]{AFP00}.

\begin{thm}[Reshetnyak]\label{thm:reshetnyak}
Let $U\subset\R^n$ be open, and let $\mu_k,\mu\in\M(U;\R^d)$ with $\mu_k\wsto\mu$ in $\M(U;\R^d)$. Let $f\colon U\times\R^d\to[0,\infty]$ be lower semicontinuous and such that $f(x,\cdot)$ is convex and positively $1$-homogeneous for every $x\in U$. Then
\begin{equation*}
\int_U f\Big(x,\frac{d\mu}{d|\mu|}\Big)\,d|\mu|\leq\liminf_{k\to\infty}\int_U f\Big(x,\frac{d\mu_k}{d|\mu_k|}\Big)\,d|\mu_k|\,.
\end{equation*}
\end{thm}

\subsection{Functions of bounded variation}
For an open set $U\subset\R^n$, $\BV(U;\R^N)$ is the space of all $u\in L^1(U;\R^N)$ whose distributional derivative $Du$ belongs to $\M(U;\RNn)$. We write $Du=\nabla u\,\Leb+D^su$, where $\nabla u$ is the density of the absolutely continuous part. We recall the following facts, see~\cite[Propositions~3.13 and~3.21, Theorems~3.23 and~3.87, and Corollary~3.89]{AFP00}.
\begin{enumerate}[label=(\roman*)]
\item If $u_k\to u$ in $L^1(U;\R^N)$ and $\sup_k|Du_k|(U)<\infty$, then $u\in\BV(U;\R^N)$ and $Du_k\wsto Du$ in $\M(U;\RNn)$.
\item Every sequence which is bounded in $\BV(\Omega;\R^N)$ has a subsequence which converges in $L^1(\Omega;\R^N)$.
\item Every $u\in\BV(\Omega;\R^N)$ has a trace $\Tr u\in L^1(\partial\Omega,\Haus;\R^N)$, and its extension by zero, denoted by $\overline{u}$, belongs to $\BV(\R^n;\R^N)$ with
\begin{equation}\label{eq:zeroext}
D\overline{u}=Du-(\Tr u\otimes\nu_\Omega)\,\Haus\llcorner\partial\Omega\,,
\end{equation}
where $Du$ is regarded as a measure on $\R^n$ concentrated on $\Omega$.
\end{enumerate}
In order to treat both boundary conditions simultaneously, we use the label $\bc\in\{\Dir,\Neu\}$ and define, for $u\in\BV(\Omega;\R^N)$, the measures $D_\bc u\in\M(\cOmega;\RNn)$ by
\begin{equation*}
D_\Dir u:=D\overline{u}\llcorner\cOmega,\qquad D_\Neu u(B):=Du(B\cap\Omega)\quad\text{for Borel sets }B\subset\cOmega\,,
\end{equation*}
and we set $V^\bc(u):=|D_\bc u|(\cOmega)$. Thus
\begin{equation*}
V^\Neu(u)=|Du|(\Omega)\qquad\text{and}\qquad V^\Dir(u)=|Du|(\Omega)+\int_{\partial\Omega}|\Tr u|\,d\Haus\,.
\end{equation*}
Since $\Leb(\partial\Omega)=0$, the Lebesgue decomposition reads $D_\bc u=\nabla u\,\Leb\llcorner\Omega+D^s_\bc u$. Finally, since $\overline{u}$ has compact support, $D\overline{u}(\R^n)=0$, and hence
\begin{equation}\label{eq:nullLagrangian}
\int_{\cOmega}\ell:dD_\Dir u=0\qquad\text{for every }\ell\in\RNn\text{ and }u\in\BV(\Omega;\R^N)\,.
\end{equation}

\subsection{Sobolev classes and approximation operators}
We use the following Sobolev classes. For $p\in[1,\infty)$, let $W^{1,p}_\Neu:=W^{1,p}(\Omega;\R^N)$ and
\begin{equation*}
W^{1,p}_\Dir:=\big\{u\in W^{1,p}(\Omega;\R^N):\ \overline u\in W^{1,p}(\R^n;\R^N)\big\}\,,
\end{equation*}
and, similarly, $\Lip_\Neu:=W^{1,\infty}(\Omega;\R^N)$ and $\Lip_\Dir:=\{w\in W^{1,\infty}(\Omega;\R^N):\overline w\in W^{1,\infty}(\R^n;\R^N)\}$. Then $\Lip_\bc\subset W^{1,p}_\bc\subset W^{1,1}_\bc\subset\BV(\Omega;\R^N)$, and $D_\bc w=\nabla w\,\Leb\llcorner\Omega$ for $w\in W^{1,1}_\bc$. By Lemma~\ref{lem:translation} below, $W^{1,p}_\Dir=W^{1,p}_0(\Omega;\R^N)$.

We use the following two standard facts on bounded Lipschitz domains~\cite[Theorems~4.12 and~6.3]{AF03}. First, if $u\in W^{1,s}(\Omega;\R^N)$ for some $s\in[1,\infty)$ and $\nabla u\in L^p(\Omega;\RNn)$ with $p>s$, then $u\in W^{1,p}(\Omega;\R^N)$. Indeed, if $u\in W^{1,\sigma}(\Omega;\R^N)$ for some $\sigma\in[s,p)$, then the Sobolev embedding theorem gives $u\in L^{\sigma'}(\Omega;\R^N)$ with $\sigma':=\min\{p,\frac n{n-1}\sigma\}$ ($\sigma':=p$ if $n=1$), and hence $u\in W^{1,\sigma'}(\Omega;\R^N)$. Here we use that $W^{1,\sigma}(\Omega)\subset L^{n\sigma/(n-\sigma)}(\Omega)$ with $\frac{n\sigma}{n-\sigma}\geq\frac n{n-1}\sigma$ if $\sigma<n$, and $W^{1,\sigma}(\Omega)\subset L^p(\Omega)$ if $\sigma\geq n$. In each step, we either reach $p$ or multiply the exponent by $\frac n{n-1}$. Starting from $\sigma=s$, we therefore reach $p$ in finitely many steps.

Second, there is a constant $C=C(\Omega,p)$ such that
\begin{equation}\label{eq:poincare}
\|u\|_{L^p(\Omega)}\leq C\big(\|\nabla u\|_{L^p(\Omega)}+\|u\|_{L^1(\Omega)}\big)\qquad\text{for all }u\in W^{1,p}(\Omega;\R^N)\,.
\end{equation}
Otherwise there would be $u_j\in W^{1,p}(\Omega;\R^N)$ with $\|u_j\|_{L^p}=1$ and $\|\nabla u_j\|_{L^p}+\|u_j\|_{L^1}\leq1/j$. By the Rellich--Kondrachov theorem, a subsequence would converge in $L^p(\Omega;\R^N)$ to some $u$ with $\|u\|_{L^p}=1$ and $\|u\|_{L^1}=0$, which is impossible.

We shall also truncate maps. For $k\in\N$ let $P_k\colon\R^N\to\R^N$, $P_k(y):=y$ if $|y|\leq k$ and $P_k(y):=ky/|y|$ if $|y|>k$, be the projection onto the closed ball with center $0$ and radius $k$. It is Lipschitz continuous with constant $1$. Let $U\subset\R^n$ be open, $p\in[1,\infty)$ and $v\in W^{1,p}(U;\R^N)$. Then $P_k\circ v\in W^{1,p}(U;\R^N)$, and
\begin{equation}\label{eq:truncation}
|\partial_i(P_k\circ v)|\leq|\partial_iv|\quad\text{for }i=1,\dots,n\,,\qquad|\nabla(P_k\circ v)|\leq|\nabla v|\qquad\text{a.e.\ in }U\,.
\end{equation}
Indeed, $v$ has a representative which is locally absolutely continuous on almost all lines parallel to the coordinate axes, and whose classical partial derivatives coincide a.e.\ with the weak ones. Since $P_k$ is Lipschitz continuous, $P_k\circ v$ is absolutely continuous on the same lines. Dividing $|P_k(v(x+he_i))-P_k(v(x))|\leq|v(x+he_i)-v(x)|$ by $|h|$ and letting $h\to0$, we obtain the first inequality in~\eqref{eq:truncation}, and the second one follows by summing the squares. Together with $|P_k\circ v|\leq|v|$ and the characterization of Sobolev maps by absolute continuity on lines, this shows $P_k\circ v\in W^{1,p}(U;\R^N)$. Since $P_k(0)=0$, the extension by zero of $P_k\circ v$ is $P_k\circ\overline v$ for $v\colon\Omega\to\R^N$. Hence $P_k\circ v\in W^{1,p}_\bc$ if $v\in W^{1,p}_\bc$, and $P_k\circ w\in\Lip_\bc$ if $w\in\Lip_\bc$.

Let $\rho\in C^\infty_c(B_1(0))$ be a radially symmetric standard mollifier with $\rho\geq0$ and $\int\rho\,dx=1$, and let $\rho_\delta(x):=\delta^{-n}\rho(x/\delta)$. The following lemma provides linear approximation operators with uniform bounds. Its proof is the classical argument for the density of smooth functions in Sobolev spaces on domains with the segment property, cf.~\cite[Theorem~3.22]{AF03}; we include it because Section~\ref{sec:doublephase} uses the explicit form of the operators.

\begin{lem}\label{lem:translation}
There are $t_0>0$, a constant $C_\Omega\geq1$ and, for $\bc\in\{\Dir,\Neu\}$ and $t\in(0,t_0]$, linear operators $T^\bc_t\colon L^1(\Omega;\R^N)\to\Lip_\bc$ such that the following holds for all $r,p\in[1,\infty)$ and $t\in(0,t_0]$.
\begin{enumerate}[label=(\alph*)]
\item $\|T^\bc_tv\|_{L^r}\leq C_\Omega\|v\|_{L^r}$ for $v\in L^r(\Omega;\R^N)$, and $T^\bc_tv\to v$ in $L^r(\Omega;\R^N)$ as $t\downarrow0$.
\item $\|\nabla T^\bc_tv\|_{L^p}\leq C_\Omega\|v\|_{W^{1,p}}$ for $v\in W^{1,p}_\bc$, and $T^\bc_tv\to v$ in $W^{1,p}(\Omega;\R^N)$ as $t\downarrow0$.
\end{enumerate}
Moreover, $T^\Dir_tv\in C^\infty_c(\Omega;\R^N)$. In particular, $W^{1,p}_\Dir=W^{1,p}_0(\Omega;\R^N)$, and $\Lip_\bc$ is dense in $W^{1,p}_\bc$.
\end{lem}

\begin{proof}
We first describe $\Omega$ near $\partial\Omega$ as the set above the graph of a Lipschitz function. The operators are then defined with a partition of unity: each piece of $\overline v$ is translated by a distance $t$, into $\Omega$ for Dirichlet conditions and out of $\Omega$ for Neumann conditions, and mollified at a scale $\delta=\kappa t$, which is small compared with $t$. Finally, we prove (a) and (b).

\emph{Step 1: Translations near the boundary.} Since $\Omega$ is a bounded Lipschitz domain, there are $M\geq0$, open sets $U_1,\dots,U_m$ covering $\partial\Omega$, unit vectors $e_1,\dots,e_m$, open cylinders $Z_1,\dots,Z_m$ and $t_1>0$ such that $U_i+B_{4t_1}(0)\subset Z_i$ and, in a Cartesian coordinate system $x=(x',x_n)$ with $e_i=(0,\dots,0,1)$, $\Omega\cap Z_i=\{x\in Z_i:x_n>\gamma_i(x')\}$ for an $M$-Lipschitz function $\gamma_i\colon\R^{n-1}\to\R$. Set $\kappa:=1/(2(M+1))\leq\frac12$. We claim:
\begin{equation}\label{eq:segment}
x\in\cOmega,\ t\in(0,t_1],\ |y|\leq\kappa t,\ x+te_i+y\in U_i+B_{t_1}(0)\quad\Longrightarrow\quad x+te_i+y\in\Omega\,.
\end{equation}
In words, if a point of $\cOmega$ is moved by the distance $t$ in the direction $e_i$, then small perturbations of the new point still belong to $\Omega$, as long as we stay close to $U_i$. To prove~\eqref{eq:segment}, let $w:=x+te_i+y$. By assumption $w\in U_i+B_{t_1}(0)\subset Z_i$. Since $|te_i+y|\leq2t_1$, the point $x=w-(te_i+y)$ belongs to $U_i+B_{4t_1}(0)\subset Z_i$. As $x\in\cOmega\cap Z_i$ is a limit of points of $\Omega\cap Z_i$, we have $x_n\geq\gamma_i(x')$. In the coordinates above, $w'=x'+y'$ and $w_n=x_n+t+y_n$. Since $\gamma_i(w')\leq\gamma_i(x')+M|y'|$, we conclude that
\begin{equation*}
w_n\geq\gamma_i(x')+t-|y_n|\geq\gamma_i(w')-M|y'|+t-|y_n|\geq\gamma_i(w')+t-(M+1)\kappa t=\gamma_i(w')+\frac t2>\gamma_i(w')\,.
\end{equation*}
Since $w\in Z_i$, this means $w\in\Omega$.

\emph{Step 2: Definition of the operators.} The set $\cOmega\setminus(U_1\cup\dots\cup U_m)$ is a compact subset of $\Omega$. Hence there is an open set $U_0$ with $\overline{U}_0\subset\Omega$ and $\cOmega\subset U_0\cup\dots\cup U_m$. Let $e_0:=0$, and let $\eta_0,\dots,\eta_m\in C^\infty_c(\R^n)$ with $0\leq\eta_i\leq1$, $\operatorname{supp}\eta_i\subset U_i$ and $\sum_i\eta_i=1$ on $\cOmega$. Choose $t_0\in(0,t_1/2]$ with $\kappa t_0<\operatorname{dist}(\operatorname{supp}\eta_0,\partial\Omega)$; then $|te_i+y|\leq\frac32t<t_1$ for $t\leq t_0$ and $|y|\leq\kappa t$. For $v\in L^1(\Omega;\R^N)$, $t\in(0,t_0]$ and $\delta:=\kappa t$ we define
\begin{equation*}
T^\Dir_tv:=\sum_{i=0}^m\rho_\delta*\big((\eta_i\overline v)(\cdot-te_i)\big)\,,\qquad T^\Neu_tv:=\Big(\sum_{i=0}^m\rho_\delta*\big((\eta_i\overline v)(\cdot+te_i)\big)\Big)\Big|_\Omega\,.
\end{equation*}
These operators are linear in $v$. We check that they map into $\Lip_\bc$. For Neumann conditions we also check that, for $x\in\Omega$, the formula evaluates $\eta_i\overline v$ only at points of $\Omega$ or at points where $\eta_i$ vanishes. Thus the jump of $\overline v$ across $\partial\Omega$ does not enter $T^\Neu_tv$, which is used in Step 4.

\emph{Dirichlet conditions.} The value of the $i$-th term at $x$ is $\int\rho_\delta(y)(\eta_i\overline v)(x-y-te_i)\,dy$. If it is not zero, then $\tilde x:=x-y-te_i\in\operatorname{supp}\eta_i\cap\cOmega$ for some $|y|\leq\delta$, and $x=\tilde x+te_i+y$. Hence the support of the $i$-th term is contained in the compact set $(\operatorname{supp}\eta_i\cap\cOmega)+te_i+\overline{B}_\delta(0)$. This set is contained in $\Omega$. For $i\geq1$, this follows from~\eqref{eq:segment}, because $\tilde x\in U_i$ and $|te_i+y|<t_1$ imply $\tilde x+te_i+y\in U_i+B_{t_1}(0)$. For $i=0$, it follows from $\operatorname{supp}\eta_0\subset\Omega$ and $\delta\leq\kappa t_0<\operatorname{dist}(\operatorname{supp}\eta_0,\partial\Omega)$. Therefore $T^\Dir_tv\in C^\infty_c(\Omega;\R^N)\subset\Lip_\Dir$.

\emph{Neumann conditions.} The value of the $i$-th term at $x\in\Omega$ is $\int\rho_\delta(y)(\eta_i\overline v)(x-y+te_i)\,dy$. We claim that
\begin{equation}\label{eq:outward}
x\in\Omega,\ |y|\leq\delta,\ x-y+te_i\in\operatorname{supp}\eta_i\quad\Longrightarrow\quad x-y+te_i\in\Omega\,.
\end{equation}
For $i\geq1$ this is~\eqref{eq:segment} with $-y$ in place of $y$, since $\operatorname{supp}\eta_i\subset U_i$, and for $i=0$ it holds since $\operatorname{supp}\eta_0\subset\Omega$. Thus only values of $v$ in $\Omega$ enter. Moreover, $T^\Neu_tv$ is the restriction to $\Omega$ of a function in $C^\infty(\R^n;\R^N)$ with bounded derivatives, so that $T^\Neu_tv\in\Lip_\Neu$.

\emph{Step 3: Proof of \textup{(a)}.} We show (a) and (b) with constants depending only on $n$, $m$, $\kappa$, $\rho$ and the $\eta_i$; $C_\Omega$ is the largest of them.

Let $f_i:=\eta_i\overline v\in L^r(\R^n;\R^N)$. Translations are isometries of $L^r(\R^n)$, and $\|\rho_\delta*f\|_{L^r}\leq\|f\|_{L^r}$. Hence each of the $m+1$ terms is bounded in $L^r(\R^n)$ by $\|f_i\|_{L^r}\leq\|v\|_{L^r(\Omega)}$, and $\|T^\bc_tv\|_{L^r}\leq(m+1)\|v\|_{L^r}$. For the convergence, we use that
\begin{equation*}
\|\rho_\delta*(f_i(\cdot\mp te_i))-f_i\|_{L^r(\R^n)}\leq\|f_i(\cdot\mp te_i)-f_i\|_{L^r(\R^n)}+\|\rho_\delta*f_i-f_i\|_{L^r(\R^n)}\longrightarrow0\qquad\text{as }t\downarrow0\,,
\end{equation*}
by the continuity of translations in $L^r$ and the convergence of mollifications. Summing over $i$ and using $\sum_i\eta_i=1$ on $\Omega$, we obtain $T^\bc_tv\to\sum_i\eta_iv=v$ in $L^r(\Omega;\R^N)$.

\emph{Step 4: Proof of \textup{(b)}.} Let $v\in W^{1,p}_\bc$, and let $G_i:=\mathbf 1_\Omega\nabla(\eta_iv)=\mathbf 1_\Omega(\eta_i\nabla v+v\otimes\nabla\eta_i)$, extended by zero to $\R^n$. We claim that for a.e.\ $x\in\Omega$
\begin{equation}\label{eq:gradient-rep}
\nabla T^\Dir_tv(x)=\sum_{i=0}^m\int\rho_\delta(y)\,G_i(x-y-te_i)\,dy\,,\qquad\nabla T^\Neu_tv(x)=\sum_{i=0}^m\int\rho_\delta(y)\,G_i(x-y+te_i)\,dy\,.
\end{equation}
If $\bc=\Dir$, then $\overline v\in W^{1,p}(\R^n;\R^N)$, and hence $\eta_i\overline v\in W^{1,p}(\R^n;\R^N)$. Its gradient vanishes a.e.\ outside $\Omega$, where $\eta_i\overline v=0$, and thus equals $G_i$ a.e. Since translations and mollifications commute with $\nabla$,~\eqref{eq:gradient-rep} follows. If $\bc=\Neu$, then $\eta_i\overline v$ need not be weakly differentiable on $\R^n$, since it may jump across $\partial\Omega$. However, it equals $\eta_iv\in W^{1,p}(\Omega;\R^N)$ in $\Omega$, and it vanishes in the open set $\R^n\setminus\operatorname{supp}\eta_i$. Since weak differentiability is a local property, $\eta_i\overline v$ belongs to $W^{1,p}(O_i;\R^N)$ for the open set $O_i:=\Omega\cup(\R^n\setminus\operatorname{supp}\eta_i)$, and its weak gradient there is $G_i$. By~\eqref{eq:outward}, for $x\in\Omega$ the compact set $\{x-y+te_i:|y|\leq\delta\}$, on which $\eta_i\overline v$ is evaluated, is contained in $O_i$. Hence we may differentiate the mollification at $x$ and obtain~\eqref{eq:gradient-rep}.

By~\eqref{eq:gradient-rep}, the arguments of Step 3 apply to $\nabla T^\bc_tv$, with $G_i$ in place of $\eta_i\overline v$. Since $\|G_i\|_{L^p}\leq(1+\max_j\|\nabla\eta_j\|_{L^\infty})\|v\|_{W^{1,p}}$, the bound in (b) holds with the constant $(m+1)(1+\max_j\|\nabla\eta_j\|_{L^\infty})$. Moreover, $\nabla T^\bc_tv\to\sum_iG_i=\nabla\big(\sum_i\eta_iv\big)=\nabla v$ in $L^p(\Omega;\RNn)$.

\emph{Step 5: Density.} By (a) and (b), $\Lip_\bc$ is dense in $W^{1,p}_\bc$. It remains to show $W^{1,p}_\Dir=W^{1,p}_0(\Omega;\R^N)$. If $v\in W^{1,p}_\Dir$, then the maps $T^\Dir_tv\in C^\infty_c(\Omega;\R^N)$ converge to $v$ in $W^{1,p}(\Omega;\R^N)$, so that $v\in W^{1,p}_0(\Omega;\R^N)$. Conversely, let $u\in W^{1,p}_0(\Omega;\R^N)$, and let $\phi_j\in C^\infty_c(\Omega;\R^N)$ converge to $u$ in $W^{1,p}(\Omega;\R^N)$. Extension by zero maps $C^\infty_c(\Omega;\R^N)$ isometrically, with respect to the $W^{1,p}$-norms, into $W^{1,p}(\R^n;\R^N)$. Hence $(\overline{\phi}_j)$ is a Cauchy sequence in $W^{1,p}(\R^n;\R^N)$. Its limit is $\overline u$, since $\overline{\phi}_j\to\overline u$ in $L^p(\R^n;\R^N)$. Thus $\overline u\in W^{1,p}(\R^n;\R^N)$, that is, $u\in W^{1,p}_\Dir$.
\end{proof}

We say that $\Omega$ is \emph{star-shaped with respect to a ball} $B_\varrho(x_0)$, $\varrho>0$, if for every $y\in\Omega$ and every $b\in B_\varrho(x_0)$ the segment between $b$ and $y$ lies in $\Omega$. For $\lambda\in(0,1)$ let $A_\lambda(x):=x_0+\lambda(x-x_0)$. Then
\begin{equation}\label{eq:starshaped}
A_\lambda(\cOmega)+B_{(1-\lambda)\varrho}(0)\subset\Omega\,.
\end{equation}
Indeed, let $y\in\cOmega$, $|w|<(1-\lambda)\varrho$, and let $y_j\in\Omega$ with $y_j\to y$. Since $A_\lambda(y)=(1-\lambda)x_0+\lambda y$, the points $b_j:=(A_\lambda(y)+w-\lambda y_j)/(1-\lambda)=x_0+(\lambda(y-y_j)+w)/(1-\lambda)$ converge to $x_0+w/(1-\lambda)\in B_\varrho(x_0)$. Hence $b_j\in B_\varrho(x_0)$ for large $j$, and $A_\lambda(y)+w=(1-\lambda)b_j+\lambda y_j$ lies on the segment between $b_j$ and $y_j$.

\begin{lem}\label{lem:dilation}
Let $\Omega$ be star-shaped with respect to a ball $B_\varrho(x_0)$, let $\Omega_\varrho:=\Omega+B_\varrho(0)$, and let $\bc\in\{\Dir,\Neu\}$. For $\lambda\in[\frac12,1)$ there are linear operators $S^\bc_\lambda\colon L^1(\Omega;\R^N)\to\Lip_\bc$ such that the following holds for every $r\in[1,\infty)$.
\begin{enumerate}[label=(\alph*)]
\item $\|S^\bc_\lambda v\|_{L^r}\leq2^n\|v\|_{L^r}$ for $v\in L^r(\Omega;\R^N)$, and $S^\bc_\lambda v\to v$ in $L^r(\Omega;\R^N)$ as $\lambda\uparrow1$.
\item For every convex function $f\colon\RNn\to[0,\infty)$ and every $v\in W^{1,1}_\bc$, we have
\begin{equation*}
\int_\Omega f(\nabla S^\bc_\lambda v)\,dx\leq2^n\Big(\int_\Omega f(\nabla v)\,dx+f(0)\,\Leb(\Omega_\varrho)\Big)\,,
\end{equation*}
and $\int_\Omega f(\nabla S^\bc_\lambda v)\,dx\to\int_\Omega f(\nabla v)\,dx$ as $\lambda\uparrow1$.
\end{enumerate}
\end{lem}

\begin{proof}
For Dirichlet conditions we shrink $\overline v$ toward $x_0$, which leaves room for a mollification inside $\Omega$. For Neumann conditions we stretch $v$ to a neighborhood of $\cOmega$ and mollify there. Let $\delta:=(1-\lambda)\varrho/2$, and define
\begin{equation*}
S^\Dir_\lambda v:=\rho_\delta*\big(\lambda\,\overline v\circ A_\lambda^{-1}\big)\,,\qquad S^\Neu_\lambda v:=\big(\rho_\delta*(\overline v\circ A_\lambda)\big)\big|_\Omega\,,
\end{equation*}
where $A_\lambda^{-1}(x)=x_0+(x-x_0)/\lambda$. These operators are linear in $v$. The factor $\lambda$ in $S^\Dir_\lambda$ cancels the factor $\lambda^{-1}$ which the chain rule produces in the gradient, see Step 3.

\emph{Step 1: The operators map into $\Lip_\bc$.} The function $\overline v\circ A_\lambda^{-1}$ vanishes outside $A_\lambda(\cOmega)$. Hence $S^\Dir_\lambda v$ is smooth and vanishes outside the compact set $A_\lambda(\cOmega)+\overline{B}_\delta(0)$, which is contained in $\Omega$ by~\eqref{eq:starshaped}, since $\delta<(1-\lambda)\varrho$. Therefore $S^\Dir_\lambda v\in C^\infty_c(\Omega;\R^N)\subset\Lip_\Dir$.

For Neumann conditions, we apply $A_\lambda^{-1}$ to~\eqref{eq:starshaped}. Since $A_\lambda^{-1}(y+w)=A_\lambda^{-1}(y)+w/\lambda$, this gives $\cOmega+B_{(1-\lambda)\varrho/\lambda}(0)\subset A_\lambda^{-1}(\Omega)$. As $\delta<(1-\lambda)\varrho/\lambda$, we have
\begin{equation}\label{eq:stretched}
x-y\in A_\lambda^{-1}(\Omega)\,,\quad\text{that is,}\quad A_\lambda(x-y)\in\Omega\,,\qquad\text{for }x\in\cOmega\text{ and }|y|\leq\delta\,.
\end{equation}
Thus only values of $v$ in $\Omega$ enter $S^\Neu_\lambda v$. Moreover, $S^\Neu_\lambda v$ is the restriction to $\Omega$ of a function in $C^\infty(\R^n;\R^N)$ with bounded derivatives, so that $S^\Neu_\lambda v\in\Lip_\Neu$.

\emph{Step 2: Proof of \textup{(a)}.} By the change of variables $x=A_\lambda^{\pm1}(y)$, we have $\|\overline v\circ A_\lambda^{\pm1}\|_{L^r(\R^n)}=\lambda^{\mp n/r}\|v\|_{L^r(\Omega)}$. Since $\lambda\in[\frac12,1)$ and $r\geq1$, both $\lambda^{-n/r}$ and $\lambda\,\lambda^{n/r}$ are at most $2^n$, and mollification does not increase the $L^r$-norm. This proves the bound. For the convergence, we first note that dilations converge strongly to the identity: if $g\in C_c(\R^n;\R^N)$, then $g\circ A_\lambda^{\pm1}\to g$ uniformly as $\lambda\uparrow1$, with supports in a fixed compact set, hence in $L^r$. The dilations are bounded on $L^r(\R^n;\R^N)$, uniformly in $\lambda\in[\frac12,1)$, and $C_c(\R^n;\R^N)$ is dense. Therefore $g\circ A_\lambda^{\pm1}\to g$ in $L^r(\R^n;\R^N)$ for every $g\in L^r(\R^n;\R^N)$. Let $v_\lambda$ denote $\lambda\,\overline v\circ A_\lambda^{-1}$ or $\overline v\circ A_\lambda$. Then $v_\lambda\to\overline v$ in $L^r(\R^n;\R^N)$, and
\begin{equation*}
\|\rho_\delta*v_\lambda-\overline v\|_{L^r(\R^n)}\leq\|v_\lambda-\overline v\|_{L^r(\R^n)}+\|\rho_\delta*\overline v-\overline v\|_{L^r(\R^n)}\longrightarrow0\qquad\text{as }\lambda\uparrow1\,,
\end{equation*}
because $\delta=(1-\lambda)\varrho/2\downarrow0$.

\emph{Step 3: The bound in \textup{(b)}.} Let $v\in W^{1,1}_\bc$. We use Jensen's inequality for the probability measure $\rho_\delta(y)\,dy$ and then undo the dilation by a change of variables.

If $\bc=\Dir$, then $w:=\lambda\,\overline v\circ A_\lambda^{-1}\in W^{1,1}(\R^n;\R^N)$. The factor $\lambda$ cancels the factor $\lambda^{-1}$ from the chain rule, so that $\nabla w=(\nabla\overline v)\circ A_\lambda^{-1}$, and $\nabla S^\Dir_\lambda v=\rho_\delta*\nabla w$. By Jensen's inequality, $f(\nabla S^\Dir_\lambda v)\leq\rho_\delta*f(\nabla w)$. We integrate over $\Omega$ and use Fubini's theorem. Since $\nabla w=0$ and hence $f(\nabla w)=f(0)$ a.e.\ outside $A_\lambda(\Omega)$, and since $A_\lambda(\Omega)\subset\Omega$ by~\eqref{eq:starshaped},
\begin{equation*}
\int_\Omega f(\nabla S^\Dir_\lambda v)\,dx\leq\int_{\Omega+B_\delta(0)}f(\nabla w)\,dx=\lambda^n\int_\Omega f(\nabla v)\,dx+f(0)\,\Leb\big((\Omega+B_\delta(0))\setminus A_\lambda(\Omega)\big)\,.
\end{equation*}
As $\lambda^n\leq1$ and $\Omega+B_\delta(0)\subset\Omega_\varrho$, the bound in (b) follows.

If $\bc=\Neu$, then $w:=v\circ A_\lambda\in W^{1,1}(A_\lambda^{-1}(\Omega);\R^N)$ with $\nabla w=\lambda(\nabla v)\circ A_\lambda$. By~\eqref{eq:stretched}, for $x\in\Omega$ the ball $\overline{B}_\delta(x)$ is contained in $A_\lambda^{-1}(\Omega)$, so that $\nabla S^\Neu_\lambda v=\rho_\delta*\nabla w$ on $\Omega$. Again by Jensen's inequality and Fubini's theorem, by a change of variables, and by the convexity estimate $f(\lambda\xi)\leq\lambda f(\xi)+(1-\lambda)f(0)$, we obtain
\begin{align*}
\int_\Omega f(\nabla S^\Neu_\lambda v)\,dx&\leq\int_{A_\lambda^{-1}(\Omega)}f(\nabla w)\,dx=\lambda^{-n}\int_\Omega f(\lambda\nabla v)\,dx\\
&\leq\lambda^{1-n}\int_\Omega f(\nabla v)\,dx+\lambda^{-n}(1-\lambda)f(0)\,\Leb(\Omega)\,.
\end{align*}
Since $\lambda^{1-n}\leq2^n$, $\lambda^{-n}(1-\lambda)\leq2^n$ and $\Omega\subset\Omega_\varrho$, the bound in (b) follows in this case, too.

\emph{Step 4: Convergence in \textup{(b)}.} We show that $\int_\Omega f(\nabla v)\,dx$ is an upper bound for the limit superior and a lower bound for the limit inferior of $\int_\Omega f(\nabla S^\bc_\lambda v)\,dx$ as $\lambda\uparrow1$.

For the upper bound we may assume that $\int_\Omega f(\nabla v)\,dx<\infty$, and we let $\lambda\uparrow1$ in the two displays of Step 3. If $\bc=\Neu$, then $\lambda^{1-n}\to1$ and $\lambda^{-n}(1-\lambda)\to0$. If $\bc=\Dir$, then $\lambda^n\to1$, and the measure in the last term tends to zero: the sets $\Omega+B_\delta(0)$ decrease to $\cOmega$ as $\delta\downarrow0$, so that their measures tend to $\Leb(\cOmega)=\Leb(\Omega)$, and $\Leb(A_\lambda(\Omega))=\lambda^n\Leb(\Omega)\to\Leb(\Omega)$.

For the lower bound, we show that $\nabla S^\bc_\lambda v\to\nabla v$ in $L^1(\Omega;\RNn)$. By Step 3, $\nabla S^\bc_\lambda v=\rho_\delta*g_\lambda$ on $\Omega$, where $g_\lambda:=(\nabla\overline v)\circ A_\lambda^{-1}$ if $\bc=\Dir$, and $g_\lambda$ is the extension of $\lambda(\nabla v)\circ A_\lambda$ by zero if $\bc=\Neu$. In both cases the convergence follows as in (a), with $r=1$ and with the extension of $\nabla v$ by zero in place of $\overline v$; the factor $\lambda$ now appears for $\bc=\Neu$ instead of $\bc=\Dir$, which does not affect the limit, since $\lambda\to1$. Let now $\lambda_j\uparrow1$ be a sequence along which $\int_\Omega f(\nabla S^\bc_{\lambda_j}v)\,dx$ converges to its limit inferior. For a subsequence, $\nabla S^\bc_{\lambda_j}v\to\nabla v$ a.e.\ in $\Omega$. Since $f\geq0$ is continuous, Fatou's lemma gives $\int_\Omega f(\nabla v)\,dx\leq\lim_j\int_\Omega f(\nabla S^\bc_{\lambda_j}v)\,dx$.
\end{proof}

\subsection{Recession and perspective functions}
We recall that pointwise convergence of finite convex functions on $\R^d$ implies uniform convergence on compact sets~\cite[Theorem~10.8]{Roc70}.

\begin{lem}\label{lem:perspective}
Let $f\colon\R^d\to\R$ be convex and Lipschitz continuous with constant $L_f$.
\begin{enumerate}[label=(\alph*)]
\item For all $z,w\in\R^d$, the difference quotient $s\mapsto(f(z+sw)-f(z))/s$ is nondecreasing on $(0,\infty)$. For every $z\in\R^d$ the limit $f^\infty(z):=\lim_{t\downarrow0}t\,f(z/t)$ exists in $\R$. The function $f^\infty$ is convex, positively $1$-homogeneous and $L_f$-Lipschitz, and $f(z+w)\leq f(z)+f^\infty(w)$ for all $z,w\in\R^d$.
\item The function $\tilde f\colon\R\times\R^d\to(-\infty,\infty]$, given by $\tilde f(t,z):=t\,f(z/t)$ for $t>0$, $\tilde f(0,z):=f^\infty(z)$ and $\tilde f(t,z):=\infty$ for $t<0$, is convex, positively $1$-homogeneous and lower semicontinuous, and its restriction to $[0,\infty)\times\R^d$ is continuous.
\item Let $d=Nn$, $f\geq0$, let $U\subset\R^n$ be open and bounded, and define for $v\in\BV(U;\R^N)$
\begin{equation*}
G_U(v):=\int_U f(\nabla v)\,dx+\int_U f^\infty\Big(\frac{dD^sv}{d|D^sv|}\Big)\,d|D^sv|\,.
\end{equation*}
If $v_k\to v$ in $L^1(U;\R^N)$ and $\sup_k|Dv_k|(U)<\infty$, then $G_U(v)\leq\liminf_{k\to\infty}G_U(v_k)$.
\end{enumerate}
\end{lem}

\begin{proof}
(a) Let $z,w\in\R^d$ and $0<s<s'$. Since $z+sw=(1-\frac s{s'})z+\frac s{s'}(z+s'w)$, convexity gives
\begin{equation*}
f(z+sw)-f(z)\leq\frac s{s'}\big(f(z+s'w)-f(z)\big)\,.
\end{equation*}
Dividing by $s$, we see that the difference quotient is nondecreasing. With $0$ and $z$ in place of $z$ and $w$, the quotient $(f(sz)-f(0))/s$ is therefore nondecreasing in $s$ for fixed $z$. It is bounded by $L_f|z|$, hence it has a finite limit as $s\to\infty$. Writing $s=1/t$, we have
\begin{equation*}
t\,f\Big(\frac zt\Big)=t\,f(0)+\frac{f(z/t)-f(0)}{1/t}\,,
\end{equation*}
so that the limit $f^\infty(z)=\lim_{t\downarrow0}t\,f(z/t)$ exists in $\R$, and $f^\infty(0)=0$.

For fixed $t>0$, the function $z\mapsto t\,f(z/t)$ is convex, and $|t\,f(z/t)-t\,f(w/t)|\leq L_f|z-w|$. Both properties are preserved in the limit $t\downarrow0$, so that $f^\infty$ is convex and $L_f$-Lipschitz. For $c>0$, $f^\infty(cz)=\lim_{t\downarrow0}c\,\frac tc\,f\big(z/\frac tc\big)=c\,f^\infty(z)$, i.e.,\ $f^\infty$ is positively $1$-homogeneous.

For the last inequality, let $z,w\in\R^d$ and $s\geq1$. The monotonicity of the difference quotients gives
\begin{equation*}
f(z+w)-f(z)\leq\frac{f(z+sw)-f(z)}s=\frac{f(sw)-f(0)}s+\frac{f(z+sw)-f(sw)+f(0)-f(z)}s\,.
\end{equation*}
As $s\to\infty$, the first quotient on the right tends to $f^\infty(w)$, and the second one tends to zero, since its numerator is bounded by $2L_f|z|$.

(b) \emph{Homogeneity.} Let $c>0$. For $t>0$ we have $\tilde f(ct,cz)=ct\,f(z/t)=c\tilde f(t,z)$. For $t=0$ the claim is the positive $1$-homogeneity of $f^\infty$, and for $t<0$ both sides are $\infty$.

\emph{Convexity on $(0,\infty)\times\R^d$.} Let $t_1,t_2>0$, $z_1,z_2\in\R^d$, $\theta\in(0,1)$, $t:=\theta t_1+(1-\theta)t_2$ and $z:=\theta z_1+(1-\theta)z_2$. Then
\begin{equation*}
\frac zt=\frac{\theta t_1}t\cdot\frac{z_1}{t_1}+\frac{(1-\theta)t_2}t\cdot\frac{z_2}{t_2}
\end{equation*}
is a convex combination of $z_1/t_1$ and $z_2/t_2$. The convexity of $f$, multiplied by $t$, gives $t\,f(z/t)\leq\theta t_1f(z_1/t_1)+(1-\theta)t_2f(z_2/t_2)$, which is the convexity inequality for $\tilde f$.

\emph{Continuity on $[0,\infty)\times\R^d$.} On $(0,\infty)\times\R^d$, $\tilde f$ is continuous, since $f$ is. Let $(t,z)\to(0,z_0)$ with $t\geq0$. For $t>0$ we have
\begin{equation*}
|\tilde f(t,z)-f^\infty(z_0)|\leq\Big|t\,f\Big(\frac zt\Big)-t\,f\Big(\frac{z_0}t\Big)\Big|+\Big|t\,f\Big(\frac{z_0}t\Big)-f^\infty(z_0)\Big|\leq L_f|z-z_0|+\Big|t\,f\Big(\frac{z_0}t\Big)-f^\infty(z_0)\Big|\,,
\end{equation*}
and for $t=0$ we have $|\tilde f(0,z)-f^\infty(z_0)|\leq L_f|z-z_0|$. In both cases the right-hand side tends to zero.

\emph{Convexity and lower semicontinuity on $\R\times\R^d$.} The convexity inequality on $[0,\infty)\times\R^d$ follows from the one on $(0,\infty)\times\R^d$ by continuity, approximating $(t_i,z_i)$ by $(t_i+\frac1j,z_i)$, $j\to\infty$. Since $[0,\infty)\times\R^d$ is convex and closed, and $\tilde f=\infty$ on its complement, $\tilde f$ is convex and lower semicontinuous on $\R\times\R^d$.

(c) We write $G_U(v)$ as a $1$-homogeneous functional of the measure $(\Leb,Dv)$, to which Reshetnyak's theorem applies. Let $\mu_v:=(\Leb\llcorner U,Dv)\in\M(U;\R^{1+Nn})$, which is a finite measure because $U$ is bounded. Its Lebesgue decomposition is $\mu_v=(1,\nabla v)\,\Leb\llcorner U+(0,D^sv)$. Since $\Leb$ and $|D^sv|$ are mutually singular, $|\mu_v|=\sqrt{1+|\nabla v|^2}\,\Leb\llcorner U+|D^sv|$, and
\begin{equation*}
\frac{d\mu_v}{d|\mu_v|}=\frac{(1,\nabla v)}{\sqrt{1+|\nabla v|^2}}\quad\Leb\text{-a.e.\ in }U,\qquad\frac{d\mu_v}{d|\mu_v|}=\Big(0,\frac{dD^sv}{d|D^sv|}\Big)\quad|D^sv|\text{-a.e.}
\end{equation*}
By the positive $1$-homogeneity of $\tilde f$, the density of $\tilde f(d\mu_v/d|\mu_v|)\,|\mu_v|$ with respect to $\Leb$ is $\tilde f(1,\nabla v)=f(\nabla v)$, and its singular part is $\tilde f(0,dD^sv/d|D^sv|)\,|D^sv|=f^\infty(dD^sv/d|D^sv|)\,|D^sv|$. Hence
\begin{equation*}
G_U(v)=\int_U\tilde f\Big(\frac{d\mu_v}{d|\mu_v|}\Big)\,d|\mu_v|\,.
\end{equation*}
By (b), $\tilde f$ is lower semicontinuous, convex and positively $1$-homogeneous. Since $f\geq0$, also $f^\infty\geq0$, and therefore $\tilde f\geq0$ on $\R\times\R^d$. If $v_k\to v$ in $L^1(U;\R^N)$ and $\sup_k|Dv_k|(U)<\infty$, then $Dv_k\wsto Dv$ in $\M(U;\RNn)$ by fact (i) on functions of bounded variation above, and hence $\mu_{v_k}\wsto\mu_v$ in $\M(U;\R^{1+Nn})$. The claim follows from Theorem~\ref{thm:reshetnyak}, applied to $\mu_{v_k}$, $\mu_v$ and the integrand $\tilde f$, which does not depend on $x$.
\end{proof}

\section{Integrands and energies}\label{sec:functionals}

In this section, $\vp\colon\Omega\times\RNn\to\R$ denotes a Borel function, and $1\leq p\leq q<\infty$. We consider the following hypotheses.
\begin{enumerate}[leftmargin=3.6em]
\item[(C)] The function $\vp(x,\cdot)$ is convex for $\Leb$-a.e.\ $x\in\Omega$.
\item[(L$_q$)] There exist $\psi\in L^1(\Omega)$ with values in $[0,\infty)$ and $L\geq0$ such that
\begin{equation*}
|\vp(x,z)|\leq\psi(x)+L|z|^q\qquad\text{for all }(x,z)\in\Omega\times\RNn\,.
\end{equation*}
\item[(K$_p$)] There exist $\nu>0$ and $\ell\in\RNn$ such that
\begin{equation*}
\vp(x,z)\geq\nu|z|^p-\ell:z-\psi(x)\qquad\text{for all }(x,z)\in\Omega\times\RNn\,.
\end{equation*}
\item[(R)] For every $(x,z)\in\cOmega\times(\RNn\setminus\{0\})$ the limit
\begin{equation*}
\vp^\infty(x,z):=\lim_{\substack{\tilde x\to x,\ \tilde x\in\Omega\\ \tilde z\to z,\ t\downarrow0}}t\,\vp(\tilde x,\tilde z/t)
\end{equation*}
exists in $\R$, and we set $\vp^\infty(x,0):=0$ for $x\in\cOmega$.
\end{enumerate}
We write (L) and (K) for (L$_1$) and (K$_1$). For $\psi$, $L$, $\nu$ and $\ell$ as above, we denote by $\cI_{p,q}=\cI_{p,q}(\psi,L,\nu,\ell)$ the class of Borel functions $\vp$ which satisfy (C), (L$_q$) and (K$_p$) with these constants and which, in the case $p=1$, also satisfy $q=1$ and (R). We speak of \emph{linear growth} if $p=q=1$, of \emph{standard growth} if $1<p=q$, and of \emph{$(p,q)$-growth} if $1<p<q$. The mixed regime $p=1<q$ is excluded. If $p>1$, then $t\,\vp(x,z/t)\to\infty$ as $t\downarrow0$ for $z\neq0$, and (R) plays no role.

Hypotheses (L) and (R), together with the continuity of $\vp(x,\cdot)$ for a.e.\ $x$, which follows from (C), are the assumptions (Lin) and (Con) of~\cite{BS15}; condition (R) appears also in~\cite{BDSS19,Sch19}. It means that the lower limit defining the recession function in~\cite[(2.1)]{BS15} is a limit, and it implies that $\vp^\infty$ is jointly continuous (Lemma~\ref{lem:integrand}). If $\vp$ does not depend on $x$, then (R) follows from (L) and (C). Indeed, $\vp$ is then $L$-Lipschitz (see the proof of Lemma~\ref{lem:integrand}\,(b)), so that $|t\vp(\tilde z/t)-t\vp(z/t)|\leq L|\tilde z-z|$ for $t>0$, and $t\vp(z/t)$ converges as $t\downarrow0$ by Lemma~\ref{lem:perspective}\,(a). Hence $t\vp(\tilde z/t)$ has the same limit as $\tilde z\to z$ and $t\downarrow0$. Hypothesis (K$_p$) is a coercivity condition modulo the null Lagrangian $z\mapsto\ell:z$, cf.~\eqref{eq:nullLagrangian}; for Neumann conditions we require $\ell=0$.

\subsection{Linear growth}

\begin{lem}\label{lem:integrand}
Assume that $\vp$ satisfies \textup{(L)}, \textup{(C)} and \textup{(R)}.
\begin{enumerate}[label=(\alph*)]
\item The function $\vp^\infty$ is continuous on $\cOmega\times\RNn$, and $\vp^\infty(x,\cdot)$ is convex and positively $1$-homogeneous with $|\vp^\infty(x,z)|\leq L|z|$ for every $x\in\cOmega$. If also \textup{(K)} holds, then $\vp^\infty(x,z)\geq\nu|z|-\ell:z$ for all $(x,z)\in\cOmega\times\RNn$.
\item For $\Leb$-a.e.\ $x\in\Omega$, the function $\vp(x,\cdot)$ is $L$-Lipschitz, $\vp^\infty(x,\cdot)$ is its recession function in the sense of Lemma~\ref{lem:perspective}\,(a), and $\vp(x,z)\leq\vp(x,0)+\vp^\infty(x,z)$ for all $z\in\RNn$.
\item For every $\eta>0$ there exists $R_\eta\geq1$ such that $|\vp(x,z)-\vp^\infty(x,z)|\leq\eta|z|$ for all $x\in\Omega$ and $|z|\geq R_\eta$. Consequently, there exists $C_\eta\geq0$ such that
\begin{equation*}
\vp(x,z)\geq\vp^\infty(x,z)-\eta|z|-C_\eta\qquad\text{for }\Leb\text{-a.e.\ }x\in\Omega\text{ and all }z\in\RNn\,.
\end{equation*}
\end{enumerate}
\end{lem}

\begin{proof}
We prove (b) first, since the proof of (a) uses it.

(b) Let $x\in\Omega$ be such that $\vp(x,\cdot)$ is convex; by (C), a.e.\ $x$ has this property. We first bound the subgradients. Let $z\in\RNn$, and let $\zeta\neq0$ be a subgradient of the finite convex function $\vp(x,\cdot)$ at $z$. With $e:=\zeta/|\zeta|$ and $t>0$, the subgradient inequality and (L) give
\begin{equation*}
t|\zeta|=t\,\zeta:e\leq\vp(x,z+te)-\vp(x,z)\leq2\psi(x)+L|z+te|+L|z|\leq2\psi(x)+2L|z|+Lt\,.
\end{equation*}
Dividing by $t$ and letting $t\to\infty$ shows $|\zeta|\leq L$. If $z,w\in\RNn$ and $\zeta$ is a subgradient at $z$, then $\vp(x,z)-\vp(x,w)\leq\zeta:(z-w)\leq L|z-w|$. Exchanging $z$ and $w$, we see that $\vp(x,\cdot)$ is $L$-Lipschitz.

Choosing $\tilde x=x$ and $\tilde z=z$ in (R), we find $\vp^\infty(x,z)=\lim_{t\downarrow0}t\,\vp(x,z/t)$ for $z\neq0$, and both sides vanish for $z=0$. Thus $\vp^\infty(x,\cdot)$ is the recession function of $\vp(x,\cdot)$ from Lemma~\ref{lem:perspective}\,(a). The last assertion of (b) is the inequality $f(0+z)\leq f(0)+f^\infty(z)$ from Lemma~\ref{lem:perspective}\,(a) for $f=\vp(x,\cdot)$.

(a) \emph{Continuity at points with $z\neq0$.} Let $(x_j,z_j)\to(x,z)$ in $\cOmega\times\RNn$ with $z\neq0$; we may assume that $z_j\neq0$ for all $j$. By the definition of $\vp^\infty(x_j,z_j)$ as a limit, there are $\tilde x_j\in\Omega$, $\tilde z_j\in\RNn$ and $t_j\in(0,1/j)$ with
\begin{equation*}
|\tilde x_j-x_j|+|\tilde z_j-z_j|<\frac1j\qquad\text{and}\qquad\Big|t_j\,\vp\Big(\tilde x_j,\frac{\tilde z_j}{t_j}\Big)-\vp^\infty(x_j,z_j)\Big|<\frac1j\,.
\end{equation*}
Then $(\tilde x_j,\tilde z_j,t_j)\to(x,z,0)$, so that (R) at the point $(x,z)$ gives $t_j\vp(\tilde x_j,\tilde z_j/t_j)\to\vp^\infty(x,z)$. Hence $\vp^\infty(x_j,z_j)\to\vp^\infty(x,z)$.

\emph{Bounds, and continuity at $z=0$.} Let $x\in\cOmega$ and $z\neq0$. We choose $\tilde x_j\in\Omega$ with $\tilde x_j\to x$ and set $t_j:=1/(j(1+\psi(\tilde x_j)))$. Since $\psi$ is finite everywhere, $t_j>0$, and $t_j\to0$ and $t_j\psi(\tilde x_j)\to0$. By (L) and (K),
\begin{equation*}
\Big|t_j\,\vp\Big(\tilde x_j,\frac z{t_j}\Big)\Big|\leq t_j\psi(\tilde x_j)+L|z|\qquad\text{and}\qquad t_j\,\vp\Big(\tilde x_j,\frac z{t_j}\Big)\geq\nu|z|-\ell:z-t_j\psi(\tilde x_j)\,,
\end{equation*}
the second inequality being used only if (K) holds. Letting $j\to\infty$ and using (R), we obtain $|\vp^\infty(x,z)|\leq L|z|$ and $\vp^\infty(x,z)\geq\nu|z|-\ell:z$. For $z=0$ both bounds are trivial. In particular, $|\vp^\infty(x_j,z_j)|\leq L|z_j|\to0=\vp^\infty(x,0)$ whenever $(x_j,z_j)\to(x,0)$, so that $\vp^\infty$ is continuous at the points $(x,0)$.

\emph{Homogeneity and convexity.} For $c>0$ and $z\neq0$, we write the limit in (R) at the point $(x,cz)$ with $ct$ and $c\tilde z$ in place of $t$ and $\tilde z$. This gives $\vp^\infty(x,cz)=\lim ct\,\vp(\tilde x,\tilde z/t)=c\,\vp^\infty(x,z)$, where the limit is taken over $\tilde x\to x$, $\tilde z\to z$ and $t\downarrow0$. By (b), $\vp^\infty(x,\cdot)$ is the pointwise limit of the convex functions $t\,\vp(x,\cdot/t)$ for a.e.\ $x\in\Omega$, hence convex. The set of these points $x$ has full measure in the open set $\Omega$ and is therefore dense in $\cOmega$. For arbitrary $x\in\cOmega$ we choose points $x_j\to x$ from this set and pass to the limit in the convexity inequality for $\vp^\infty(x_j,\cdot)$, using the continuity of $\vp^\infty$.

(c) Suppose that the first assertion fails. Then there are $\eta>0$, $x_j\in\Omega$ and $z_j\in\RNn$ with $|z_j|\to\infty$ and $|\vp(x_j,z_j)-\vp^\infty(x_j,z_j)|>\eta|z_j|$. Set $t_j:=1/|z_j|$ and $e_j:=z_j/|z_j|$. After passing to a subsequence, $x_j\to x\in\cOmega$ and $e_j\to e$ with $|e|=1$. Multiplying by $t_j$ and using the $1$-homogeneity of $\vp^\infty$, we obtain
\begin{equation*}
\Big|t_j\,\vp\Big(x_j,\frac{e_j}{t_j}\Big)-\vp^\infty(x_j,e_j)\Big|>\eta\qquad\text{for all }j\,.
\end{equation*}
However, $t_j\vp(x_j,e_j/t_j)\to\vp^\infty(x,e)$ by (R) and $\vp^\infty(x_j,e_j)\to\vp^\infty(x,e)$ by (a), a contradiction.

For the second assertion, let $x$ be as in (b). If $|z|\geq R_\eta$, the first assertion gives the inequality with any $C_\eta\geq0$. Let $|z|<R_\eta$. We compare $z$ with a point of the sphere of radius $R_\eta$: there is $z'$ with $|z'|=R_\eta$ and $|z-z'|\leq R_\eta$, namely $z':=R_\eta z/|z|$ if $z\neq0$, and any $z'$ with $|z'|=R_\eta$ if $z=0$. By the Lipschitz continuity of $\vp(x,\cdot)$, the first assertion at $z'$, and the bound $|\vp^\infty(x,\cdot)|\leq L|\cdot|$ at $z'$ and at $z$,
\begin{align*}
\vp(x,z)&\geq\vp(x,z')-LR_\eta\geq\vp^\infty(x,z')-\eta R_\eta-LR_\eta\\
&\geq-(2L+\eta)R_\eta\geq\vp^\infty(x,z)-\eta|z|-(3L+\eta)R_\eta\,,
\end{align*}
so that $C_\eta:=(3L+\eta)R_\eta$ has the required property.
\end{proof}

\begin{rem}
By Lemma~\ref{lem:integrand}\,(b) and (c), hypothesis (R) implies that there is $c\geq0$ with $|\vp(x,z)|\leq c+L|z|$ for a.e.\ $x\in\Omega$ and all $z\in\RNn$. Indeed, let $R_1$ be as in (c) with $\eta=1$, and let $|z'|=R_1$. Then $|\vp(x,z')|\leq|\vp^\infty(x,z')|+R_1\leq(L+1)R_1$ for all $x\in\Omega$. By (b), $\vp(x,\cdot)$ is $L$-Lipschitz for a.e.\ $x$, so that $|\vp(x,0)|\leq c:=(2L+1)R_1$ and $|\vp(x,z)|\leq c+L|z|$. We may redefine $\vp(x,\cdot):=\vp^\infty(x,\cdot)$ on a Borel null set containing the exceptional set. This preserves (R), since $t\vp^\infty(\tilde x,\tilde z/t)=\vp^\infty(\tilde x,\tilde z)\to\vp^\infty(x,z)$ as $\tilde x\to x$ and $\tilde z\to z$. Hence the function $\psi$ in (L) could be replaced by a constant. We keep the formulation with $\psi\in L^1(\Omega)$, which is that of~\cite{BS15}.
\end{rem}

\subsection{Energies}

\begin{defn}\label{def:functional}
Let $\bc\in\{\Dir,\Neu\}$.
\begin{enumerate}[label=(\alph*)]
\item Let $\vp$ satisfy (L), (C) and (R). We define $\Phi^\bc\colon L^1(\Omega;\R^N)\to(-\infty,\infty]$ by
\begin{equation*}
\Phi^\bc(u):=\int_\Omega\vp(x,\nabla u)\,dx+\int_{\cOmega}\vp^\infty\Big(x,\frac{dD^s_\bc u}{d|D^s_\bc u|}\Big)\,d|D^s_\bc u|\qquad\text{if }u\in\BV(\Omega;\R^N)\,,
\end{equation*}
and $\Phi^\bc(u):=\infty$ otherwise. We also define $F^\bc(u):=\int_\Omega\vp(x,\nabla u)\,dx$ for $u\in W^{1,1}_\bc$ and $F^\bc(u):=\infty$ for $u\in L^1(\Omega;\R^N)\setminus W^{1,1}_\bc$.
\item Let $p>1$ and $\vp\in\cI_{p,q}$. We define $\Phi^\bc\colon L^1(\Omega;\R^N)\to(-\infty,\infty]$ by
\begin{equation*}
\Phi^\bc(u):=\int_\Omega\vp(x,\nabla u)\,dx\qquad\text{if }u\in W^{1,p}_\bc\,,
\end{equation*}
and $\Phi^\bc(u):=\infty$ otherwise.
\end{enumerate}
For $r\in[1,\infty)$ we regard the restriction of $\Phi^\bc$ to $L^r(\Omega;\R^N)$ as a functional on $L^r(\Omega;\R^N)$ and denote it by the same symbol. We call $\Phi^\bc$ the \emph{energy} of $\vp$.
\end{defn}

In (b), the integral is well defined in $(-\infty,\infty]$, since $\vp(x,\nabla u)\geq-\ell:\nabla u-\psi$, and it is finite for $u\in W^{1,q}_\bc$. In (a), $D^s_\Dir u$ equals $D^su$ in $\Omega$ and $-(\Tr u\otimes\nu_\Omega)\,\Haus$ on $\partial\Omega$ by~\eqref{eq:zeroext}. Since $\vp^\infty(x,\cdot)$ is positively $1$-homogeneous, the two functionals are related by
\begin{equation*}
\Phi^\Dir(u)=\Phi^\Neu(u)+\int_{\partial\Omega}\vp^\infty\big(x,-\Tr u\otimes\nu_\Omega\big)\,d\Haus\qquad\text{for }u\in\BV(\Omega;\R^N)\,,
\end{equation*}
so that $\Phi^\Dir$ penalizes the violation of the boundary condition, and $\Phi^\bc=F^\bc$ on $W^{1,1}_\bc$. For instance, if $\vp(x,z)=|z|$, then $\Phi^\Neu(u)=|Du|(\Omega)$ and $\Phi^\Dir(u)=|Du|(\Omega)+\int_{\partial\Omega}|\Tr u|\,d\Haus$, which are the energies of the total variation flow with Neumann and Dirichlet boundary conditions, respectively~\cite{ABCM01a,ABCM01b,ACM04}.

We next derive bounds for $\Phi^\bc$ from above and from below. Let $\vp\in\cI_{1,1}$, with $\ell=0$ if $\bc=\Neu$. We integrate (L) and (K) with $z=\nabla u$ over $\Omega$, and the bounds in Lemma~\ref{lem:integrand}\,(a) with $z=dD^s_\bc u/d|D^s_\bc u|$ with respect to $|D^s_\bc u|$. The terms with $\ell$ add up to $-\int_{\cOmega}\ell:dD_\bc u$, which vanishes by~\eqref{eq:nullLagrangian} if $\bc=\Dir$ and since $\ell=0$ if $\bc=\Neu$. This yields
\begin{equation}\label{eq:coercive}
\nu V^\bc(u)-\|\psi\|_{L^1(\Omega)}\leq\Phi^\bc(u)\leq\|\psi\|_{L^1(\Omega)}+LV^\bc(u)\qquad\text{for }u\in\BV(\Omega;\R^N)\,.
\end{equation}
If $p>1$ and $\vp\in\cI_{p,q}$, with $\ell=0$ if $\bc=\Neu$, then we integrate (L$_q$) and (K$_p$) with $z=\nabla u$, and the term with $\ell$ vanishes for the same reason. This yields
\begin{equation}\label{eq:coercive-p}
\nu\|\nabla u\|^p_{L^p(\Omega)}-\|\psi\|_{L^1(\Omega)}\leq\Phi^\bc(u)\leq\|\psi\|_{L^1(\Omega)}+L\|\nabla u\|^q_{L^q(\Omega)}\qquad\text{for }u\in W^{1,p}_\bc\,.
\end{equation}
We set $V^\bc(u):=\infty$ for $u\in L^1(\Omega;\R^N)\setminus\BV(\Omega;\R^N)$. For $u\in W^{1,p}_\bc$ we have $V^\bc(u)=\|\nabla u\|_{L^1}\leq\Leb(\Omega)+\|\nabla u\|^p_{L^p}$, since $|z|\leq1+|z|^p$. Hence both estimates imply
\begin{equation}\label{eq:coercive-V}
\nu V^\bc(u)\leq\Phi^\bc(u)+\|\psi\|_{L^1(\Omega)}+\nu\,\Leb(\Omega)\qquad\text{for all }u\in L^1(\Omega;\R^N)\,;
\end{equation}
moreover,~\eqref{eq:coercive} and~\eqref{eq:coercive-p} give $\Phi^\bc\geq-\|\psi\|_{L^1(\Omega)}$. Convexity and lower semicontinuity of $\Phi^\bc$ will be established in Corollary~\ref{cor:lsc}.

\subsection{Density in energy}

The upper bound in our main result requires that the energy of the limit integrand is approximated by its values on Lipschitz maps.

\begin{defn}\label{def:density}
Let $\vp\in\cI_{p,q}$ and $\bc\in\{\Dir,\Neu\}$, with $\ell=0$ if $\bc=\Neu$, and let $\Phi^\bc$ be the energy of $\vp$.
We say that $\vp$ satisfies (D) if for every $u\in L^1(\Omega;\R^N)$ with $\Phi^\bc(u)<\infty$ there exist $w_j\in\Lip_\bc$, $j\in\N$, such that $w_j\to u$ in $L^1(\Omega;\R^N)$, $w_j\to u$ in $L^2(\Omega;\R^N)$ if $u\in L^2(\Omega;\R^N)$, and $\Phi^\bc(w_j)\to\Phi^\bc(u)$.
\end{defn}

\begin{rem}[Lavrentiev phenomenon]\label{rem:Dgeneral}
In its original form~\cite{Lav27}, the Lavrentiev phenomenon is a strict inequality between the infima of a variational problem over Sobolev maps and over regular maps with the same boundary values. More generally, it means that the energy differs from the lower semicontinuous envelope of its restriction to regular maps, and the difference can be described by relaxation~\cite{BM92}. Since $\Phi^\bc$ is lower semicontinuous on $L^1(\Omega;\R^N)$ by Corollary~\ref{cor:lsc}, the part of (D) which concerns $L^1$-convergence states that $\Phi^\bc$ coincides with the lower semicontinuous envelope in $L^1(\Omega;\R^N)$ of its restriction to $\Lip_\bc$. Thus (D) excludes the Lavrentiev phenomenon.

For $p=q$, and for autonomous integrands on star-shaped domains, the phenomenon does not occur by Proposition~\ref{prop:density} below. For $1<p<q$, however, (D) cannot be proved for all $x$-dependent $\vp\in\cI_{p,q}$, since the phenomenon occurs for suitable such integrands, already for $N=1$ and $n\geq2$: for double phase integrands $|z|^p+a(x)|z|^q$ with a weight $a\geq0$ which is not regular enough compared with $q-p$, and for variable exponent integrands $|z|^{p(x)}$ with a discontinuous or merely continuous exponent, see~\cite{Zhi87,ELM04,BDS20,BCDM24}. In the proof of Proposition~\ref{prop:density}, the Lipschitz approximations are obtained by averaging in space. If $\vp(x,\cdot)$ grows like $|z|^p$ at some points and like $|z|^q$ at nearby points, averaging can move large gradients from the former to the latter, and the energy of the averaged maps need not remain bounded. This is excluded if $p=q$, and, for autonomous integrands, by Jensen's inequality.

For double phase integrands with $a\in C^{0,\alpha}(\cOmega)$, the phenomenon does not occur if $q\leq p+\alpha\max\{1,p/n\}$~\cite{BGS22}, and this range is sharp for $p\leq n$~\cite{BDS20}, see also~\cite{BCDM24}; for weights $a\geq0$ of class $C^{k,\alpha}$ in a neighborhood of $\cOmega$, the same holds with the range $q\leq p+(k+\alpha)\max\{1,p/n\}$~\cite{Bor25}, see also~\cite{BJK26} for matrix-valued weights.

For general $x$-dependent integrands, the phenomenon is excluded by balance conditions between the oscillation in $x$ and the growth in $z$: in the scalar case, even for integrands $f(x,u,\nabla u)$ not convex in~$u$ and without doubling conditions~\cite{BBCLM}, and for convex vectorial integrands under conditions on $p$, $q$, $n$ and the dependence on $x$~\cite{KRS25}. For autonomous integrands, it is excluded in the scalar case~\cite{Bou23} and, under such conditions, in the vectorial case~\cite{KRS25}. These results do not directly give (D), which requires approximation by maps in $\Lip_\bc$ in $L^1$ and in $L^2$, for Dirichlet and for Neumann conditions.

Parabolic problems in the absence of the phenomenon were studied in anisotropic Musielak--Orlicz spaces under a balance condition~\cite{CGZG19}, and local approximation by smooth maps with convergence of the energies, under bounds on $q-p$, was obtained for parabolic double phase problems~\cite{KKO26}. When the phenomenon occurs, conforming finite element methods may fail to approximate the minimizers, whereas the nonconforming Crouzeix--Raviart method converges to a global minimizer~\cite{BOS22}; this mirrors the dependence of the limit on the approximation discussed in Remark~\ref{rem:lavrentiev}. For a survey of problems with nonstandard growth, see~\cite{MR21}.

In view of the results recalled in this remark, we keep (D) as a hypothesis. For integrands comparable to double phase integrands, in the range of~\cite{BGS22,BCDM24}, we verify it in Section~\ref{sec:doublephase}.
\end{rem}

Hypothesis (D) holds in the following three cases; double phase integrands are treated in Section~\ref{sec:doublephase}. For the flows, we also need approximations of maps which depend on time. We show in Lemma~\ref{lem:timeapprox} that (D) provides them.

\begin{prop}\label{prop:density}
Let $\vp\in\cI_{p,q}$ and $\bc\in\{\Dir,\Neu\}$, with $\ell=0$ if $\bc=\Neu$. Then $\vp$ satisfies (D) in each of the following cases.
\begin{enumerate}[label=(\alph*)]
\item $p=q=1$.
\item $1<p=q$.
\item $1<p\leq q$, the function $\vp$ does not depend on $x$, and $\Omega$ is star-shaped with respect to a ball.
\end{enumerate}
\end{prop}

\begin{proof}[Proof of~\textup{(a)}]
If $\Phi^\bc(u)<\infty$, then $u\in\BV(\Omega;\R^N)$ by Definition~\ref{def:functional}\,(a). Hence it suffices to find, for every $u\in\BV(\Omega;\R^N)$, maps $w_j\in\Lip_\bc$ with $w_j\to u$ in $L^1(\Omega;\R^N)$, with $w_j\to u$ in $L^2(\Omega;\R^N)$ if $u\in L^2(\Omega;\R^N)$, and with $\Phi^\bc(w_j)\to\Phi^\bc(u)$. The convergence of the energies is deduced from a convergence of the derivatives which is stronger than weak$^*$ convergence, and which we recall first.

We use a version of Reshetnyak's continuity theorem due to Kristensen and Rindler~\cite{KR10a,KR12}, in the form of~\cite[Theorem~3.10]{BS15}, which applies under (L), (C), (R) and $\Leb(\partial\Omega)=0$. We say that $\mu_j\in\M(\cOmega;\RNn)$ converges to $\mu\in\M(\cOmega;\RNn)$ \emph{area-strictly} if $\mu_j\wsto\mu$ in $\M(\cOmega;\RNn)$ and $|(\Leb\llcorner\Omega,\mu_j)|(\cOmega)\to|(\Leb\llcorner\Omega,\mu)|(\cOmega)$, where $(\Leb\llcorner\Omega,\mu)\in\M(\cOmega;\R^{1+Nn})$. As in the proof of Lemma~\ref{lem:perspective}\,(c),
\begin{equation*}
|(\Leb\llcorner\Omega,\mu)|(\cOmega)=\int_\Omega\sqrt{1+\Big|\frac{d\mu^a}{d\Leb}\Big|^2}\,dx+|\mu^s|(\cOmega)\,,
\end{equation*}
which for $N=1$ and $\mu=D_\Neu u$ is the area of the graph of $u$. The theorem states that area-strict convergence implies
\begin{equation}\label{eq:reshetnyak-cont}
\begin{split}
&\int_\Omega\vp\Big(x,\frac{d\mu_j^a}{d\Leb}\Big)\,dx+\int_{\cOmega}\vp^\infty\Big(x,\frac{d\mu_j^s}{d|\mu_j^s|}\Big)\,d|\mu_j^s|\\
&\qquad\longrightarrow\int_\Omega\vp\Big(x,\frac{d\mu^a}{d\Leb}\Big)\,dx+\int_{\cOmega}\vp^\infty\Big(x,\frac{d\mu^s}{d|\mu^s|}\Big)\,d|\mu^s|\qquad\text{as }j\to\infty\,.
\end{split}
\end{equation}
For $\mu=D_\bc u$ with $u\in\BV(\Omega;\R^N)$, we have $\mu^a=\nabla u\,\Leb\llcorner\Omega$ and $\mu^s=D^s_\bc u$, so that the right-hand side of~\eqref{eq:reshetnyak-cont} equals $\Phi^\bc(u)$. In particular, $\Phi^\bc(w_j)\to\Phi^\bc(u)$ whenever $D_\bc w_j\to D_\bc u$ area-strictly.

\emph{Step 1: Dirichlet case, approximation in $L^1$.} Bounded Lipschitz domains satisfy the condition (Per) of~\cite{BS15,Sch15}. By~\cite[Lemma~3.12]{BS15}, which is based on~\cite[Theorem~1.2]{Sch15}, applied with zero boundary datum and weight identically $1$, there exist $w_j\in C^\infty_c(\Omega;\R^N)\subset\Lip_\Dir$ with $w_j\to u$ in $L^1(\Omega;\R^N)$ and $D_\Dir w_j\to D_\Dir u$ area-strictly. By~\eqref{eq:reshetnyak-cont}, $\Phi^\Dir(w_j)\to\Phi^\Dir(u)$.

\emph{Step 2: Dirichlet case, approximation in $L^2$.} Let $u\in\BV(\Omega;\R^N)\cap L^2(\Omega;\R^N)$, and let $w_j\in C^\infty_c(\Omega;\R^N)$ be as in Step 1. We obtain approximations in $L^2$ by truncating the maps $w_j$. For $v\in\BV(\Omega;\R^N)$ let
\begin{equation*}
\mathcal A(v):=|(\Leb\llcorner\Omega,D_\Dir v)|(\cOmega)\,,\qquad\text{so that}\qquad\mathcal A(v)=\int_\Omega\sqrt{1+|\nabla v|^2}\,dx\quad\text{for }v\in\Lip_\Dir\,.
\end{equation*}
For $m\in\N$ let $P_m$ be the projection from Section~\ref{sec:prelim}. Then $P_m\circ w_j\in\Lip_\Dir$, and $|\nabla(P_m\circ w_j)|\leq|\nabla w_j|$ a.e.\ by~\eqref{eq:truncation}. Hence $\mathcal A(P_m\circ w_j)\leq\mathcal A(w_j)$ for all $j$ and $m$.

For fixed $m$, the maps $P_m\circ w_j$ converge to $P_m\circ u$ in $L^1(\Omega;\R^N)$ as $j\to\infty$. Since $|P_m\circ w_j-P_m\circ u|\leq2m$, we have $\|P_m\circ w_j-P_m\circ u\|_{L^2}^2\leq2m\,\|P_m\circ w_j-P_m\circ u\|_{L^1}$, and they also converge in $L^2(\Omega;\R^N)$. Moreover, $\mathcal A(w_j)\to\mathcal A(u)$ by Step 1. We can therefore choose $j_m$ such that $v_m:=P_m\circ w_{j_m}$ satisfies
\begin{equation*}
\|v_m-P_m\circ u\|_{L^2}\leq\frac1m\qquad\text{and}\qquad\mathcal A(v_m)\leq\mathcal A(u)+\frac1m\,.
\end{equation*}
By dominated convergence with the majorant $|u|\in L^2(\Omega)$, $P_m\circ u\to u$ in $L^2(\Omega;\R^N)$ as $m\to\infty$, and hence $v_m\to u$ in $L^2$ and in $L^1$. It remains to show that $D_\Dir v_m\to D_\Dir u$ area-strictly.

Since $\overline v_m\to\overline u$ in $L^1(\R^n;\R^N)$, an integration by parts gives $\int\zeta\,dD\overline v_m\to\int\zeta\,dD\overline u$ for every $\zeta\in C^1_c(\R^n)$. The measures $D\overline v_m$ are concentrated on $\cOmega$, and they are bounded, since $|D_\Dir v_m|(\cOmega)\leq\mathcal A(v_m)$. As every function in $C(\cOmega)$ is a uniform limit of restrictions of functions in $C^1_c(\R^n)$, it follows that $D_\Dir v_m\wsto D_\Dir u$ in $\M(\cOmega;\RNn)$, and hence $(\Leb\llcorner\Omega,D_\Dir v_m)\wsto(\Leb\llcorner\Omega,D_\Dir u)$ in $\M(\cOmega;\R^{1+Nn})$. The total variation is lower semicontinuous with respect to weak$^*$ convergence, so that $\mathcal A(u)\leq\liminf_m\mathcal A(v_m)$. Since $\limsup_m\mathcal A(v_m)\leq\mathcal A(u)$ by the choice of $j_m$, we obtain $\mathcal A(v_m)\to\mathcal A(u)$. Thus $D_\Dir v_m\to D_\Dir u$ area-strictly, and $\Phi^\Dir(v_m)\to\Phi^\Dir(u)$ by~\eqref{eq:reshetnyak-cont}.

\emph{Step 3: Neumann case, mollification of extensions.} For Neumann conditions we extend the maps to $\R^n$ without creating a jump across $\partial\Omega$, and then mollify. We use the bounded linear extension operator $E\colon\BV(\Omega;\R^N)\to\BV(\R^n;\R^N)$ of~\cite[Lemma~2.5]{Sch19}. It maps $L^2\cap\BV$ into $L^2\cap\BV$, and $|DEv|(\partial\Omega)=0$ for all $v\in\BV(\Omega;\R^N)$. We claim: \emph{if $w\in\BV(\R^n;\R^N)$ with $|Dw|(\partial\Omega)=0$ and $w_\eps:=w*\rho_\eps$, then $D_\Neu(w_\eps|_\Omega)\to D_\Neu(w|_\Omega)$ area-strictly as $\eps\downarrow0$, and consequently $\Phi^\Neu(w_\eps|_\Omega)\to\Phi^\Neu(w|_\Omega)$.}

Let $\mu:=(\Leb,Dw)$, a locally finite $\R^{1+Nn}$-valued Radon measure on $\R^n$. Since $\Leb*\rho_\eps=\Leb$ and $Dw_\eps=Dw*\rho_\eps$, we have $(\Leb,Dw_\eps)=\mu*\rho_\eps$. We first prove weak$^*$ convergence on $\cOmega$. Let $\zeta\in C(\cOmega)$, and let $\tilde\zeta$ be a continuous extension of $\zeta$ to $\R^n$ with compact support. Since $\rho_\eps$ is radially symmetric, Fubini's theorem gives
\begin{equation*}
\int_{\cOmega}\zeta\,d(\mu*\rho_\eps)=\int_{\R^n}\big((\mathbf 1_{\cOmega}\tilde\zeta)*\rho_\eps\big)\,d\mu\longrightarrow\int_{\cOmega}\zeta\,d\mu\qquad\text{as }\eps\downarrow0\,.
\end{equation*}
To justify the convergence, we note that $\mathbf 1_{\cOmega}\tilde\zeta$ is continuous at every point of $\R^n\setminus\partial\Omega$, so that $(\mathbf 1_{\cOmega}\tilde\zeta)*\rho_\eps\to\mathbf 1_{\cOmega}\tilde\zeta$ on $\R^n\setminus\partial\Omega$. The exceptional set satisfies $|\mu|(\partial\Omega)=0$, because $\Leb(\partial\Omega)=0$ and $|Dw|(\partial\Omega)=0$. For $\eps\leq1$ the functions are bounded by $\sup|\tilde\zeta|$ and vanish outside a fixed bounded set, so that dominated convergence applies. Hence $(\mu*\rho_\eps)\llcorner\cOmega\wsto\mu\llcorner\cOmega$ in $\M(\cOmega;\R^{1+Nn})$. Neither $\mu*\rho_\eps$ nor $\mu$ charges $\partial\Omega$, so that these restrictions are $(\Leb\llcorner\Omega,D_\Neu(w_\eps|_\Omega))$ and $(\Leb\llcorner\Omega,D_\Neu(w|_\Omega))$. In particular, $D_\Neu(w_\eps|_\Omega)\wsto D_\Neu(w|_\Omega)$ in $\M(\cOmega;\RNn)$.

We next prove the convergence of the total variations. We have $|\mu*\rho_\eps|\leq|\mu|*\rho_\eps$. The function $\mathbf 1_{\cOmega}*\rho_\eps$ is bounded by $1$, and it vanishes at all points whose distance from $\cOmega$ is larger than $\eps$. By Fubini's theorem,
\begin{equation*}
|\mu*\rho_\eps|(\cOmega)\leq|\mu|(\{x:\operatorname{dist}(x,\cOmega)\leq\eps\})\to|\mu|(\cOmega)\qquad\text{as }\eps\downarrow0\,,
\end{equation*}
since these sets decrease to $\cOmega$ and $|\mu|$ is finite on bounded sets. Conversely, $(\mu*\rho_\eps)\llcorner\Omega\wsto\mu\llcorner\Omega$ in $\M(\Omega;\R^{1+Nn})$ by the first part, and Theorem~\ref{thm:reshetnyak} on $\Omega$ with the integrand $|\cdot|$ gives $\liminf_\eps|\mu*\rho_\eps|(\Omega)\geq|\mu|(\Omega)$. Since $|\mu*\rho_\eps|(\partial\Omega)=0=|\mu|(\partial\Omega)$, we obtain
\begin{equation*}
|(\Leb\llcorner\Omega,D_\Neu(w_\eps|_\Omega))|(\cOmega)=|\mu*\rho_\eps|(\cOmega)\to|\mu|(\cOmega)=|(\Leb\llcorner\Omega,D_\Neu(w|_\Omega))|(\cOmega)\,.
\end{equation*}
This proves the area-strict convergence, and the convergence of the energies follows from~\eqref{eq:reshetnyak-cont}.

\emph{Step 4: Neumann case, conclusion.} Let $u\in\BV(\Omega;\R^N)$, $w:=Eu$ and $w_j:=(w*\rho_{\eps_j})|_\Omega$ for $\eps_j\downarrow0$. Since $w\in L^1(\R^n;\R^N)$, the gradients $\nabla(w*\rho_{\eps_j})=w*\nabla\rho_{\eps_j}$ are bounded, so that $w_j\in\Lip_\Neu$. Moreover, $w_j\to u$ in $L^1$, and in $L^2$ if $u\in L^2$, because then $w\in L^2(\R^n;\R^N)$. Since $|Dw|(\partial\Omega)=0$ and $w|_\Omega=u$, the claim of Step 3 gives $\Phi^\Neu(w_j)\to\Phi^\Neu(u)$.
\end{proof}

\begin{proof}[Proof of~\textup{(b)}]
Let $1<p=q$. For $t\in(0,t_0]$ let $T_t:=T^\bc_t$ be the operators of Lemma~\ref{lem:translation}. They converge strongly to the identity in $W^{1,p}_\bc$, and for $p=q$ the energy is continuous with respect to this convergence. We prove the latter first.

\emph{Step 1: Continuity of the energy.} We claim: \emph{if $w_j,w\in W^{1,p}_\bc$ and $w_j\to w$ in $W^{1,p}(\Omega;\R^N)$, then $\Phi^\bc(w_j)\to\Phi^\bc(w)$.} Let a subsequence be given. By~\cite[Theorem~4.9]{Bre11}, a further subsequence satisfies $\nabla w_j\to\nabla w$ a.e.\ and $|\nabla w_j|\leq h$ a.e.\ for some $h\in L^p(\Omega)$. Since $\vp(x,\cdot)$ is convex and finite, and hence continuous, for a.e.\ $x$, we have $\vp(x,\nabla w_j)\to\vp(x,\nabla w)$ a.e. By (L$_p$), $|\vp(x,\nabla w_j)|\leq\psi+Lh^p\in L^1(\Omega)$. Dominated convergence gives $\Phi^\bc(w_j)\to\Phi^\bc(w)$ along the further subsequence. Since the first subsequence was arbitrary, the whole sequence converges.

\emph{Step 2: Hypothesis \textup{(D)}.} Let $\Phi^\bc(u)<\infty$. Then $u\in W^{1,p}_\bc$ by Definition~\ref{def:functional}\,(b). Let $t_j\downarrow0$ in $(0,t_0]$ and $w_j:=T_{t_j}u\in\Lip_\bc$. By Lemma~\ref{lem:translation}\,(a) and (b), $w_j\to u$ in $W^{1,p}$, in $L^1$, and in $L^2$ if $u\in L^2$. By Step 1, $\Phi^\bc(w_j)\to\Phi^\bc(u)$.
\end{proof}

\begin{proof}[Proof of~\textup{(c)}]
Let $\vp(x,z)=\vp_0(z)$ for all $x$, and let $\Omega$ be star-shaped with respect to $B_\varrho(x_0)$. For $p<q$ the energy need not be continuous with respect to convergence in $W^{1,p}$. Instead, we use the operators $S^\bc_\lambda$ of Lemma~\ref{lem:dilation}, along which the integrals of convex functions of the gradient converge.

\emph{Step 1: Reduction to a nonnegative integrand.} By (K$_p$), $\vp_0(z)+\ell:z\geq\nu|z|^p-\psi(x)$ for all $x\in\Omega$, and therefore $\vp_0(z)+\ell:z\geq\nu|z|^p-\operatorname*{ess\,inf}\psi$. Hence $c_\vp:=\max\{0,-\inf_z(\vp_0(z)+\ell:z)\}$ is finite, and $f(z):=\vp_0(z)+\ell:z+c_\vp$ is convex and nonnegative. The additional linear term does not change the energy: if $\bc=\Dir$, then $\int_\Omega\ell:\nabla v\,dx=0$ for $v\in W^{1,1}_\Dir$ by~\eqref{eq:nullLagrangian}, and if $\bc=\Neu$, then $\ell=0$. Hence
\begin{equation*}
\Phi^\bc(v)=\int_\Omega f(\nabla v)\,dx-c_\vp\Leb(\Omega)\qquad\text{for }v\in W^{1,p}_\bc\,.
\end{equation*}

\emph{Step 2: Hypothesis \textup{(D)}.} Let $\Phi^\bc(u)<\infty$. Then $u\in W^{1,p}_\bc$. Let $S_\lambda:=S^\bc_\lambda$, $\lambda\in[\frac12,1)$, be the operators of Lemma~\ref{lem:dilation}, let $\lambda_j\uparrow1$, and set $w_j:=S_{\lambda_j}u\in\Lip_\bc$. By Lemma~\ref{lem:dilation}\,(a), $w_j\to u$ in $L^1$, and in $L^2$ if $u\in L^2$. By Lemma~\ref{lem:dilation}\,(b), $\int_\Omega f(\nabla w_j)\,dx\to\int_\Omega f(\nabla u)\,dx$. Since $\Lip_\bc\subset W^{1,p}_\bc$, the formula of Step 1 applies to $w_j$ and to $u$, and we conclude that $\Phi^\bc(w_j)\to\Phi^\bc(u)$.
\end{proof}

\subsection{Double phase integrands}\label{sec:doublephase}

By Remark~\ref{rem:Dgeneral}, (D) fails for some $x$-dependent integrands with $1<p<q$. We now verify (D) for integrands which are comparable to a double phase integrand $|z|^p+a(x)|z|^q$, in the range of exponents of~\cite{BGS22,BCDM24}. The approximations are obtained by averaging in space, after a truncation. The increase of $a$ over the averaging distance is compensated by a pointwise bound for the gradients of the averaged maps. These two steps, the reduction to bounded maps and the bound for the gradients in terms of the supremum norm, are those of~\cite{BGS22}. There, the regularization combines a dilation on star-shaped subdomains with a mollification. We use instead the operators $T^\bc_t$ of Lemma~\ref{lem:translation}, which translate and mollify the pieces of a partition of unity and are available for Neumann conditions as well.

The next lemma complements Lemma~\ref{lem:translation}. It shows that $|\nabla T^\bc_tv(x)|$ is bounded by an average of $|v|+|\nabla v|$ over points of $\Omega$ close to $x$, and that it cannot grow too fast as $t\downarrow0$.

\begin{lem}\label{lem:pointwise}
Let $t_0$ and $T^\bc_t$ be as in Lemma~\ref{lem:translation}. After enlarging $C_\Omega$, there are Borel probability measures $\mu^\bc_t$ on $\R^n$, $t\in(0,t_0]$, which are concentrated on $\overline{B}_{2t}(0)$, such that the averages
\begin{equation*}
M^\bc_th(x):=\int_{\R^n}h(x+y)\,d\mu^\bc_t(y)\,,\qquad h\in L^1(\R^n)\,,
\end{equation*}
have the following properties.
\begin{enumerate}[label=(\alph*)]
\item If $v\in W^{1,1}_\bc$ and $g:=|v|+|\nabla v|$ in $\Omega$, $g:=0$ in $\R^n\setminus\Omega$, then $|\nabla T^\bc_tv|\leq C_\Omega M^\bc_tg$ a.e.\ in $\Omega$ for every $t\in(0,t_0]$.
\item $M^\bc_th\to h$ in $L^1(\R^n)$ as $t\downarrow0$ for every $h\in L^1(\R^n)$.
\item Let $t\in(0,t_0]$ and $p\in[1,\infty)$. Then $\|\nabla T^\bc_tv\|_{L^\infty}\leq C_\Omega t^{-n/p}\|v\|_{W^{1,p}}$ for $v\in W^{1,p}_\bc$, and $\|\nabla T^\bc_tv\|_{L^\infty}\leq C_\Omega t^{-1}\|v\|_{L^\infty}$ for $v\in L^\infty(\Omega;\R^N)$.
\end{enumerate}
\end{lem}

\begin{proof}
We use the notation of the proof of Lemma~\ref{lem:translation}: $e_1,\dots,e_m$ are the unit vectors associated with the sets $U_1,\dots,U_m$ which cover $\partial\Omega$, $e_0=0$, $\eta_0,\dots,\eta_m$ is the partition of unity, and $\delta=\kappa t$ with $\kappa\leq\frac12$. We set $\varsigma:=-1$ if $\bc=\Dir$ and $\varsigma:=1$ if $\bc=\Neu$, so that both formulas in~\eqref{eq:gradient-rep} have the argument $x-y+\varsigma te_i$. Let $\mu^\bc_t$ be the average of the $m+1$ probability measures which are the images of $\rho_\delta\,\Leb$ under the maps $y\mapsto\varsigma te_i-y$, $i=0,\dots,m$. Since $|\varsigma te_i-y|\leq t+\delta\leq2t$ for $|y|\leq\delta$, $\mu^\bc_t$ is concentrated on $\overline{B}_{2t}(0)$, and for $h\geq0$ we have
\begin{equation}\label{eq:average}
\sum_{i=0}^m\int_{\R^n}\rho_\delta(y)\,h(x-y+\varsigma te_i)\,dy=(m+1)\,M^\bc_th(x)\,.
\end{equation}

(a) By~\eqref{eq:gradient-rep}, $\nabla T^\bc_tv(x)=\sum_i\int\rho_\delta(y)\,G_i(x-y+\varsigma te_i)\,dy$ for a.e.\ $x\in\Omega$, where $G_i=\mathbf 1_\Omega\nabla(\eta_iv)$ satisfies $|G_i|\leq(1+\max_j\|\nabla\eta_j\|_{L^\infty})\,g$. The claim follows from~\eqref{eq:average} with $h=g$.

(b) By Fubini's theorem, $\|M^\bc_th-h\|_{L^1(\R^n)}\leq\int\|h(\cdot+y)-h\|_{L^1(\R^n)}\,d\mu^\bc_t(y)\leq\sup_{|y|\leq2t}\|h(\cdot+y)-h\|_{L^1(\R^n)}$, and the right-hand side tends to zero as $t\downarrow0$.

(c) For the first bound, let $p'$ be the conjugate exponent of $p$. By~\eqref{eq:gradient-rep} and H\"older's inequality, $|\nabla T^\bc_tv|\leq\sum_i\|\rho_\delta\|_{L^{p'}}\|G_i\|_{L^p}$. Here $\|G_i\|_{L^p}\leq(1+\max_j\|\nabla\eta_j\|_{L^\infty})\,\|g\|_{L^p}\leq2(1+\max_j\|\nabla\eta_j\|_{L^\infty})\,\|v\|_{W^{1,p}}$, and, since $\|\rho_\delta\|_{L^{p'}}\leq\|\rho_\delta\|_{L^1}^{1-1/p}\|\rho_\delta\|_{L^\infty}^{1/p}$, $\|\rho_\delta\|_{L^1}=1$ and $\|\rho_\delta\|_{L^\infty}=\delta^{-n}\|\rho\|_{L^\infty}$,
\begin{equation*}
\|\rho_\delta\|_{L^{p'}}\leq\|\rho_\delta\|_{L^\infty}^{1/p}\leq(\kappa t)^{-n/p}\max\{1,\|\rho\|_{L^\infty}\}\leq\kappa^{-n}\max\{1,\|\rho\|_{L^\infty}\}\,t^{-n/p}\,.
\end{equation*}
Summing over $i$ gives the first bound. For the second bound, we let the derivative fall on the mollifier: $\nabla(\rho_\delta*f)=(\nabla\rho_\delta)*f$ for $f\in L^1(\R^n;\R^N)$. Since $\nabla\rho_\delta(x)=\delta^{-n-1}(\nabla\rho)(x/\delta)$ and $|\eta_i\overline v|\leq\|v\|_{L^\infty}$, each of the $m+1$ terms of $\nabla T^\bc_tv$ is bounded by $\|\nabla\rho_\delta\|_{L^1}\|v\|_{L^\infty}=(\kappa t)^{-1}\|\nabla\rho\|_{L^1}\|v\|_{L^\infty}$.
\end{proof}

\begin{prop}\label{prop:doublephase}
Let $1<p\leq q<\infty$ and $\beta\in(0,\infty)$, and let $a\colon\Omega\to[0,\infty)$ be a Borel function such that, for some $C_a\geq1$,
\begin{equation}\label{eq:weight}
a(x)\leq C_a\big(a(y)+|x-y|^\beta\big)\qquad\text{for all }x,y\in\Omega\,.
\end{equation}
Suppose that
\begin{equation}\label{eq:range}
q\leq p+\beta\max\Big\{1,\frac pn\Big\}\,.
\end{equation}
Let $\bc\in\{\Dir,\Neu\}$, and let $\vp\in\cI_{p,q}$, with $\ell=0$ if $\bc=\Neu$, be such that, for some $\Lambda\geq1$ and $\psi_1\in L^1(\Omega)$ with $\psi_1\geq0$,
\begin{equation}\label{eq:comparable}
\Lambda^{-1}\big(|z|^p+a(x)|z|^q\big)-\ell:z-\psi_1(x)\leq\vp(x,z)\leq\psi_1(x)+\Lambda\big(|z|^p+a(x)|z|^q\big)
\end{equation}
for $\Leb$-a.e.\ $x\in\Omega$ and all $z\in\RNn$. Then $\vp$ satisfies \textup{(D)}.
\end{prop}

Condition~\eqref{eq:weight} defines the class $\mathcal Z^\beta(\Omega)$ of~\cite[Definition~1.1]{BCDM24}. If $a\in C^{0,\alpha}(\cOmega)$ with $\alpha\in(0,1]$ and $a\geq0$, then~\eqref{eq:weight} holds with $\beta=\alpha$, and~\eqref{eq:range} is the condition $q\leq p+\alpha\max\{1,p/n\}$ of~\cite{BGS22}. Since $\Omega$ is bounded,~\eqref{eq:weight} with a fixed $y$ shows that $a$ is bounded. Hence $\vp(x,z):=|z|^p+a(x)|z|^q$ belongs to $\cI_{p,q}$ with $\psi\equiv1$, $L=1+\sup a$, $\nu=1$ and $\ell=0$, and it satisfies~\eqref{eq:comparable}. For $N=1$ and Dirichlet conditions, the absence of the Lavrentiev phenomenon under~\eqref{eq:weight} and~\eqref{eq:range} is~\cite[Theorem~2]{BCDM24}; for vector-valued maps and H\"older continuous weights see~\cite{BGS22,KRS25}. For $N=1$, Dirichlet conditions and $q\leq p+\beta$, integrands $G(x,u,\nabla u)$ which are comparable to a double phase integrand are also treated in~\cite{BCDM24}. We need approximations which also cover Neumann conditions and converge in $L^2$. Together with Lemma~\ref{lem:timeapprox}, the proposition also gives approximations of maps which depend on time, in the whole range~\eqref{eq:range}. For weights $a(x,t)$, which are not covered here, local approximation results for maps in $C(0,T;L^s(\Omega))$ are proved in~\cite{KKO26} by mollification in space and time, under bounds on $q-p$ which depend on $s$.

\begin{proof}
We write $\mathcal H(x,z):=|z|^p+a(x)|z|^q$. By~\eqref{eq:comparable} and $|\ell:z|\leq|\ell|(1+|z|^p)$, the function $\psi_2:=\psi_1+|\ell|$ and the constant $\Lambda_2:=\Lambda+|\ell|$ satisfy $|\vp(x,z)|\leq\psi_2(x)+\Lambda_2\mathcal H(x,z)$ for a.e.\ $x$ and all $z$. We first show that energies converge along sequences which are dominated in a suitable sense. Then we treat bounded maps by the operators $T^\bc_t$, and finally we remove the boundedness by truncation.

\emph{Step 1: A convergence criterion.} We claim: \emph{let $v_j,v\in W^{1,p}_\bc$ with $\nabla v_j\to\nabla v$ a.e.\ in $\Omega$, and let $h_j\to h$ in $L^1(\Omega)$ with $\mathcal H(\cdot,\nabla v_j)\leq h_j$ a.e.\ in $\Omega$. Then $\Phi^\bc(v_j)\to\Phi^\bc(v)$.} It suffices to find, for every subsequence, a further subsequence along which the energies converge to $\Phi^\bc(v)$. We may therefore assume that $h_j\to h$ a.e. Since $\vp(x,\cdot)$ is continuous for a.e.\ $x$, $\vp(x,\nabla v_j)\to\vp(x,\nabla v)$ for a.e.\ $x$. The functions $\psi_2+\Lambda_2h_j\pm\vp(\cdot,\nabla v_j)$ are nonnegative, and $\int_\Omega(\psi_2+\Lambda_2h_j)\,dx\to\int_\Omega(\psi_2+\Lambda_2h)\,dx<\infty$. Fatou's lemma, applied with both signs, gives
\begin{equation*}
\int_\Omega\vp(x,\nabla v)\,dx\leq\liminf_{j\to\infty}\int_\Omega\vp(x,\nabla v_j)\,dx\leq\limsup_{j\to\infty}\int_\Omega\vp(x,\nabla v_j)\,dx\leq\int_\Omega\vp(x,\nabla v)\,dx\,.
\end{equation*}

\emph{Step 2: Bounded maps.} Let $v\in W^{1,p}_\bc\cap L^\infty(\Omega;\R^N)$ with $\mathcal H(\cdot,\nabla v)\in L^1(\Omega)$. We claim that $\Phi^\bc(T^\bc_tv)\to\Phi^\bc(v)$ as $t\downarrow0$. Let $\Lambda_t:=\|\nabla T^\bc_tv\|_{L^\infty}$. The first point is that
\begin{equation}\label{eq:compensation}
K:=\sup_{t\in(0,t_0]}t^\beta\Lambda_t^{q-p}<\infty\,.
\end{equation}
If $q=p$, then $t^\beta\Lambda_t^{q-p}=t^\beta\leq t_0^\beta$. Let $q>p$. If $q-p\leq\beta$, the second bound in Lemma~\ref{lem:pointwise}\,(c) gives $t^\beta\Lambda_t^{q-p}\leq(C_\Omega\|v\|_{L^\infty})^{q-p}\,t^{\beta-(q-p)}$. If $q-p>\beta$, then the maximum in~\eqref{eq:range} is larger than $1$. Hence $p>n$ and $q-p\leq\beta p/n$, and the first bound in Lemma~\ref{lem:pointwise}\,(c) gives $t^\beta\Lambda_t^{q-p}\leq(C_\Omega\|v\|_{W^{1,p}})^{q-p}\,t^{\beta-n(q-p)/p}$. In both cases the exponent of $t$ is nonnegative, and $t\leq t_0$.

The second point is a pointwise bound: a.e.\ in $\Omega$, $\mathcal H(\cdot,\nabla T^\bc_tv)$ is at most a constant, which does not depend on $t$, times the average $M^\bc_th$ of a fixed integrable function $h$. By Lemma~\ref{lem:pointwise}\,(b), these averages converge in $L^1(\R^n)$ as $t\downarrow0$, which is what Step 1 requires of the majorants $h_j$.

Let $g:=|v|+|\nabla v|$ in $\Omega$ and $g:=0$ in $\R^n\setminus\Omega$, as in Lemma~\ref{lem:pointwise}\,(a), and let $h:=g^p+a\,g^q$ in $\Omega$ and $h:=0$ in $\R^n\setminus\Omega$. Since $v$ and $a$ are bounded, $h\leq2^q\big(|v|^p+a|v|^q+\mathcal H(\cdot,\nabla v)\big)$ is integrable. Let $t\in(0,t_0]$, let $x\in\Omega$ be a point at which Lemma~\ref{lem:pointwise}\,(a) holds, and let $G:=|\nabla T^\bc_tv(x)|\leq\Lambda_t$. Below we apply $M^\bc_t$ also to $g^q$, which need not be integrable. For nonnegative Borel functions $\tilde h$ on $\R^n$ we therefore define $M^\bc_t\tilde h(x)\in[0,\infty]$ by the formula in Lemma~\ref{lem:pointwise}, and we set $0\cdot\infty:=0$. By Jensen's inequality for the probability measure $\mu^\bc_t$,
\begin{equation*}
G^s\leq C_\Omega^s\big(M^\bc_tg(x)\big)^s\leq C_\Omega^s\,M^\bc_t(g^s)(x)\qquad\text{for }s\in\{p,q\}\,.
\end{equation*}

To estimate $a(x)G^q$, we compare $a(x)$ with the values of $a$ at the points of $\Omega$ within distance $2t$ of $x$; only such points enter the averages $M^\bc_t$ at $x$ of functions which vanish outside $\Omega$. Let $a_t(x):=\inf\{a(y):\ y\in\Omega,\ |x-y|\leq2t\}$. By~\eqref{eq:weight}, $a(x)\leq C_a\big(a(y)+(2t)^\beta\big)$ for all such $y$, and hence $a(x)\leq C_a\big(a_t(x)+(2t)^\beta\big)$. We claim that $a_t(x)M^\bc_t(g^q)(x)\leq M^\bc_t(\mathbf 1_\Omega a\,g^q)(x)$. Let $|y|\leq2t$. If $x+y\in\Omega$, then $a_t(x)\leq a(x+y)$; otherwise $g(x+y)=0$. In both cases, $a_t(x)g(x+y)^q\leq(\mathbf 1_\Omega a\,g^q)(x+y)$. Since $\mu^\bc_t$ is concentrated on $\overline{B}_{2t}(0)$, integration with respect to $\mu^\bc_t$ gives the claim. Writing $G^q=G^{q-p}G^p\leq\Lambda_t^{q-p}G^p$ in the second term and using~\eqref{eq:compensation}, we obtain
\begin{align*}
a(x)G^q&\leq C_a\,a_t(x)G^q+C_a(2t)^\beta\Lambda_t^{q-p}G^p\\
&\leq C_aC_\Omega^q\,M^\bc_t(\mathbf 1_\Omega a\,g^q)(x)+2^\beta C_aK\,C_\Omega^p\,M^\bc_t(g^p)(x)\,.
\end{align*}
We add the bound $G^p\leq C_\Omega^p\,M^\bc_t(g^p)(x)$. Since $h=g^p+a\,g^q$ in $\Omega$ and $h=0$ outside $\Omega$, the constant $C:=C_\Omega^p+C_aC_\Omega^q+2^\beta C_aK\,C_\Omega^p$, which does not depend on $t$ and $x$, satisfies
\begin{equation*}
\mathcal H(x,\nabla T^\bc_tv(x))=G^p+a(x)G^q\leq C\,M^\bc_th(x)\qquad\text{for a.e.\ }x\in\Omega\,.
\end{equation*}
By Lemma~\ref{lem:pointwise}\,(b), $M^\bc_th\to h$ in $L^1(\R^n)$, and by Lemma~\ref{lem:translation}\,(b), $\nabla T^\bc_tv\to\nabla v$ in $L^p(\Omega;\RNn)$. Thus every sequence $t_j\downarrow0$ has a subsequence along which $\nabla T^\bc_{t_j}v\to\nabla v$ a.e. Along this subsequence, Step 1 with $v_j:=T^\bc_{t_j}v$ and with the majorants $h_j:=C\,M^\bc_{t_j}h$, which converge to $C\,h$ in $L^1(\Omega)$, gives $\Phi^\bc(T^\bc_{t_j}v)\to\Phi^\bc(v)$. Since the sequence $(t_j)$ was arbitrary, the claim follows.

\emph{Step 3: Truncation.} Let $u\in L^1(\Omega;\R^N)$ with $\Phi^\bc(u)<\infty$. Then $u\in W^{1,p}_\bc$, and $\mathcal H(\cdot,\nabla u)\leq\Lambda\big(\vp(\cdot,\nabla u)+\ell:\nabla u+\psi_1\big)$ is integrable by~\eqref{eq:comparable}. For $k\in\N$ let $u_k:=P_k\circ u$ with the projection $P_k$ from Section~\ref{sec:prelim}. Then $|u_k|\leq\min\{k,|u|\}$, $u_k\in W^{1,p}_\bc$, and $|\nabla u_k|\leq|\nabla u|$ a.e.\ by~\eqref{eq:truncation}. Moreover, $\nabla u_k=\nabla u$ a.e.\ on $\{|u|\leq k\}=\{u_k-u=0\}$, since the gradient of a Sobolev map vanishes a.e.\ on its zero set. As $u$ is finite a.e., $\nabla u_k\to\nabla u$ a.e.\ in $\Omega$ as $k\to\infty$. Since $\mathcal H(\cdot,\nabla u_k)\leq\mathcal H(\cdot,\nabla u)$, Step 1 with the constant sequence $h_k:=\mathcal H(\cdot,\nabla u)$ gives $\Phi^\bc(u_k)\to\Phi^\bc(u)$. Finally, $u_k\to u$ in $L^1(\Omega;\R^N)$, and in $L^2(\Omega;\R^N)$ if $u\in L^2(\Omega;\R^N)$, by dominated convergence with the majorant $|u|$.

\emph{Step 4: Conclusion.} For every $k$, the map $u_k$ satisfies the assumptions of Step 2, since it is bounded and $\mathcal H(\cdot,\nabla u_k)\leq\mathcal H(\cdot,\nabla u)\in L^1(\Omega)$. Moreover, $T^\bc_tu_k\to u_k$ in $L^1$ and in $L^2$ as $t\downarrow0$ by Lemma~\ref{lem:translation}\,(a). Hence there is $t_k\in(0,t_0]$ such that $w_k:=T^\bc_{t_k}u_k\in\Lip_\bc$ satisfies
\begin{equation*}
\|w_k-u_k\|_{L^1(\Omega)}+\|w_k-u_k\|_{L^2(\Omega)}+|\Phi^\bc(w_k)-\Phi^\bc(u_k)|\leq\frac1k\,.
\end{equation*}
Together with Step 3, $w_k\to u$ in $L^1(\Omega;\R^N)$, $w_k\to u$ in $L^2(\Omega;\R^N)$ if $u\in L^2(\Omega;\R^N)$, and $\Phi^\bc(w_k)\to\Phi^\bc(u)$. This is (D).
\end{proof}

\section{Mosco convergence}\label{sec:mosco}

\subsection{Main result}

\begin{defn}
Let $X$ be a Banach space and let $\Psi_k,\Psi\colon X\to(-\infty,\infty]$, $k\in\N$. We say that $\Psi_k$ \emph{converges to $\Psi$ in the sense of Mosco} in $X$ as $k\to\infty$ if the following two conditions hold:
\begin{enumerate}[leftmargin=3.2em]
\item[(M1)] for every $u\in X$ and every sequence $u_k\weakto u$ weakly in $X$, $\Psi(u)\leq\liminf_{k\to\infty}\Psi_k(u_k)$;
\item[(M2)] for every $u\in X$ there are $u_k\to u$ strongly in $X$ with $\limsup_{k\to\infty}\Psi_k(u_k)\leq\Psi(u)$.
\end{enumerate}
\end{defn}
If in (M1) weak convergence is replaced by strong convergence, one obtains $\Gamma$-convergence with respect to the strong topology of $X$, see~\cite{DM93,Att84}. Mosco convergence was introduced in~\cite{Mos69}; its relevance for evolution equations stems from Theorem~\ref{thm:attouch} below.

We consider Borel functions $\vp_k,\vp\colon\Omega\times\RNn\to\R$, $k\in\N$, and $\bc\in\{\Dir,\Neu\}$, and we assume:
\begin{enumerate}[leftmargin=3.2em]
\item[(H0)] there are $\psi$, $L$, $\nu$ and $\ell$ as in Section~\ref{sec:functionals}, with $\ell=0$ if $\bc=\Neu$, a number $Q\geq1$, and exponents $1\leq p_k\leq q_k\leq Q$ and $1\leq p\leq q\leq Q$ with $p_k\to p$, such that $\vp\in\cI_{p,q}(\psi,L,\nu,\ell)$ and $\vp_k\in\cI_{p_k,q_k}(\psi,L,\nu,\ell)$ for every $k\in\N$;
\item[(H1)] there is an $\Leb$-null set $E\subset\Omega$ such that $\vp_k(x,z)\to\vp(x,z)$ as $k\to\infty$ for all $x\in\Omega\setminus E$ and all $z\in\RNn$;
\item[(H2)] if $p=1$: for every $\eta>0$ there exist $k_\eta\in\N$ and $c_\eta\geq0$ such that, for all $k\geq k_\eta$,
\begin{equation*}
\vp_k(x,z)\geq\vp^\infty(x,z)-\eta|z|-c_\eta-\psi(x)\qquad\text{for }\Leb\text{-a.e.\ }x\in\Omega\text{ and all }z\in\RNn\,.
\end{equation*}
\end{enumerate}
We denote by $\Phi^\bc_k$ and $\Phi^\bc$ the energies of $\vp_k$ and $\vp$ in the sense of Definition~\ref{def:functional}.

\begin{thm}\label{thm:mosco}
Assume \textup{(H0)}, \textup{(H1)} and \textup{(H2)}, and let $r\in\{1,2\}$.
\begin{enumerate}[label=(\alph*)]
\item For every $u\in L^r(\Omega;\R^N)$ and every sequence $u_k\weakto u$ weakly in $L^r(\Omega;\R^N)$,
\begin{equation*}
\Phi^\bc(u)\leq\liminf_{k\to\infty}\Phi^\bc_k(u_k)\,.
\end{equation*}
\item If $\vp$ satisfies \textup{(D)}, then $\Phi^\bc_k$ converges to $\Phi^\bc$ in the sense of Mosco in $L^r(\Omega;\R^N)$. Moreover, for every $u\in L^r(\Omega;\R^N)$ there exist $u_k\in L^r(\Omega;\R^N)$ with $u_k\to u$ in $L^r(\Omega;\R^N)$ and $\Phi^\bc_k(u_k)\to\Phi^\bc(u)$.
\end{enumerate}
\end{thm}

By Proposition~\ref{prop:density}, the hypothesis of (b) holds if $p=q=1$, if $1<p=q$, or if $\vp$ is autonomous and $\Omega$ is star-shaped with respect to a ball; by Proposition~\ref{prop:doublephase}, it also holds for integrands comparable to $|z|^p+a(x)|z|^q$ under the conditions~\eqref{eq:weight} and~\eqref{eq:range}. For $r=2$, only the part of (D) which concerns maps $u\in L^2(\Omega;\R^N)$ is used. For the constant sequence $\vp_k:=\vp$, Theorem~\ref{thm:mosco} gives lower semicontinuity and, for linear growth, the relaxation formula, cf.~\cite{GMS79,Anz86,Bil03,BS15}. For $\bc=\Neu$, lower semicontinuity under the hypotheses of~\cite{Sch19} is~\cite[Theorem~2.3]{Sch19}, which is based on~\cite[Corollary~4.15]{Rin11}, see also~\cite{KR10a,KR12}. For Dirichlet data and integrands which are lower semicontinuous in $(x,z)$, see the proof of~\cite[Theorem~B.2]{BS15}.

\begin{cor}\label{cor:lsc}
Let $\vp\in\cI_{p,q}$ and $\bc\in\{\Dir,\Neu\}$, with $\ell=0$ if $\bc=\Neu$, and let $r\in\{1,2\}$. Then $\Phi^\bc$ is convex, proper and lower semicontinuous on $L^r(\Omega;\R^N)$, and its effective domain is dense in $L^r(\Omega;\R^N)$. If $p=1$, then the effective domain of $\Phi^\bc$ is $\BV(\Omega;\R^N)\cap L^r(\Omega;\R^N)$, and $\Phi^\bc$ is the lower semicontinuous envelope in $L^r(\Omega;\R^N)$ of the restriction of $F^\bc$ to $L^r(\Omega;\R^N)$.
\end{cor}

\begin{proof}
\emph{Lower semicontinuity.} We apply Theorem~\ref{thm:mosco}\,(a), whose proof at the end of this section does not use the present corollary. The constant sequence $\vp_k:=\vp$, with $p_k:=p$ and $q_k:=q$, satisfies (H0) and (H1), and, if $p=1$, (H2) holds by Lemma~\ref{lem:integrand}\,(c). If $u_k\to u$ strongly in $L^r(\Omega;\R^N)$, then also $u_k\weakto u$ weakly, and Theorem~\ref{thm:mosco}\,(a) gives $\Phi^\bc(u)\leq\liminf_k\Phi^\bc(u_k)$.

\emph{Convexity for $p>1$.} Since $\vp(x,\cdot)$ is convex for a.e.\ $x$ and $W^{1,p}_\bc$ is a linear space, $\Phi^\bc$ is convex.

\emph{Relaxation and convexity for $p=1$.} We identify $\Phi^\bc$ with the lower semicontinuous envelope $\operatorname{sc}F$ in $L^r$ of the restriction of $F^\bc$ to $L^r(\Omega;\R^N)$. By Definition~\ref{def:functional}, $\Phi^\bc=F^\bc$ on $W^{1,1}_\bc$, and $F^\bc=\infty$ elsewhere, so that $\Phi^\bc\leq F^\bc$. Since $\Phi^\bc$ is lower semicontinuous and $\operatorname{sc}F$ is the largest lower semicontinuous functional below $F^\bc$, we have $\Phi^\bc\leq\operatorname{sc}F$. For the converse inequality $\operatorname{sc}F\leq\Phi^\bc$, it suffices to consider $u\in\BV(\Omega;\R^N)\cap L^r(\Omega;\R^N)$, since $\Phi^\bc(u)=\infty$ for all other $u$. For such $u$, $\Phi^\bc(u)<\infty$ by~\eqref{eq:coercive}. By Proposition~\ref{prop:density}\,(a), there are $w_j\in\Lip_\bc\subset W^{1,1}_\bc\cap L^r$ with $w_j\to u$ in $L^r$ and $F^\bc(w_j)=\Phi^\bc(w_j)\to\Phi^\bc(u)$. Hence $\operatorname{sc}F(u)\leq\liminf_jF^\bc(w_j)=\Phi^\bc(u)$. Thus $\Phi^\bc=\operatorname{sc}F$. The functional $F^\bc$ is convex, since $\vp(x,\cdot)$ is convex for a.e.\ $x$ and $W^{1,1}_\bc$ is a linear space, and the lower semicontinuous envelope of a convex functional is convex, because its epigraph is the closure of a convex set. Hence $\Phi^\bc$ is convex. By~\eqref{eq:coercive}, $\Phi^\bc$ is finite on $\BV(\Omega;\R^N)\cap L^r(\Omega;\R^N)$, which is therefore its effective domain.

\emph{Properness and dense domain.} In both cases, $\Phi^\bc(0)=\int_\Omega\vp(x,0)\,dx$ is finite, and $\Phi^\bc>-\infty$, so that $\Phi^\bc$ is proper. Let $w\in\Lip_\Dir$. Since $\Lip_\Dir\subset\Lip_\bc\subset W^{1,p}_\bc$, we have $\Phi^\bc(w)=\int_\Omega\vp(x,\nabla w)\,dx$. By (L$_q$), $|\vp(x,\nabla w)|\leq\psi(x)+L\|\nabla w\|_{L^\infty}^q$ a.e., so that $\Phi^\bc(w)<\infty$. Hence the effective domain contains $\Lip_\Dir\supset C^\infty_c(\Omega;\R^N)$, which is dense in $L^r(\Omega;\R^N)$.
\end{proof}

\subsection{Discussion of the hypotheses and examples}

Hypothesis (H2) is needed only if the limit has linear growth. It concerns only the behavior of $\vp_k$ for large $|z|$: for $|z|\leq R$, the inequality in (H2) follows from (K$_{p_k}$) with $c_\eta:=(L+|\ell|)R$, since $\vp^\infty(x,z)\leq L|z|$ by Lemma~\ref{lem:integrand}\,(a). It is stable under passing to subsequences, and since $\psi\geq0$, it is implied by the same inequality without the term $\psi(x)$. Hypothesis (H2) is satisfied in the following situations.

\begin{prop}\label{prop:H2}
Assume \textup{(H0)} with $p=1$. Then \textup{(H2)} holds in each of the following cases.
\begin{enumerate}[label=(\alph*)]
\item The integrands do not depend on $x$, i.e.,\ $\vp_k(x,z)=f_k(z)$ and $\vp(x,z)=f(z)$, and \textup{(H1)} holds.
\item There exist $\delta_k\geq0$ with $\delta_k\to0$ and $c\geq0$ such that, for all $k$, $\Leb$-a.e.\ $x\in\Omega$ and all $z\in\RNn$,
\begin{equation*}
\vp_k(x,z)\geq\vp(x,z)-\delta_k|z|-c\,.
\end{equation*}
This is the case, in particular, if $\vp_k\geq\vp-c$ for all $k$.
\end{enumerate}
\end{prop}

\begin{proof}
(a) Let $\eta>0$. By Lemma~\ref{lem:integrand}\,(b), $f$ is $L$-Lipschitz, and, for a.e.\ $x\in\Omega$, $\vp^\infty(x,\cdot)$ is the recession function $f^\infty$ of $f$ from Lemma~\ref{lem:perspective}\,(a). The idea is that $f$ almost attains the slope $f^\infty$ on a sphere of large radius $s$, uniformly in all directions. On this sphere $f_k$ is close to $f$, and beyond it the slope of the convex function $f_k$ can only increase.

\emph{Choice of $s$ and $k_\eta$.} Let $S$ be the unit sphere of $\RNn$. By Lemma~\ref{lem:perspective}\,(a), the continuous functions $e\mapsto(f(se)-f(0))/s$ on $S$ increase to the continuous function $f^\infty$ as $s\to\infty$. By Dini's theorem, the convergence is uniform, and there is $s\geq1$ with
\begin{equation*}
\frac{f(se)-f(0)}s\geq f^\infty(e)-\frac\eta2\qquad\text{for all }e\in S\,.
\end{equation*}
By (H1) and~\cite[Theorem~10.8]{Roc70}, $f_k\to f$ uniformly on $\overline{B}_s(0)$. Hence there is $k_\eta$ with $|f_k-f|\leq\eta s/4$ on $\overline{B}_s(0)$ for $k\geq k_\eta$. Let $k\geq k_\eta$ in the following, and let $c:=\sup_k|f_k(0)|$, which is finite by (H1); then also $|f(0)|\leq c$.

\emph{Large $|z|$.} Let $|z|\geq s$ and $e:=z/|z|$. The difference quotient $t\mapsto(f_k(te)-f_k(0))/t$ is nondecreasing by the convexity of $f_k$; the proof of this fact in Lemma~\ref{lem:perspective}\,(a) does not use Lipschitz continuity. This gives the first of the inequalities
\begin{equation*}
\frac{f_k(z)-f_k(0)}{|z|}\geq\frac{f_k(se)-f_k(0)}{s}\geq\frac{f(se)-f(0)}{s}-\frac\eta2\geq f^\infty(e)-\eta\,,
\end{equation*}
and the second one holds since $f_k$ and $f$ differ by at most $\eta s/4$ at $se$ and at $0$. Multiplying by $|z|$ and using the $1$-homogeneity of $f^\infty$, we find $f_k(z)\geq f^\infty(z)-\eta|z|-c$.

\emph{Small $|z|$.} Let $|z|<s$. By the uniform convergence on $\overline{B}_s(0)$, by the $L$-Lipschitz continuity of $f$ and by $f^\infty(z)\leq L|z|$, see Lemma~\ref{lem:integrand}\,(a) and (b),
\begin{equation*}
f_k(z)\geq f(z)-\frac{\eta s}4\geq f(0)-L|z|-\frac{\eta s}4\geq f^\infty(z)-c-2L|z|-\frac{\eta s}4\geq f^\infty(z)-\eta|z|-c-(2L+\eta)s\,.
\end{equation*}
Thus (H2) holds with $c_\eta:=c+(2L+\eta)s$.

(b) Let $\eta>0$. By Lemma~\ref{lem:integrand}\,(c), $\vp(x,z)\geq\vp^\infty(x,z)-\frac\eta2|z|-C_{\eta/2}$ for a.e.\ $x$ and all $z$. Combined with the assumption, this gives
\begin{equation*}
\vp_k(x,z)\geq\vp(x,z)-\delta_k|z|-c\geq\vp^\infty(x,z)-\Big(\frac\eta2+\delta_k\Big)|z|-c-C_{\eta/2}\,.
\end{equation*}
Since $\delta_k\to0$, there is $k_\eta$ with $\delta_k\leq\eta/2$ for $k\geq k_\eta$, and (H2) holds with $c_\eta:=c+C_{\eta/2}$. If $\vp_k\geq\vp-c$, we may take $\delta_k:=0$.
\end{proof}

The next example shows that (H2) cannot be dropped in Theorem~\ref{thm:mosco}, even if $\vp_k\to\vp$ everywhere and all integrands are continuous and have linear growth; in fact, $\Phi^\bc_k$ does not $\Gamma$-converge to $\Phi^\bc$.

\begin{example}\label{ex:counter}
Let $n=N=1$, $\Omega=(-1,1)$, $\vp(x,z):=2|z|$, and, for $k\geq4$, $y_k:=\frac12+\frac1k$, $r_k:=\frac1{k^2}$,
\begin{equation*}
a_k(x):=2-\max\Big\{0,1-\frac{|x-y_k|}{r_k}\Big\},\qquad\vp_k(x,z):=a_k(x)|z|\,.
\end{equation*}
Then $a_k\in C([-1,1])$, $1\leq a_k\leq2$, $a_k(y_k)=1$, and $a_k=2$ outside $(y_k-r_k,y_k+r_k)$. Since $y_k-r_k>\frac12$ and $y_k+r_k\to\frac12$, we have $a_k(x)\to2$ for every $x\in[-1,1]$, so (H1) holds even everywhere, and (H0) holds with $p_k=q_k=p=q=Q=1$, $\psi=0$, $L=2$, $\nu=1$, $\ell=0$, and $\vp_k^\infty=\vp_k$, $\vp^\infty=\vp$. Let $u:=\mathbf 1_{(-1/2,1/2)}$ and $u_k:=\mathbf 1_{(-1/2,y_k)}$. Then $u_k\to u$ in $L^s(\Omega)$ for every $s\in[1,\infty)$, and, since $u_k$ and $u$ vanish near $\partial\Omega$,
\begin{equation*}
\Phi^\bc_k(u_k)=a_k(-\tfrac12)+a_k(y_k)=3<4=\Phi^\bc(u)\qquad\text{for }\bc\in\{\Dir,\Neu\}\,.
\end{equation*}
Hence (M1) fails, even along strongly convergent sequences. Accordingly, (H2) is violated: for $\eta<\frac12$, every $c\geq0$ and every $k\geq4$, we have $a_k(x)<\frac32<2-\eta$ for all $x$ with $|x-y_k|<r_k/2$, so that the inequality $\vp_k(x,z)\geq(2-\eta)|z|-c$ fails for these $x$ and all sufficiently large $|z|$.
Note that $\vp$ satisfies (D) by Proposition~\ref{prop:density}\,(a), so that only (H2) fails.
\end{example}

Example~\ref{ex:counter} has a counterpart in every dimension $n\geq2$. Let $N=1$ and $\Omega=(-1,1)^n$, let $a_k$ and $y_k$ be as in the example, and let $\vp_k(x,z):=a_k(x_1)|z|$ and $\vp(x,z):=2|z|$. Let $u_k$ and $u$ be the indicator functions of the boxes
\begin{equation*}
Q_k:=(-\tfrac12,y_k)\times(-\tfrac12,\tfrac12)^{n-1}\qquad\text{and}\qquad Q:=(-\tfrac12,\tfrac12)^n\,.
\end{equation*}
As before, (H0) and (H1) hold, (H2) fails, $u_k\to u$ in $L^s(\Omega)$ for every $s\in[1,\infty)$, and $u_k$ and $u$ vanish near $\partial\Omega$. Since $|Du_k|=\Haus\llcorner\partial Q_k$, the energy $\Phi^\bc_k(u_k)$ is the integral of $a_k(x_1)$ over $\partial Q_k$ with respect to $\Haus$. The two faces of $Q_k$ in the hyperplanes $\{x_1=-\frac12\}$ and $\{x_1=y_k\}$ have $\Haus$-measure $1$, and together they contribute $a_k(-\frac12)+a_k(y_k)=3$. On each of the remaining $2(n-1)$ faces, $x_1$ ranges over $(-\frac12,y_k)$, one coordinate is fixed, and the other $n-2$ coordinates range over $(-\frac12,\frac12)$. Such a face therefore contributes $\int_{-1/2}^{y_k}a_k(s)\,ds$, which tends to $2$, since $1\leq a_k\leq2$, $a_k=2$ on $(-\frac12,y_k-r_k)$, $y_k\to\frac12$ and $r_k\to0$. Hence
\begin{equation*}
\lim_{k\to\infty}\Phi^\bc_k(u_k)=3+4(n-1)<4+4(n-1)=\Phi^\bc(u)\qquad\text{for }\bc\in\{\Dir,\Neu\}\,,
\end{equation*}
and (M1) fails.

A counterexample of a different kind was given by Jesenko~\cite[Section~2]{Jes23}, see also the references given there. In our notation, let $n=N=1$, $\Omega=(-1,1)$ and, for $k\geq3$,
\begin{equation*}
\vp(x,z):=\max\{|z|,2|z|-1\}\,,\qquad\vp_k(x,z):=\max\{|z|,2|z|-b_k(x)\}\,,
\end{equation*}
where $b_k:=\frac k2$ on $(-\frac1k,\frac1k)$ and $b_k:=1$ elsewhere. Then (H0) holds with $p_k=q_k=p=q=Q=1$, $\psi=0$, $L=2$, $\nu=1$ and $\ell=0$, and (H1) holds, since $\vp_k(x,\cdot)=\vp(x,\cdot)$ for $k>1/|x|$. Moreover, $\vp_k^\infty(x,z)=\vp^\infty(x,z)=2|z|$ for every $k$. Let $u:=\mathbf 1_{(0,1/2)}$, and let $u_k$ be equal to $u$ outside $(-\frac1k,\frac1k)$ and affine on $[-\frac1k,\frac1k]$. Then $u_k\to u$ in $L^s(\Omega)$ for every $s\in[1,\infty)$. On $(-\frac1k,\frac1k)$ we have $u_k'=\frac k2$ and $\vp_k(x,\frac k2)=\frac k2$, and elsewhere $u_k'=0$. The jump of $u_k$ at $\frac12$ contributes $\vp_k^\infty(\frac12,-1)=2$. Since $u_k$ and $u$ vanish near $\partial\Omega$,
\begin{equation*}
\Phi^\bc_k(u_k)=\frac2k\cdot\frac k2+2=3<4=\Phi^\bc(u)\qquad\text{for }\bc\in\{\Dir,\Neu\}\,,
\end{equation*}
and (M1) fails. Accordingly, (H2) is violated: for $\eta<1$ and $c\geq0$, the inequality $\vp_k(x,z)\geq(2-\eta)|z|-c$ fails for $|x|<\frac1k$ and $|z|=\frac k2$ as soon as $k>\frac{2c}{1-\eta}$, since $\vp_k(x,z)=|z|$ there. In contrast to Example~\ref{ex:counter}, the recession functions of $\vp_k$ and $\vp$ coincide, as noted in~\cite[Remark~3.2\,(c)]{Jes23}. Hence the inequality between the recession functions in Lemma~\ref{lem:recession-bound} below, which follows from (H2), does not imply (H2), and it is not sufficient for (M1). The $\Gamma$-limit in $L^1$ of $\Phi^\Neu_k$ is computed in~\cite[Section~2]{Jes23} and compared there with $\Phi^\Neu$ at $\mathbf 1_{(0,1)}$; we use $\mathbf 1_{(0,1/2)}$ in order to include Dirichlet conditions.

Hypothesis (H2) is related to the additional condition of~\cite[Theorem~3.1]{Jes23} as follows. Suppose that for every $\eta>0$ there are $R>0$ and $k_\eta\in\N$ such that
\begin{equation*}
\vp_k(x,z)\geq\vp(x,z)-\eta|z|\qquad\text{for }\Leb\text{-a.e.\ }x\in\Omega\text{, all }|z|\geq R\text{ and all }k\geq k_\eta\,.
\end{equation*}
This is condition~(c) of~\cite[Theorem~3.1]{Jes23} for the integrands $f^{(j)}_\eps:=\vp_j$ and $f^{(\infty)}_\eps:=\vp$, which do not depend on $\eps$, with the positive part of $\vp-\vp_k$ in place of $|\vp-\vp_k|$. Then (H2) holds, with $2\eta$ in place of $\eta$. Indeed, for $|z|\geq R$, Lemma~\ref{lem:integrand}\,(c) gives $\vp_k(x,z)\geq\vp^\infty(x,z)-2\eta|z|-C_\eta$, and for $|z|\leq R$ the inequality in (H2) holds with the constant $(L+|\ell|)R$, as noted above. If $\psi$ is bounded, then the converse is also true. Indeed, $\vp(x,z)\leq\vp(x,0)+\vp^\infty(x,z)\leq\psi(x)+\vp^\infty(x,z)$ by Lemma~\ref{lem:integrand}\,(b) and (L), so that (H2) gives $\vp_k(x,z)\geq\vp(x,z)-\eta|z|-c_\eta-2\psi(x)\geq\vp(x,z)-2\eta|z|$ for $k\geq k_\eta$ and $|z|\geq(c_\eta+2\|\psi\|_{L^\infty})/\eta$.

On the other hand, (H2) is not necessary for the conclusion of Theorem~\ref{thm:mosco}. If $n\geq2$, a dip of the weights which shrinks to a point does no harm. Let $n\geq2$ and $N\in\N$, let $x_0\in\partial\Omega$ and $r_k\in(0,1]$ with $r_k\to0$, and let
\begin{equation*}
a_k(x):=2-\max\Big\{0,1-\frac{|x-x_0|}{r_k}\Big\},\qquad\vp_k(x,z):=a_k(x)|z|\,,\qquad\vp(x,z):=2|z|\,.
\end{equation*}
As in Example~\ref{ex:counter}, (H0) and (H1) hold, and (H2) is violated, because $a_k<\frac32$ on $\Omega\cap B_{r_k/2}(x_0)$, which has positive measure. Nevertheless, $\Phi^\bc_k$ converges to $\Phi^\bc$ in the sense of Mosco in $L^r(\Omega;\R^N)$ for $r\in\{1,2\}$ and $\bc\in\{\Dir,\Neu\}$.

Indeed, (M2) is proved as in Theorem~\ref{thm:mosco}\,(b), whose proof is given at the end of this section. If $\Phi^\bc(u)=\infty$, then (M2) holds with $u_k:=u$. If $\Phi^\bc(u)<\infty$, Steps~1--3 of that proof construct $u_k\to u$ with $\limsup_k\Phi^\bc_k(u_k)\leq\Phi^\bc(u)$. This construction uses only (H0), (H1) and (D), which holds by Proposition~\ref{prop:density}\,(a). Part (a) of the theorem, which requires (H2), enters that proof only through (M1) and the convergence $\Phi^\bc_k(u_k)\to\Phi^\bc(u)$.

For (M1), we use that the weights equal $2$ away from $x_0$ for large $k$, and that the point $x_0$ carries no mass of $D_\bc u$. Let $u_k\weakto u$ weakly in $L^r(\Omega;\R^N)$, and let $\alpha:=\liminf_k\Phi^\bc_k(u_k)$. If $\alpha=\infty$, there is nothing to prove. Let $\alpha<\infty$. We pass to a subsequence with $\Phi^\bc_k(u_k)\to\alpha$. Step~1 of the proof of Theorem~\ref{thm:mosco}\,(a) for $p=1$ below uses only the bound~\eqref{eq:coercive-V} for $\vp_k$, the boundedness of $(\Phi^\bc_k(u_k))$ and the weak convergence of $(u_k)$ in $L^1(\Omega;\R^N)$, but not (H2). For a further subsequence, it gives $u\in\BV(\Omega;\R^N)$ and $D_\bc u_k\wsto D_\bc u$ in $\M(U;\RNn)$, where $U=\R^n$ if $\bc=\Dir$ and $U=\Omega$ if $\bc=\Neu$. Let $\varrho>0$ and $A_\varrho:=U\setminus\overline{B}_\varrho(x_0)$. If $r_k<\varrho$, then $a_k=2$ on $A_\varrho$. Since $\vp_k^\infty=\vp_k$ and $a_k\geq0$,
\begin{equation*}
\Phi^\bc_k(u_k)=\int_{\cOmega}a_k\,d|D_\bc u_k|\geq2\,|D_\bc u_k|(A_\varrho)\,.
\end{equation*}
The set $A_\varrho$ is open, and $D_\bc u_k\wsto D_\bc u$ also in $\M(A_\varrho;\RNn)$. Theorem~\ref{thm:reshetnyak} on $A_\varrho$ with $f(x,z):=|z|$ gives $\alpha\geq2\,|D_\bc u|(A_\varrho)$ for every $\varrho>0$. As $\varrho\downarrow0$, the sets $A_\varrho$ increase to $U\setminus\{x_0\}$. The measure $D_\bc u$ does not charge the point $x_0$. Indeed, by~\eqref{eq:zeroext}, it is the sum of $Du$ and, if $\bc=\Dir$, of a measure which is absolutely continuous with respect to $\Haus\llcorner\partial\Omega$. The first measure is concentrated on $\Omega$, which does not contain $x_0\in\partial\Omega$. The second one does not charge $x_0$, since $\Haus(\{x_0\})=0$ for $n\geq2$. Hence $\alpha\geq2\,|D_\bc u|(\cOmega)=2V^\bc(u)=\Phi^\bc(u)$, which is (M1).

The weights of this example converge to $2$ in $L^2(\Omega)$ and weakly in $H^1(\Omega)$, which is the convergence of the weights assumed in~\cite{MSW17}. Indeed, $a_k=2$ outside $B_{r_k}(x_0)$ and $|a_k-2|\leq1$, so that $a_k\to2$ in $L^2(\Omega)$. Moreover, $|\nabla a_k|=r_k^{-1}$ a.e.\ in $\Omega\cap B_{r_k}(x_0)$ and $\nabla a_k=0$ a.e.\ elsewhere, so that $\|\nabla a_k\|_{L^2(\Omega)}^2\leq r_k^{-2}\,\Leb(B_{r_k}(x_0))=\Leb(B_1(0))\,r_k^{n-2}$, which is bounded, since $n\geq2$ and $r_k\leq1$. Hence $(a_k)$ is bounded in $H^1(\Omega)$, and it converges weakly in $H^1(\Omega)$ to its limit in $L^2(\Omega)$. In contrast, the weights $a_k(x_1)$ of the counterpart of Example~\ref{ex:counter} on $(-1,1)^n$ are unbounded in $H^1$: there, $|\nabla a_k|=r_k^{-1}=k^2$ a.e.\ on the slab $\{|x_1-y_k|<r_k\}$, so that $\int_{(-1,1)^n}|\nabla a_k|^2\,dx=2^nr_k^{-1}=2^nk^2$. Conversely, (H2) requires no bound on the gradients of the weights, see Example~\ref{ex:appl}\,(c).

\begin{example}\label{ex:appl}
The following sequences satisfy (H0), (H1) and (H2), and the limit integrands satisfy (D) by Propositions~\ref{prop:density} and~\ref{prop:doublephase}. Hence Theorem~\ref{thm:mosco} applies, and so do the results of Section~\ref{sec:evolution}. In each case we first give the integrands and then check the hypotheses.
\begin{enumerate}[label=(\alph*)]
\item \emph{Regularizations of the total variation.} Consider the integrands $f_\delta$, $\delta\geq0$, and the Huber functions $h_\delta$, $\delta>0$, given by
\begin{equation*}
f_\delta(z):=\sqrt{\delta^2+|z|^2}\qquad\text{and}\qquad h_\delta(z):=\begin{cases}|z|^2/(2\delta)&\text{if }|z|\leq\delta\,,\\|z|-\delta/2&\text{if }|z|>\delta\,.\end{cases}
\end{equation*}
Both converge to $|z|$ as $\delta\downarrow0$, and
\begin{equation*}
|z|-\tfrac12\leq h_\delta(z)\leq|z|\leq f_\delta(z)\leq1+|z|\qquad\text{for }\delta\in(0,1]\,.
\end{equation*}
More generally, $f_{\delta_k}\to f_\delta$ whenever $\delta_k,\delta\in[0,2]$ and $\delta_k\to\delta$, and $|z|\leq f_\delta(z)\leq2+|z|$ for $\delta\in[0,2]$; for $\delta=1$, $f_1$ is the area integrand of the time-dependent minimal surface equation. By these bounds, (H0) holds with $\psi\equiv2$, $L=\nu=1$ and $\ell=0$; condition (R) holds since the integrands do not depend on $x$. For the same reason, (H2) follows from Proposition~\ref{prop:H2}\,(a).
\item \emph{Anisotropic total variation.} Let $\|\cdot\|_k$ and $\|\cdot\|$ be norms on $\RNn$ with
\begin{equation*}
\|z\|_k\to\|z\|\quad\text{for every }z\in\RNn\qquad\text{and}\qquad c^{-1}|z|\leq\|z\|_k\leq c|z|\,,
\end{equation*}
for some $c\geq1$ independent of $k$. Then $\vp_k(z):=\|z\|_k$ and $\vp(z):=\|z\|$ satisfy (H0) with $\psi=0$, $L=c$, $\nu=c^{-1}$ and $\ell=0$, they satisfy (H1), and (H2) holds by Proposition~\ref{prop:H2}\,(a).
\item \emph{Weighted integrands.} Let $\Lambda\geq1$ and $\nu>0$. Let $f_k,f\colon\RNn\to[0,\infty)$ be convex with
\begin{equation*}
\nu|z|-\Lambda\leq f_k(z),f(z)\leq\Lambda(1+|z|)\qquad\text{and}\qquad f_k\to f\text{ pointwise}\,,
\end{equation*}
and let $a_k,a\in C(\cOmega)$ with $1\leq a_k,a\leq\Lambda$ and
\begin{equation*}
a_k\to a\ \text{ a.e.\ in }\Omega\qquad\text{and}\qquad\eps_k:=\sup_\Omega(a-a_k)^+\to0\,.
\end{equation*}
We set $\vp_k(x,z):=a_k(x)f_k(z)$ and $\vp(x,z):=a(x)f(z)$. Then (H0) holds with $\psi\equiv\Lambda^2$ and $L=\Lambda^2$, (R) holds with $\vp_k^\infty(x,z)=a_k(x)f_k^\infty(z)$, and (H1) holds.

To check (H2), let $\eta>0$. The proof of Proposition~\ref{prop:H2}\,(a), applied to $f_k$ and $f$, provides $k_\eta$ and $c_\eta$ with $f_k(z)\geq f^\infty(z)-\eta|z|-c_\eta$ for $k\geq k_\eta$. Let $k\geq k_\eta$ and $M(z):=\max\{0,f^\infty(z)-\eta|z|-c_\eta\}$. Since $f_k\geq0$, we have $f_k\geq M$, and $a_k\geq(a-\eps_k)^+$ by the definition of $\eps_k$. Moreover, $0\leq f^\infty(z)\leq\Lambda|z|$, so that $M(z)\leq\Lambda|z|$. Using also $a\leq\Lambda$, we obtain
\begin{align*}
\vp_k(x,z)&\geq(a(x)-\eps_k)^+M(z)\geq a(x)M(z)-\eps_kM(z)\\
&\geq a(x)\big(f^\infty(z)-\eta|z|-c_\eta\big)-\eps_k\Lambda|z|\\
&\geq\vp^\infty(x,z)-\Lambda(\eta+\eps_k)|z|-\Lambda c_\eta\,.
\end{align*}
Given $\eta'>0$, we choose $\eta:=\eta'/(2\Lambda)$ and $k$ so large that also $\Lambda\eps_k\leq\eta'/2$; this gives (H2) for $\eta'$ with the constant $\Lambda c_\eta$.

This covers the weighted regularized total variations $a_k(x)\sqrt{\delta_k^2+|z|^2}$ with $\delta_k,\delta\in[0,\Lambda]$ and $\delta_k\to\delta$; the weighted Huber functions $a_k(x)h_{\delta_k}(z)$ with $\delta_k\downarrow0$; and, for $\delta_k=1$, weighted area integrands. The weights may converge only pointwise and may develop thin upward spikes. Thin downward dips of a fixed depth, however, are excluded by the one-sided uniform condition $\eps_k\to0$, and this condition cannot be dropped: by Example~\ref{ex:counter}, a dip next to a jump of $u$ can make $\liminf_k\Phi^\bc_k(u_k)$ smaller than $\Phi^\bc(u)$ for some $u_k\to u$.
\item \emph{$p$-Laplace energies with varying exponents.} Let $P\geq1$ and $p_k,p\in[1,P]$ with $p_k\to p$, and let
\begin{equation*}
\vp_k(z):=\frac1{p_k}|z|^{p_k}\qquad\text{and}\qquad\vp(z):=\frac1p|z|^p\,.
\end{equation*}
Then (H0) holds with $q_k=p_k$, $q=p$, $Q=P$, $\psi=0$, $L=1$, $\nu=1/P$ and $\ell=0$, and (H1) holds. If $p=1$, then $\vp^\infty(z)=|z|$, and (H2) holds with $c_\eta=1$; for $\eta\geq1$ this is trivial, since $\vp_k\geq0$. For $\eta\in(0,1)$ and $k$ so large that $p_k\leq1/(1-\eta)$, we have
\begin{align*}
\frac1{p_k}|z|^{p_k}&\geq\frac1{p_k}|z|\geq(1-\eta)|z|\qquad\text{for }|z|\geq1\,,\\
\frac1{p_k}|z|^{p_k}&\geq0\geq(1-\eta)|z|-1\qquad\text{for }|z|<1\,.
\end{align*}
The limit satisfies (D) by Proposition~\ref{prop:density}\,(a) if $p=1$ and by Proposition~\ref{prop:density}\,(b) if $p>1$. This is the setting of~\cite{Toe26}.
\item \emph{Powers of integrands with linear growth.} Let $f\colon\Omega\times\RNn\to[0,\infty)$ be a Borel function such that $f(x,\cdot)$ is convex for a.e.\ $x$, $\nu|z|\leq f(x,z)\leq L(1+|z|)$ for some $\nu>0$ and $L\geq0$, and (R) holds for $f$. Let $p_k\in(1,2]$ with $p_k\to1$, and let
\begin{equation*}
\vp_k:=f^{p_k}\qquad\text{and}\qquad\vp:=f\,.
\end{equation*}
Then $\vp_k(x,\cdot)$ is convex as the composition of the convex, nondecreasing function $t\mapsto t^{p_k}$ on $[0,\infty)$ with $f(x,\cdot)$. Since $\nu^{p_k}\geq\min\{\nu,\nu^2\}$ and $(1+|z|)^{p_k}\leq2(1+|z|^{p_k})$, (H0) holds with $q_k=p_k$, $p=q=1$, $Q=2$, with $\nu$ replaced by $\min\{\nu,\nu^2\}$, with $\psi\equiv L':=2\max\{L,L^2\}$ and $L$ replaced by $L'$, and with $\ell=0$; (H1) is clear. Since $t^{p_k}\geq t-1$ for $t\geq0$, we have $\vp_k\geq\vp-1$, and (H2) follows from Proposition~\ref{prop:H2}\,(b). This is the approximation used in~\cite{BDSS19,Sch19}.
\item \emph{Weighted integrands with superlinear growth.} Let $\Lambda\geq1$, let $a_k,a\colon\Omega\to[1,\Lambda]$ be Borel measurable with $a_k\to a$ a.e., let $P>1$ and $p_k,p\in(1,P]$ with $p_k\to p$, and let
\begin{equation*}
\vp_k(x,z):=a_k(x)|z|^{p_k}\qquad\text{and}\qquad\vp(x,z):=a(x)|z|^p\,.
\end{equation*}
Then (H0) holds with $q_k=p_k$, $q=p$, $Q=P$, $\psi=0$, $L=\Lambda$, $\nu=1$ and $\ell=0$, and (H1) holds, while (H2) is not required since $p>1$. The limit satisfies (D) by Proposition~\ref{prop:density}\,(b). In contrast to linear growth, see Example~\ref{ex:counter} and (c), neither continuity of the weights nor the one-sided uniform condition $\eps_k\to0$ is needed: for $p>1$, the gradients of maps with bounded energies are equi-integrable, so that they cannot concentrate on small sets where $a_k$ is smaller than $a$.
\item \emph{Autonomous integrands with $(p,q)$-growth.} Let $\Omega$ be star-shaped with respect to a ball, let $1<p_k\leq q_k\leq Q$ with $p_k\to p>1$ and $q_k\to q$, and let
\begin{equation*}
\vp_k(z):=|z|^{p_k}+|ze_1|^{q_k}\qquad\text{and}\qquad\vp(z):=|z|^p+|ze_1|^q\,,
\end{equation*}
where $ze_1\in\R^N$ denotes the first column of $z$. Since $|z|^{p_k}\leq1+|z|^{q_k}$, (H0) holds with $\psi\equiv1$, $L=2$, $\nu=1$ and $\ell=0$, and (H1) holds. By Proposition~\ref{prop:density}\,(c), the limit satisfies (D) for all exponents $1<p\leq q$; in particular, the Lavrentiev phenomenon does not occur for these integrands on such domains.
\item \emph{Double phase integrands.} Let $1<p_k\leq q_k\leq Q$ with $p_k\to p>1$ and $q_k\to q$, let $\Lambda\geq0$, let $a_k,a\colon\Omega\to[0,\Lambda]$ be Borel measurable with $a_k\to a$ a.e., and let
\begin{equation*}
\vp_k(x,z):=|z|^{p_k}+a_k(x)|z|^{q_k}\qquad\text{and}\qquad\vp(x,z):=|z|^p+a(x)|z|^q\,.
\end{equation*}
Then (H0) holds with $\psi\equiv1$, $L=1+\Lambda$, $\nu=1$ and $\ell=0$, and (H1) holds, while (H2) is not required since $p>1$. Suppose that $a\in C^{0,\alpha}(\cOmega)$ for some $\alpha\in(0,1]$ and that $q\leq p+\alpha\max\{1,p/n\}$. Then the limit satisfies (D) by Proposition~\ref{prop:doublephase} with $\beta=\alpha$. These conditions concern only the limit: the weights $a_k$ need not be continuous, and the inequality $q_k\leq p_k+\alpha\max\{1,p_k/n\}$ is not required.
\end{enumerate}
\end{example}

\begin{rem}\label{rem:lavrentiev}
Hypothesis (D) cannot be dropped in Theorem~\ref{thm:mosco}\,(b). Let $\vp\in\cI_{p,q}$ with $1<p<q$, and let $\bc\in\{\Dir,\Neu\}$, with $\ell=0$ if $\bc=\Neu$. If (D) fails, which may happen for $x$-dependent integrands by Remark~\ref{rem:Dgeneral}, part (a) of Theorem~\ref{thm:mosco} remains valid, but our construction of recovery sequences is not available, and the Mosco limit depends on the approximating sequence. For $\vp_k:=\vp$ it is $\Phi^\bc$: (M1) holds by Theorem~\ref{thm:mosco}\,(a) for the constant sequence, and (M2) holds with $u_k:=u$. For
\begin{equation*}
\vp_k(x,z):=\vp(x,z)+\frac1k|z|^q
\end{equation*}
it is the relaxation of $\Phi^\bc$ with respect to Lipschitz maps, which may contain an additional singular term, as in the relaxation results of~\cite{BM92,ABF03}. To make this precise, let $r\in\{1,2\}$, and let $\overline{\Phi}_r$ be the lower semicontinuous envelope in $L^r(\Omega;\R^N)$ of the functional which equals $\Phi^\bc$ on $\Lip_\bc$ and $\infty$ elsewhere. We claim that $\Phi^\bc_k$ converges to $\overline{\Phi}_r$ in the sense of Mosco in $L^r(\Omega;\R^N)$.

\emph{The energies $\Phi^\bc_k$.} The integrands $\vp_k$ satisfy (H0) with $p_k=p$, $q_k=q$ and with $L+1$ in place of $L$, and (H1) holds. Their energies are $\Phi^\bc_k(v)=\Phi^\bc(v)+\frac1k\|\nabla v\|^q_{L^q}$ for $v\in W^{1,p}_\bc$. If $\Phi^\bc_k(v)<\infty$, then $v\in W^{1,p}_\bc$ and $\nabla v\in L^q(\Omega;\RNn)$, since $\Phi^\bc(v)>-\infty$. Then $v\in W^{1,q}_\bc$ by the remarks preceding~\eqref{eq:poincare}, applied in $\Omega$ and, if $\bc=\Dir$, to $\overline v$ in a ball containing $\cOmega$; the details are those of Step~3 of the proof of Theorem~\ref{thm:mosco}\,(a) for $p>1$ below. Moreover, $\overline{\Phi}_r\leq\Phi^\bc$ on $W^{1,q}_\bc\cap L^r(\Omega;\R^N)$. Indeed, for $v$ in this set, the maps $T^\bc_tv\in\Lip_\bc$ of Lemma~\ref{lem:translation} converge to $v$ in $W^{1,q}(\Omega;\R^N)$ and in $L^r(\Omega;\R^N)$ as $t\downarrow0$, and $\Phi^\bc(T^\bc_tv)\to\Phi^\bc(v)$ by the argument of Step~1 in the proof of Proposition~\ref{prop:density}\,(b), with $q$ in place of $p$.

\emph{Lower bound.} The functional $\overline{\Phi}_r$ is lower semicontinuous, and it is convex, because it is the lower semicontinuous envelope of a convex functional; recall that $\Phi^\bc$ is convex by Corollary~\ref{cor:lsc} and that $\Lip_\bc$ is a linear space. Hence it is weakly lower semicontinuous. Let $u_k\weakto u$ weakly in $L^r(\Omega;\R^N)$. If $\Phi^\bc_k(u_k)<\infty$, then $u_k\in W^{1,q}_\bc$, and therefore $\Phi^\bc_k(u_k)\geq\Phi^\bc(u_k)\geq\overline{\Phi}_r(u_k)$. Consequently, $\liminf_k\Phi^\bc_k(u_k)\geq\liminf_k\overline{\Phi}_r(u_k)\geq\overline{\Phi}_r(u)$.

\emph{Upper bound.} Let $u\in L^r(\Omega;\R^N)$. If $\overline{\Phi}_r(u)=\infty$, then (M2) holds with $u_k:=u$. Let $\overline{\Phi}_r(u)<\infty$. Since $L^r(\Omega;\R^N)$ is a metric space, there are $w_j\in\Lip_\bc$ with $w_j\to u$ in $L^r(\Omega;\R^N)$ and $\Phi^\bc(w_j)\to\overline{\Phi}_r(u)$. For fixed $j$, $\Phi^\bc_k(w_j)=\Phi^\bc(w_j)+\frac1k\|\nabla w_j\|^q_{L^q}\to\Phi^\bc(w_j)$ as $k\to\infty$. The diagonal argument in Step~3 of the proof of Theorem~\ref{thm:mosco}\,(b) below, with $\overline{\Phi}_r(u)$ in place of $\Phi^\bc(u)$, gives $u_k\to u$ in $L^r(\Omega;\R^N)$ with $\limsup_k\Phi^\bc_k(u_k)\leq\overline{\Phi}_r(u)$.

\emph{Conclusion.} Since $\Phi^\bc$ is lower semicontinuous on $L^r(\Omega;\R^N)$ by Corollary~\ref{cor:lsc}, we have $\overline{\Phi}_r\geq\Phi^\bc$. Equality holds both for $r=1$ and for $r=2$ if and only if $\vp$ satisfies (D). To see this, let $u\in L^r(\Omega;\R^N)$ with $\Phi^\bc(u)<\infty$; if $\Phi^\bc(u)=\infty$, then also $\overline{\Phi}_r(u)=\infty$. Since $\overline{\Phi}_r\geq\Phi^\bc$ and $L^r(\Omega;\R^N)$ is a metric space, $\overline{\Phi}_r(u)=\Phi^\bc(u)$ holds if and only if there are $w_j\in\Lip_\bc$ with $w_j\to u$ in $L^r(\Omega;\R^N)$ and $\Phi^\bc(w_j)\to\Phi^\bc(u)$. If (D) holds, its maps $w_j$ have this property. Conversely, if equality holds for both $r$, then (D) holds: for $u\in L^2(\Omega;\R^N)$ we take the maps $w_j$ for $r=2$, which also converge in $L^1$, because $\Omega$ is bounded, and for all other $u$ those for $r=1$. Since Mosco limits are unique, we conclude: if (D) fails, then, for $r=1$ or for $r=2$, the energies $\Phi^\bc_k$ do not converge to $\Phi^\bc$ in the sense of Mosco in $L^r(\Omega;\R^N)$, although (H0) and (H1) hold.
\end{rem}

\subsection{Proof of Theorem~\ref{thm:mosco}}

\begin{lem}\label{lem:recession-bound}
Assume \textup{(H0)} and \textup{(H2)} with $p=1$. Let $\eta>0$, let $k_\eta$ be as in \textup{(H2)}, and let $k\geq k_\eta$ with $p_k=1$. Then $\vp_k^\infty(x,z)\geq\vp^\infty(x,z)-\eta|z|$ for all $(x,z)\in\cOmega\times\RNn$.
\end{lem}

\begin{proof}
For $z=0$ both sides vanish. Let $x\in\cOmega$ and $z\neq0$. We evaluate the limit defining $\vp_k^\infty(x,z)$ along points at which (H2) holds. Let $G\subset\Omega$ be a set of full measure on which the inequality in (H2) holds for $\vp_k$ and all $z$. Since $G$ is dense in $\cOmega$, we may choose $\tilde x_j\in G$ with $\tilde x_j\to x$, and then $t_j\downarrow0$ with $t_j\psi(\tilde x_j)\to0$, which is possible since $\psi$ is finite everywhere. We apply (H2) at the points $(\tilde x_j,z/t_j)$ and multiply by $t_j$. By the positive $1$-homogeneity of $\vp^\infty(\tilde x_j,\cdot)$,
\begin{equation*}
t_j\,\vp_k\Big(\tilde x_j,\frac z{t_j}\Big)\geq\vp^\infty(\tilde x_j,z)-\eta|z|-t_j\big(c_\eta+\psi(\tilde x_j)\big)\qquad\text{for all }j\,.
\end{equation*}
As $j\to\infty$, the left-hand side tends to $\vp_k^\infty(x,z)$ by (R) for $\vp_k$, and the right-hand side tends to $\vp^\infty(x,z)-\eta|z|$ by the continuity of $\vp^\infty$, see Lemma~\ref{lem:integrand}\,(a).
\end{proof}

\begin{proof}[Proof of Theorem~\ref{thm:mosco}\,\textup{(a)} for $p=1$]
We interpret the energies $\Phi^\bc_k(u_k)$ as the total masses of nonnegative measures $\lambda_k$ on $\cOmega$ and pass to a weak$^*$ limit $\lambda$. It then suffices to bound $\lambda$ from below by the energy density of $u$, separately for its absolutely continuous part (Step 3) and for its singular part (Step 4). For the absolutely continuous part we compare, near a Lebesgue point $x_0$, $\vp_k(x,z)$ with $\vp(x_0,z)$: for bounded $|z|$ by the pointwise convergence (H1), and for large $|z|$ by (H2). For the singular part only large gradients matter, and (H2) reduces the claim to Reshetnyak's theorem for the continuous integrand $\vp^\infty$.

Let $u_k\weakto u$ weakly in $L^r(\Omega;\R^N)$. Since $\Omega$ is bounded, also $u_k\weakto u$ weakly in $L^1(\Omega;\R^N)$, and $\sup_k\|u_k\|_{L^1}<\infty$. Let $\alpha:=\liminf_k\Phi^\bc_k(u_k)$, and assume without loss of generality that $\alpha<\infty$. Since (H0)--(H2) are inherited by subsequences, we may pass to subsequences, which we do not relabel, and assume that $\Phi^\bc_k(u_k)\to\alpha$ and $\sup_k\Phi^\bc_k(u_k)<\infty$. By~\eqref{eq:coercive} and~\eqref{eq:coercive-p}, $\alpha\geq-\|\psi\|_{L^1}$ is finite.

\emph{Step 1: Compactness.} By~\eqref{eq:coercive-V} for $\vp_k$, with the constants $\nu$ and $\psi$ which do not depend on $k$, $\sup_kV^\bc(u_k)<\infty$.

If $\bc=\Dir$, the extensions $\overline{u}_k$ are bounded in $\BV(\R^n;\R^N)$, since $|D\overline{u}_k|(\R^n)=V^\Dir(u_k)$, and they are supported in $\cOmega$. By the compactness of the embedding of $\BV$ into $L^1$ on a ball containing $\cOmega$, a subsequence converges in $L^1(\R^n;\R^N)$. The limit vanishes outside $\cOmega$, and it equals $u$ in $\Omega$, since $u_k\weakto u$ weakly in $L^1(\Omega;\R^N)$. Hence it is $\overline u$. By fact (i) in Section~\ref{sec:prelim}, $\overline u\in\BV(\R^n;\R^N)$, so that $u\in\BV(\Omega;\R^N)$, and $D\overline{u}_k\wsto D\overline{u}$ in $\M(\R^n;\RNn)$. If $\bc=\Neu$, then $(u_k)$ is bounded in $\BV(\Omega;\R^N)$, and facts (ii) and (i) give $u_k\to u$ in $L^1(\Omega;\R^N)$ for a subsequence, $u\in\BV(\Omega;\R^N)$, and $Du_k\wsto Du$ in $\M(\Omega;\RNn)$.

We set $U:=\R^n$ if $\bc=\Dir$ and $U:=\Omega$ if $\bc=\Neu$. In both cases, $D_\bc u_k\wsto D_\bc u$ in $\M(U;\RNn)$, where all measures are regarded as measures on $U$ concentrated on $U\cap\cOmega$. For Neumann conditions we only have weak$^*$ convergence in the open set $\Omega$, since mass may concentrate at $\partial\Omega$. This is harmless, because $D_\Neu u$ does not charge $\partial\Omega$ and the energy densities are normalized to be nonnegative in the next step.

\emph{Step 2: Normalization and limit measures.} We set
\begin{equation*}
\hvp_k(x,z):=\vp_k(x,z)+\ell:z+\psi(x),\qquad\hvp_k^\infty(x,z):=\vp_k^\infty(x,z)+\ell:z\,,
\end{equation*}
where $\hvp_k^\infty$ is defined only if $p_k=1$, and we define $\hvp$ and $\hvp^\infty:=\vp^\infty+\ell:(\cdot)$ analogously. By (K$_{p_k}$), $\hvp_k(x,z)\geq\nu|z|^{p_k}\geq0$, and, if $p_k=1$, then $\hvp_k^\infty(x,z)\geq\nu|z|$ by Lemma~\ref{lem:integrand}\,(a); the same holds for $\hvp$ and $\hvp^\infty$. If $p_k>1$, then $u_k\in W^{1,p_k}_\bc$ and $D^s_\bc u_k=0$, so that the second term in the following definition vanishes. Define $\lambda_k\in\M^+(\cOmega)$ by
\begin{equation*}
\lambda_k:=\hvp_k(\cdot,\nabla u_k)\,\Leb\llcorner\Omega+\hvp_k^\infty\Big(\cdot,\frac{dD^s_\bc u_k}{d|D^s_\bc u_k|}\Big)|D^s_\bc u_k|\,.
\end{equation*}
The terms with $\ell$ add up to $\int_{\cOmega}\ell:dD_\bc u_k$ in the total mass. This integral vanishes by~\eqref{eq:nullLagrangian} if $\bc=\Dir$, and since $\ell=0$ if $\bc=\Neu$. Hence $\lambda_k(\cOmega)=\Phi^\bc_k(u_k)+\|\psi\|_{L^1}$. The sequences $(\lambda_k)$ and $(|D_\bc u_k|)$ are bounded in $\M^+(\cOmega)$. Passing to a further subsequence, $\lambda_k\wsto\lambda$ and $|D_\bc u_k|\wsto m$ in $\M^+(\cOmega)$. Since $\cOmega$ is compact, the total masses converge, and $\lambda(\cOmega)=\alpha+\|\psi\|_{L^1}$. In the same way,
\begin{equation*}
\Phi^\bc(u)+\|\psi\|_{L^1}=\int_\Omega\hvp(x,\nabla u)\,dx+\int_{\cOmega}\hvp^\infty\Big(x,\frac{dD^s_\bc u}{d|D^s_\bc u|}\Big)\,d|D^s_\bc u|\,.
\end{equation*}
We claim that it suffices to prove
\begin{align}
\frac{d\lambda^a}{d\Leb}(x_0)&\geq\hvp(x_0,\nabla u(x_0))\qquad\text{for }\Leb\text{-a.e.\ }x_0\in\Omega\,,\label{eq:ac-claim}\\
\lambda^s\llcorner U&\geq\hvp^\infty\Big(\cdot,\frac{dD^s_\bc u}{d|D^s_\bc u|}\Big)|D^s_\bc u|\qquad\text{as measures on }U\cap\cOmega\,.\label{eq:s-claim}
\end{align}
Indeed, $\lambda^a$ is concentrated on $\Omega$, since $\Leb(\partial\Omega)=0$, and $D^s_\bc u$ is concentrated on $U\cap\cOmega$. Integrating~\eqref{eq:ac-claim} over $\Omega$ and evaluating~\eqref{eq:s-claim} on $U\cap\cOmega$, we obtain
\begin{equation*}
\Phi^\bc(u)+\|\psi\|_{L^1}\leq\lambda^a(\Omega)+\lambda^s(U\cap\cOmega)=\lambda(U\cap\cOmega)\leq\lambda(\cOmega)=\alpha+\|\psi\|_{L^1}\,,
\end{equation*}
which is (M1).

\emph{Step 3: The absolutely continuous part.} We prove~\eqref{eq:ac-claim} in five parts. First, we control the dependence of the integrands on $k$ and on $x$ for $|z|\leq R$. We then fix a point $x_0$ and bound $\hvp_k(x,\cdot)$ from below by $\hvp(x_0,\cdot)$ for $x$ near $x_0$, up to error terms. With this bound we let $k\to\infty$ on a small ball around $x_0$ by means of Lemma~\ref{lem:perspective}\,(c), and finally we let the radius of the ball tend to zero. The error terms vanish in these limits and as $R\to\infty$ and $\eta\downarrow0$, where $\eta$ is the parameter in (H2).

\emph{Oscillation of the integrands on bounded sets.} For $R\in\N$ and $x,x_0\in\Omega$ we set
\begin{equation*}
\omega_k(x,R):=\sup_{|z|\leq R}|\vp_k(x,z)-\vp(x,z)|,\qquad\theta_{x_0}(x,R):=\sup_{|z|\leq R}|\hvp(x,z)-\hvp(x_0,z)|\,.
\end{equation*}
The first quantity measures the distance of $\vp_k$ from $\vp$ at the same point $x$, and the second one the oscillation of $\hvp$ in $x$.

For a.e.\ $x$, the functions $\vp_k(x,\cdot)$ and $\vp(x,\cdot)$ are continuous, so the suprema may be taken over a countable dense set and are measurable in $x$. By (L$_{q_k}$) and (L), $0\leq\omega_k(x,R)\leq2\psi(x)+2LR^Q$. By (H1) and~\cite[Theorem~10.8]{Roc70}, $\omega_k(x,R)\to0$ for a.e.\ $x$. Hence $\omega_k(\cdot,R)\to0$ in $L^1(\Omega)$ by dominated convergence.

We consider the map $x\mapsto\hvp(x,\cdot)|_{\overline{B}_R(0)}$ with values in the separable Banach space $C(\overline{B}_R(0))$. It is defined for a.e.\ $x$, and it is strongly measurable, because $x\mapsto\hvp(x,z)$ is measurable for every $z$ and the Borel $\sigma$-algebra of $C(\overline{B}_R(0))$ is generated by the point evaluations. Since $\|\hvp(x,\cdot)\|_{C(\overline{B}_R(0))}\leq2\psi(x)+(L+|\ell|)R$, it is Bochner integrable. Note that $\theta_{x_0}(x,R)$ is the norm in $C(\overline{B}_R(0))$ of the difference of the values of this map at $x$ and at $x_0$. By the Lebesgue differentiation theorem for Bochner integrable functions, for a.e.\ $x_0\in\Omega$ we therefore have
\begin{equation*}
\lim_{\varrho\downarrow0}\frac{1}{\Leb(B_\varrho)}\int_{B_\varrho(x_0)}\theta_{x_0}(x,R)\,dx=0\qquad\text{for every }R\in\N\,.
\end{equation*}

\emph{Choice of $x_0$.} We now fix $x_0\in\Omega$ such that $\vp(x_0,\cdot)$ is convex and satisfies the bounds (L) and (K) at $x_0$, $x_0$ is a Lebesgue point of $\nabla u$, the preceding property holds for every $R\in\N$, and~\eqref{eq:besicovitch} holds at $x_0$ for $\lambda$ and for $m$ (extended by zero to $\R^n$), with finite densities. Almost every point of $\Omega$ has these properties. Let $f_{x_0}:=\hvp(x_0,\cdot)$. Then $f_{x_0}\geq0$ is convex and $(L+|\ell|)$-Lipschitz, and $f_{x_0}^\infty=\vp^\infty(x_0,\cdot)+\ell:(\cdot)$ by Lemma~\ref{lem:integrand}\,(b).

\emph{Comparison of $\hvp_k(x,\cdot)$ with $f_{x_0}$.} Fix $\eta\in(0,1)$ and $R\in\N$, and let $k_\eta$ and $c_\eta$ be the numbers from (H2) for this $\eta$. We claim that there are $\delta_\eta>0$ and $\kappa>0$, namely
\begin{equation*}
\kappa:=\frac{2\psi(x_0)+c_\eta}R+2\eta\,,
\end{equation*}
such that, for all $k\geq k_\eta$ and a.e.\ $x\in B_{\delta_\eta}(x_0)\cap\Omega$,
\begin{equation}\label{eq:comparison}
\hvp_k(x,z)\geq f_{x_0}(z)-\omega_k(x,R)-\theta_{x_0}(x,R)-\kappa|z|\qquad\text{for all }z\in\RNn\,.
\end{equation}
By Lemma~\ref{lem:integrand}\,(a), $\vp^\infty$ is uniformly continuous on the product of $\cOmega$ and the unit sphere. By homogeneity, there is $\delta_\eta>0$ with $|\vp^\infty(x,z)-\vp^\infty(x_0,z)|\leq\eta|z|$ for $|x-x_0|<\delta_\eta$ and all $z$. Let $k\geq k_\eta$ and let $x\in B_{\delta_\eta}(x_0)\cap\Omega$ be such that (H2) holds at $x$.

If $|z|\geq R$, we use (H2). The term $\psi(x)$ in (H2) cancels against the normalization of $\hvp_k$. With Lemma~\ref{lem:integrand}\,(b) at $x_0$, that is, $f_{x_0}(z)\leq f_{x_0}(0)+f_{x_0}^\infty(z)$, we obtain
\begin{align*}
\hvp_k(x,z)&\geq\vp^\infty(x,z)+\ell:z-\eta|z|-c_\eta\geq f_{x_0}^\infty(z)-2\eta|z|-c_\eta\\
&\geq f_{x_0}(z)-f_{x_0}(0)-2\eta|z|-c_\eta\geq f_{x_0}(z)-2\psi(x_0)-c_\eta-2\eta|z|\,,
\end{align*}
where we used $f_{x_0}(0)=\vp(x_0,0)+\psi(x_0)\leq2\psi(x_0)$. Since $1\leq|z|/R$, the right-hand side is at least $f_{x_0}(z)-\kappa|z|$, and~\eqref{eq:comparison} follows. If $|z|<R$, then the definitions of $\omega_k$ and $\theta_{x_0}$ give
\begin{equation*}
\hvp_k(x,z)\geq\hvp(x,z)-\omega_k(x,R)\geq f_{x_0}(z)-\omega_k(x,R)-\theta_{x_0}(x,R)\,,
\end{equation*}
and~\eqref{eq:comparison} follows again.

If $p_k=1$, we also need a bound for the recession function: by Lemma~\ref{lem:recession-bound} and the choice of $\delta_\eta$, $\hvp_k^\infty(x,z)\geq\vp^\infty(x_0,z)+\ell:z-2\eta|z|\geq f_{x_0}^\infty(z)-\kappa|z|$ for all $x\in B_{\delta_\eta}(x_0)\cap\cOmega$ and all $z$.

\emph{Passage to the limit on small balls.} Let now $\varrho\in(0,\delta_\eta)$ with $\overline{B}_\varrho(x_0)\subset\Omega$, and write $B_\varrho:=B_\varrho(x_0)$. Let $G_{B_\varrho}$ be the functional of Lemma~\ref{lem:perspective}\,(c) for $f=f_{x_0}$ on the ball $B_\varrho$, that is,
\begin{equation*}
G_{B_\varrho}(v)=\int_{B_\varrho}f_{x_0}(\nabla v)\,dx+\int_{B_\varrho}f_{x_0}^\infty\Big(\frac{dD^sv}{d|D^sv|}\Big)\,d|D^sv|\qquad\text{for }v\in\BV(B_\varrho;\R^N)\,.
\end{equation*}
Since $\overline{B}_\varrho\subset\Omega$, the measures $D_\bc u_k$ and $Du_k$ coincide on $\overline{B}_\varrho$. We insert $z=\nabla u_k(x)$ in~\eqref{eq:comparison} and $z=dD^s_\bc u_k/d|D^s_\bc u_k|$ in the bound for $\hvp_k^\infty$, and integrate over $B_\varrho$ with respect to $\Leb$ and $|D^s_\bc u_k|$, respectively. The terms with $\kappa$ add up to $\kappa\,|D_\bc u_k|(B_\varrho)$. This gives, for $k\geq k_\eta$,
\begin{equation*}
\lambda_k(\overline{B}_\varrho)\geq\lambda_k(B_\varrho)\geq G_{B_\varrho}(u_k)-\int_{B_\varrho}\big(\omega_k(x,R)+\theta_{x_0}(x,R)\big)\,dx-\kappa\,|D_\bc u_k|(\overline{B}_\varrho)\,.
\end{equation*}
We let $k\to\infty$. By~\eqref{eq:portmanteau}, we have $\lambda(\overline{B}_\varrho)\geq\limsup_k\lambda_k(\overline{B}_\varrho)$ and also $\limsup_k|D_\bc u_k|(\overline{B}_\varrho)\leq m(\overline{B}_\varrho)$. Since $u_k\to u$ in $L^1(B_\varrho;\R^N)$ and $\sup_k|Du_k|(B_\varrho)<\infty$, Lemma~\ref{lem:perspective}\,(c), applied on $B_\varrho$, gives
\begin{equation*}
\liminf_{k\to\infty}G_{B_\varrho}(u_k)\geq G_{B_\varrho}(u)\geq\int_{B_\varrho}f_{x_0}(\nabla u)\,dx\,,
\end{equation*}
where the second inequality holds since $f_{x_0}^\infty\geq0$. Finally, $\int_{B_\varrho}\omega_k(x,R)\,dx\to0$. Therefore
\begin{equation*}
\lambda(\overline{B}_\varrho)\geq\int_{B_\varrho}f_{x_0}(\nabla u)\,dx-\int_{B_\varrho}\theta_{x_0}(x,R)\,dx-\kappa\,m(\overline{B}_\varrho)\,.
\end{equation*}

\emph{Localization at $x_0$.} We divide by $\Leb(B_\varrho)$ and let $\varrho\downarrow0$. By~\eqref{eq:besicovitch}, the left-hand side tends to $\frac{d\lambda^a}{d\Leb}(x_0)$. Since $f_{x_0}$ is $(L+|\ell|)$-Lipschitz and $x_0$ is a Lebesgue point of $\nabla u$,
\begin{equation*}
\Big|\frac1{\Leb(B_\varrho)}\int_{B_\varrho}f_{x_0}(\nabla u)\,dx-f_{x_0}(\nabla u(x_0))\Big|\leq\frac{L+|\ell|}{\Leb(B_\varrho)}\int_{B_\varrho}|\nabla u-\nabla u(x_0)|\,dx\to0\,,
\end{equation*}
so that the first term on the right tends to $f_{x_0}(\nabla u(x_0))=\hvp(x_0,\nabla u(x_0))$. The second term tends to zero by the choice of $x_0$, and for the third term we use~\eqref{eq:besicovitch} again. This yields
\begin{equation*}
\frac{d\lambda^a}{d\Leb}(x_0)\geq\hvp(x_0,\nabla u(x_0))-\Big(\frac{2\psi(x_0)+c_\eta}{R}+2\eta\Big)\frac{dm^a}{d\Leb}(x_0)\,.
\end{equation*}
The point $x_0$ and the density of $m^a$ do not depend on $R$ and $\eta$, and $c_\eta$ does not depend on $R$. Letting first $R\to\infty$ and then $\eta\downarrow0$ proves~\eqref{eq:ac-claim}.

\emph{Step 4: The singular part.} \emph{Comparison with a $1$-homogeneous integrand.} Fix $\eta\in(0,1)$ and let
\begin{equation*}
f_\eta(x,z):=\vp^\infty(x,z)+\ell:z+\eta|z|\qquad\text{for }(x,z)\in\cOmega\times\RNn\,.
\end{equation*}
By Lemma~\ref{lem:integrand}\,(a), $f_\eta$ is continuous, convex and positively $1$-homogeneous in $z$, and $f_\eta\geq\eta|z|\geq0$. For $k\geq k_\eta$, (H2) gives
\begin{equation*}
\hvp_k(x,z)\geq\vp^\infty(x,z)+\ell:z-\eta|z|-c_\eta=f_\eta(x,z)-2\eta|z|-c_\eta\qquad\text{for a.e.\ }x\in\Omega\text{ and all }z\,,
\end{equation*}
and, if $p_k=1$, Lemma~\ref{lem:recession-bound} gives $\hvp^\infty_k\geq f_\eta-2\eta|\cdot|$ on $\cOmega\times\RNn$. We set
\begin{equation*}
\gamma_k:=f_\eta\Big(\cdot,\frac{dD_\bc u_k}{d|D_\bc u_k|}\Big)|D_\bc u_k|=f_\eta(\cdot,\nabla u_k)\,\Leb\llcorner\Omega+f_\eta\Big(\cdot,\frac{dD^s_\bc u_k}{d|D^s_\bc u_k|}\Big)|D^s_\bc u_k|\in\M^+(\cOmega)\,,
\end{equation*}
where the equality follows from the $1$-homogeneity of $f_\eta(x,\cdot)$. Inserting $\nabla u_k$ and $dD^s_\bc u_k/d|D^s_\bc u_k|$ in the two lower bounds, we obtain
\begin{equation}\label{eq:nu-bound}
\lambda_k+2\eta|D_\bc u_k|+c_\eta\Leb\llcorner\Omega\geq\gamma_k\qquad\text{for }k\geq k_\eta\,.
\end{equation}
Since $f_\eta(x,z)\leq(L+|\ell|+1)|z|$, we have $\gamma_k(\cOmega)\leq(L+|\ell|+1)V^\bc(u_k)$. Hence a further subsequence satisfies $\gamma_k\wsto\gamma_\eta$ in $\M^+(\cOmega)$, and~\eqref{eq:nu-bound} yields $\lambda+2\eta m+c_\eta\Leb\llcorner\Omega\geq\gamma_\eta$.

\emph{Lower bound for $\gamma_\eta$.} We claim that $\gamma_\eta\llcorner U\geq\sigma_\eta:=f_\eta(\cdot,dD_\bc u/d|D_\bc u|)\,|D_\bc u|$ as measures on $U\cap\cOmega$. To apply Reshetnyak's theorem on open subsets of $U$, we extend $f_\eta$ to $U$. Let $F_\eta\colon U\times\RNn\to[0,\infty]$ be given by $F_\eta:=f_\eta$ on $(U\cap\cOmega)\times\RNn$ and, if $\bc=\Dir$, by $F_\eta(x,0):=0$ and $F_\eta(x,z):=\infty$ for $x\in\R^n\setminus\cOmega$ and $z\neq0$. Then $F_\eta(x,\cdot)$ is convex and positively $1$-homogeneous for every $x\in U$. Moreover, $F_\eta$ is lower semicontinuous: it is continuous on the relatively closed set $(U\cap\cOmega)\times\RNn$; at points $(x,z)$ with $x\notin\cOmega$ and $z\neq0$ it equals $\infty$ in a neighborhood; and at points $(x,0)$ it attains its minimal value $0$. The values of $F_\eta$ outside $\cOmega$ do not enter the integrals below, since $D_\bc u_k$ and $D_\bc u$ are concentrated on $\cOmega$.

Let $V\subset U$ be open, and let $V'$ be open with $\overline{V}'\subset V$ and $\overline{V}'$ compact. By Theorem~\ref{thm:reshetnyak} on $V'$, applied to $D_\bc u_k\llcorner V'\wsto D_\bc u\llcorner V'$, and by~\eqref{eq:portmanteau} for the compact set $\overline{V}'\cap\cOmega$,
\begin{equation*}
\sigma_\eta(V')\leq\liminf_{k\to\infty}\gamma_k(V')\leq\limsup_{k\to\infty}\gamma_k(\overline{V}'\cap\cOmega)\leq\gamma_\eta(\overline{V}'\cap\cOmega)\leq\gamma_\eta(V\cap\cOmega)\,.
\end{equation*}
Taking the supremum over $V'$ gives $\sigma_\eta(V)\leq\gamma_\eta(V\cap\cOmega)$ for every open $V\subset U$. By outer regularity of finite measures, the same inequality holds for all Borel subsets of $U$, which is the claim.

\emph{Conclusion.} We combine the claim with $\lambda+2\eta m+c_\eta\Leb\llcorner\Omega\geq\gamma_\eta$ and take singular parts with respect to $\Leb$. This preserves inequalities between measures in $\M^+$, since the singular parts of finitely many measures are their restrictions to a common $\Leb$-null set. The term with $c_\eta$ is absolutely continuous and disappears. This is why the constant $c_\eta$ in (H2) may be arbitrarily large. The singular part of $D_\bc u$ is $D^s_\bc u$, so that
\begin{equation*}
\lambda^s\llcorner U+2\eta\,m^s\geq\sigma_\eta^s=f_\eta\Big(\cdot,\frac{dD^s_\bc u}{d|D^s_\bc u|}\Big)|D^s_\bc u|\geq\hvp^\infty\Big(\cdot,\frac{dD^s_\bc u}{d|D^s_\bc u|}\Big)|D^s_\bc u|\,,
\end{equation*}
where the last inequality holds since $f_\eta=\hvp^\infty+\eta|\cdot|$. The measures $\lambda$ and $m$ do not depend on $\eta$. Letting $\eta\downarrow0$ proves~\eqref{eq:s-claim}.
\end{proof}

\begin{rem}[Reduction to the constant sequence]\label{rem:comparison}
For $p=1$, Theorem~\ref{thm:mosco}\,(a) can also be deduced from its special case $\vp_k:=\vp$, more precisely, from the lower semicontinuity of $\Phi^\bc$ with respect to strong convergence in $L^1(\Omega;\R^N)$. This is done by the comparison argument from Step~2 of the proof of~\cite[Theorem~3.1]{Jes23}, with the integrands identified as in the discussion after Example~\ref{ex:counter}. The argument is as follows.

Let $u_k\weakto u$ weakly in $L^r(\Omega;\R^N)$. As in the preceding proof, we may assume that $\Phi^\bc_k(u_k)\to\alpha<\infty$ and $\sup_k\Phi^\bc_k(u_k)<\infty$. For every $k$ there is $w_k\in W^{1,1}_\bc$ such that
\begin{equation*}
\|w_k-u_k\|_{L^1}\leq\frac1k\,,\qquad|\Phi^\bc_k(w_k)-\Phi^\bc_k(u_k)|\leq\frac1k\,,\qquad\Phi^\bc_k(w_k)=\int_\Omega\vp_k(x,\nabla w_k)\,dx\,.
\end{equation*}
Indeed, if $p_k>1$, we take $w_k:=u_k\in W^{1,p_k}_\bc$. If $p_k=1$, then $\vp_k$ satisfies (D) by Proposition~\ref{prop:density}\,(a), and we take a suitable $w_k\in\Lip_\bc$. Then $w_k\weakto u$ weakly in $L^1(\Omega;\R^N)$, and $B:=\sup_k\|\nabla w_k\|_{L^1}<\infty$ by~\eqref{eq:coercive-V} for $\vp_k$. By Step~1 of the preceding proof, applied to $(w_k)$, we may pass to a subsequence with $w_k\to u$ in $L^1(\Omega;\R^N)$. Hence $\Phi^\bc(u)\leq\liminf_k\Phi^\bc(w_k)$ by the lower semicontinuity of $\Phi^\bc$.

Fix $\eta>0$ and $R\in\N$, let $k_\eta$ and $c_\eta$ be as in (H2), and let $k\geq k_\eta$. We set $E_{k,R}:=\{x\in\Omega:|\nabla w_k(x)|\geq R\}$, so that $\Leb(E_{k,R})\leq B/R$. For a.e.\ $x\in\Omega\setminus E_{k,R}$ we have $\vp_k(x,\nabla w_k)\geq\vp(x,\nabla w_k)-\omega_k(x,R)$ by the definition of $\omega_k$ in Step~3. For a.e.\ $x\in E_{k,R}$ we use (H2) and the inequality $\vp^\infty(x,z)\geq\vp(x,z)-\psi(x)$, which follows from Lemma~\ref{lem:integrand}\,(b) and (L), and obtain
\begin{equation*}
\vp_k(x,\nabla w_k)\geq\vp(x,\nabla w_k)-\eta|\nabla w_k|-c_\eta-2\psi(x)\,.
\end{equation*}
Since $\Phi^\bc(w_k)=\int_\Omega\vp(x,\nabla w_k)\,dx$, integration over $\Omega$ gives
\begin{equation*}
\Phi^\bc_k(w_k)\geq\Phi^\bc(w_k)-\int_\Omega\omega_k(x,R)\,dx-\eta B-\frac{c_\eta B}R-2\int_{E_{k,R}}\psi\,dx\,.
\end{equation*}
We let $k\to\infty$. The left-hand side tends to $\alpha$, and $\omega_k(\cdot,R)\to0$ in $L^1(\Omega)$ by Step~3. Hence
\begin{equation*}
\alpha\geq\Phi^\bc(u)-\eta B-\frac{c_\eta B}R-2\sup_{k\geq k_\eta}\int_{E_{k,R}}\psi\,dx\,.
\end{equation*}
As $R\to\infty$, the last two terms tend to zero; for the last one, this holds since $\psi\in L^1(\Omega)$ and $\Leb(E_{k,R})\leq B/R$ for all $k$. Letting $\eta\downarrow0$, we obtain $\alpha\geq\Phi^\bc(u)$.

In this derivation, Steps~2--4 of the preceding proof are used only for the constant sequence $\vp_k:=\vp$, apart from the definition of $\omega_k$ and the convergence $\omega_k(\cdot,R)\to0$ in $L^1(\Omega)$.
\end{rem}

\begin{proof}[Proof of Theorem~\ref{thm:mosco}\,\textup{(a)} for $p>1$]
We deduce the lower bound from the convergence theorem of Joly and de Th\'elin~\cite[Theorem~1]{JDT76} for convex integral functionals on $L^s$-spaces. We apply it to the gradients in $L^s(\Omega;\RNn)$ with a fixed exponent $s\in(1,p)$, so that the varying exponents $p_k$ and $q_k$ do not enter.

Let $u_k\weakto u$ weakly in $L^r(\Omega;\R^N)$, let $\alpha:=\liminf_k\Phi^\bc_k(u_k)$, and assume without loss of generality that $\alpha<\infty$. Passing to a subsequence, which we do not relabel, we may assume that $\Phi^\bc_k(u_k)\to\alpha$ and $\sup_k\Phi^\bc_k(u_k)<\infty$. We fix $s\in(1,p)$; since $p_k\to p$, we may also assume that $p_k>s$ for all $k$.

\emph{Step 1: Compactness.} We have $u_k\in W^{1,p_k}_\bc$ since $\Phi^\bc_k(u_k)<\infty$, and (K$_{p_k}$) and~\eqref{eq:nullLagrangian} give
\begin{equation*}
\nu\int_\Omega|\nabla u_k|^{p_k}\,dx\leq\Phi^\bc_k(u_k)+\|\psi\|_{L^1}\,.
\end{equation*}
Since $|z|^s\leq1+|z|^{p_k}$, the sequence $(\nabla u_k)$ is bounded in $L^s(\Omega;\RNn)$. Since $(u_k)$ converges weakly in $L^r$, it is bounded in $L^1(\Omega;\R^N)$, and by~\eqref{eq:poincare} it is bounded in $W^{1,s}(\Omega;\R^N)$. By the Rellich--Kondrachov theorem and the weak convergence, after passing to a subsequence, $u_k\to u$ in $L^1(\Omega;\R^N)$, $u\in W^{1,s}(\Omega;\R^N)$, and $\nabla u_k\weakto\nabla u$ weakly in $L^s(\Omega;\RNn)$. If $\bc=\Dir$, the extensions $\overline{u}_k$ are bounded in $W^{1,s}(\R^n;\R^N)$ and converge to $\overline u$ in $L^1(\R^n;\R^N)$, so that $\overline u\in W^{1,s}(\R^n;\R^N)$.

\emph{Step 2: Lower bound for the gradients.} We set
\begin{equation*}
f_k(x,z):=\vp_k(x,z)+\ell:z+\psi(x)\qquad\text{and}\qquad f(x,z):=\vp(x,z)+\ell:z+\psi(x)\,.
\end{equation*}
By (K$_{p_k}$) and (K$_p$), $f_k(x,z)\geq\nu|z|^{p_k}\geq0$ and $f(x,z)\geq\nu|z|^p\geq0$. We claim that
\begin{equation}\label{eq:gradient-bound}
\int_\Omega f(x,\nabla u)\,dx\leq\liminf_{k\to\infty}\int_\Omega f_k(x,\nabla u_k)\,dx\,.
\end{equation}
To this end, we check the assumptions of~\cite[Theorem~1]{JDT76} for the integrands $f_k$ and the space $L^s(\Omega;\RNn)$. For a.e.\ $x$, the functions $f_k(x,\cdot)$ and $f(x,\cdot)$ are convex and finite, hence continuous, so that $f_k$ and $f$ are normal convex integrands. By (H1) and~\cite[Theorem~10.8]{Roc70}, $f_k(x,\cdot)\to f(x,\cdot)$ locally uniformly for a.e.\ $x$. This implies the convergence of the integrands required there, namely $f(x,z)\leq\liminf_kf_k(x,z_k)$ whenever $z_k\to z$, and $f(x,z)=\lim_kf_k(x,z)$; in fact, $f_k(x,z_k)-f(x,z_k)\to0$ and $f(x,z_k)\to f(x,z)$ if $z_k\to z$. It remains to find functions $v_k$, bounded in absolute value by a fixed function in $L^s(\Omega)$, such that $f_k(\cdot,v_k)$ is bounded from above by a fixed function in $L^1(\Omega)$, and to do the same for the conjugate functions $f_k^*(x,\zeta):=\sup_z(\zeta:z-f_k(x,z))$ and the conjugate exponent of $s$. In both cases we may take the zero function: by (L$_{q_k}$) and $f_k\geq0$,
\begin{equation*}
f_k(x,0)=\vp_k(x,0)+\psi(x)\leq2\psi(x)\qquad\text{and}\qquad f_k^*(x,0)=-\inf_zf_k(x,z)\leq0\qquad\text{for a.e.\ }x\in\Omega\,.
\end{equation*}
The theorem now states that the functionals $v\mapsto\int_\Omega f_k(x,v)\,dx$ converge to $v\mapsto\int_\Omega f(x,v)\,dx$ in the sense of Mosco in $L^s(\Omega;\RNn)$. Since $\nabla u_k\weakto\nabla u$ weakly in $L^s(\Omega;\RNn)$, its lower bound gives~\eqref{eq:gradient-bound}.

\emph{Step 3: Conclusion.} We have $\int_\Omega\ell:\nabla u_k\,dx=0$, by~\eqref{eq:nullLagrangian} if $\bc=\Dir$, and since $\ell=0$ if $\bc=\Neu$. Hence $\int_\Omega f_k(x,\nabla u_k)\,dx=\Phi^\bc_k(u_k)+\|\psi\|_{L^1}$, and~\eqref{eq:gradient-bound} yields
\begin{equation*}
\nu\int_\Omega|\nabla u|^p\,dx\leq\int_\Omega f(x,\nabla u)\,dx\leq\alpha+\|\psi\|_{L^1}<\infty\,.
\end{equation*}
Thus $u\in W^{1,s}(\Omega;\R^N)$ has a gradient in $L^p(\Omega;\RNn)$, and the remarks preceding~\eqref{eq:poincare} give $u\in W^{1,p}(\Omega;\R^N)$. If $\bc=\Dir$, then $\overline u\in W^{1,s}(\R^n;\R^N)$ by Step 1, and $\nabla\overline u$ is the extension of $\nabla u$ by zero, hence belongs to $L^p(\R^n;\RNn)$. The same argument on a ball $B$ containing $\cOmega$ gives $\overline u\in W^{1,p}(B;\R^N)$, and since $\overline u$ vanishes outside $\cOmega$, $\overline u\in W^{1,p}(\R^n;\R^N)$. Hence $u\in W^{1,p}_\bc$, so that $\Phi^\bc(u)=\int_\Omega\vp(x,\nabla u)\,dx$ by Definition~\ref{def:functional}\,(b). As for $u_k$, $\int_\Omega\ell:\nabla u\,dx=0$ if $\bc=\Dir$, and $\ell=0$ if $\bc=\Neu$. Therefore $\Phi^\bc(u)=\int_\Omega f(x,\nabla u)\,dx-\|\psi\|_{L^1}\leq\alpha$, which is the assertion.
\end{proof}

\begin{proof}[Proof of Theorem~\ref{thm:mosco}\,\textup{(b)}]
We construct recovery sequences from Lipschitz maps which do not depend on $k$ and combine them by a diagonal argument.

Let $u\in L^r(\Omega;\R^N)$. If $\Phi^\bc(u)=\infty$, we take $u_k:=u$; then $\Phi^\bc_k(u_k)\to\infty$ by (a). Let now $\Phi^\bc(u)<\infty$.

\emph{Step 1: Lipschitz approximations.} By (D), there exist $w_j\in\Lip_\bc$ with $w_j\to u$ in $L^r$ and $\Phi^\bc(w_j)\to\Phi^\bc(u)$.

\emph{Step 2: Convergence of the energies of a fixed Lipschitz map.} For fixed $j$, let $R_j\geq1$ be an upper bound for $\|\nabla w_j\|_{L^\infty}$. Since $\Lip_\bc\subset W^{1,p_k}_\bc$, we have $\Phi^\bc_k(w_j)=\int_\Omega\vp_k(x,\nabla w_j)\,dx$ for every $k$, and similarly for $\Phi^\bc(w_j)$. By (H1), $\vp_k(x,\nabla w_j(x))\to\vp(x,\nabla w_j(x))$ for a.e.\ $x\in\Omega$. By (L$_{q_k}$) and $q_k\leq Q$, $|\vp_k(x,\nabla w_j)|\leq\psi+LR_j^{q_k}\leq\psi+LR_j^Q$, which is integrable and does not depend on $k$. Dominated convergence gives $\Phi^\bc_k(w_j)\to\Phi^\bc(w_j)$ as $k\to\infty$.

\emph{Step 3: Diagonal argument.} By Step 2, there is a strictly increasing sequence $(k_j)$ with $|\Phi^\bc_k(w_j)-\Phi^\bc(w_j)|\leq1/j$ for all $k\geq k_j$. We set $u_k:=w_j$ for $k_j\leq k<k_{j+1}$ and $u_k:=w_1$ for $k<k_1$. Then $u_k\to u$ in $L^r$ and
\begin{equation*}
\limsup_{k\to\infty}\Phi^\bc_k(u_k)\leq\lim_{j\to\infty}\Big(\Phi^\bc(w_j)+\frac1j\Big)=\Phi^\bc(u)\,.
\end{equation*}
This is (M2). Together with (a), which is (M1), $\Phi^\bc_k$ converges to $\Phi^\bc$ in the sense of Mosco in $L^r(\Omega;\R^N)$. Applying (a) to the sequence $(u_k)$ just constructed, we also have $\liminf_k\Phi^\bc_k(u_k)\geq\Phi^\bc(u)$, and hence $\Phi^\bc_k(u_k)\to\Phi^\bc(u)$.
\end{proof}

\section{Gradient flows}\label{sec:evolution}

We apply Theorem~\ref{thm:mosco} to the $L^2$-gradient flows of the energies $\Phi^\bc_k$. After recalling strong solutions and Attouch's theorem, we show that variational solutions are continuous, unique and equal to the strong solutions. We then derive their convergence, first via Attouch's theorem (Theorem~\ref{thm:flows}) and then by a direct argument which does not use it (Theorem~\ref{thm:stability}). Finally, we note that Attouch's theorem also gives convergence of the energies and time derivatives (Corollary~\ref{cor:attouch}).

\subsection{Strong solutions and Attouch's theorem}
Let $H$ be a separable real Hilbert space with inner product $(\cdot,\cdot)$ and norm $\|\cdot\|$, and let $\Psi\colon H\to(-\infty,\infty]$ be convex, lower semicontinuous and proper, with effective domain $D(\Psi)$. Its subdifferential is the maximal monotone operator $\partial\Psi$ given by $v\in\partial\Psi(u)$ if and only if $u\in D(\Psi)$ and $(v,w-u)\leq\Psi(w)-\Psi(u)$ for all $w\in H$. Recall that $\Psi$ is bounded from below by a continuous affine function and that $\overline{D(\partial\Psi)}=\overline{D(\Psi)}$. For $u_0\in H$ and $g\in L^2(0,T;H)$ we consider
\begin{equation}\label{eq:abstract}
\partial_tu+\partial\Psi(u)\ni g\quad\text{a.e.\ in }(0,T),\qquad u(0)=u_0\,.
\end{equation}

\begin{defn}\label{def:strong}
A function $u\in C([0,T];H)$ which is absolutely continuous on $[\delta,T]$ for every $\delta\in(0,T)$ is called a \emph{strong solution} to~\eqref{eq:abstract} if $u(0)=u_0$ and $g(t)-\partial_tu(t)\in\partial\Psi(u(t))$ for a.e.\ $t\in(0,T)$.
\end{defn}

\begin{thm}[Brezis]\label{thm:brezis}
Let $u_0\in\overline{D(\Psi)}$ and $g\in L^2(0,T;H)$. Then there exists a unique strong solution $u$ to~\eqref{eq:abstract}, and $\sqrt t\,\partial_tu\in L^2(0,T;H)$. For every $\delta\in(0,T)$, the function $\Psi\circ u$ is absolutely continuous on $[\delta,T]$, and
\begin{equation}\label{eq:chainrule}
\frac{d}{dt}\Psi(u(t))=\big(g(t)-\partial_tu(t),\partial_tu(t)\big)\qquad\text{for a.e.\ }t\in(0,T)\,.
\end{equation}
If, in addition, $u_0\in D(\Psi)$, then $\partial_tu\in L^2(0,T;H)$, and $\Psi\circ u$ is absolutely continuous on $[0,T]$.
\end{thm}

\begin{proof}
\emph{Existence.} For existence and for $\sqrt t\,\partial_tu\in L^2(0,T;H)$, see~\cite[Th\'eor\`emes~3.4 and~3.6]{Bre73}; in particular, $u\in W^{1,2}(\delta,T;H)$ for every $\delta\in(0,T)$, so that $u$ is absolutely continuous on $[\delta,T]$, as required in Definition~\ref{def:strong}.

\emph{Uniqueness.} Let $u_1$ and $u_2$ be strong solutions with the same data. Since $g-\partial_tu_i\in\partial\Psi(u_i)$ a.e.\ and $\partial\Psi$ is monotone,
\begin{equation*}
\frac12\frac d{dt}\|u_1-u_2\|^2=-\big((g-\partial_tu_1)-(g-\partial_tu_2),u_1-u_2\big)\leq0\qquad\text{a.e.\ in }(0,T)\,.
\end{equation*}
As $\|u_1-u_2\|^2$ is absolutely continuous on $[\delta,T]$ for every $\delta\in(0,T)$, it is nonincreasing on $(0,T]$. Since it is continuous on $[0,T]$ and vanishes at $t=0$, $u_1=u_2$.

\emph{Chain rule.} Let $\delta\in(0,T)$. Since $u\in W^{1,2}(\delta,T;H)$ and $g-\partial_tu\in L^2(\delta,T;H)$ is a selection of $\partial\Psi(u)$, the chain rule~\cite[Lemme~3.3]{Bre73} gives the absolute continuity of $\Psi\circ u$ on $[\delta,T]$ and~\eqref{eq:chainrule}. If $u_0\in D(\Psi)$, then $\partial_tu\in L^2(0,T;H)$ by~\cite[Th\'eor\`eme~3.6]{Bre73}, and the same argument applies on $[0,T]$.
\end{proof}

\begin{thm}[Attouch]\label{thm:attouch}
Let $\Psi_k,\Psi\colon H\to(-\infty,\infty]$ be convex, lower semicontinuous and proper, and suppose that $\Psi_k$ converges to $\Psi$ in the sense of Mosco in $H$. Let $u_{0,k}\in\overline{D(\Psi_k)}$ and $u_0\in\overline{D(\Psi)}$ with $u_{0,k}\to u_0$ in $H$, and let $g_k\to g$ in $L^2(0,T;H)$. Let $u_k$ and $u$ be the strong solutions to~\eqref{eq:abstract} with data $(\Psi_k,u_{0,k},g_k)$ and $(\Psi,u_0,g)$, respectively. Then $u_k\to u$ in $C([0,T];H)$.
\end{thm}

\begin{proof}
See~\cite[Th\'eor\`eme~2.1]{Att78}; see also~\cite[Theorems~3.66 and~3.74]{Att84}.
\end{proof}

\subsection{Variational solutions}
As in~\cite{LT78,BDM14,BDSS19,Sch19}, we use a notion of solution which does not involve the subdifferential. Let
\begin{equation*}
\mathcal K_\Psi:=\big\{z\in W^{1,1}(0,T;H):\ \Psi\circ z\in L^1(0,T)\big\}
\end{equation*}
be the class of comparison maps. For $z\in W^{1,1}(0,T;H)\subset C([0,T];H)$, the function $\Psi\circ z$ is lower semicontinuous and bounded from below, so that the condition $\Psi\circ z\in L^1(0,T)$ makes sense.

\begin{defn}\label{def:varsol}
Let $u_0\in H$ and $g\in L^2(0,T;H)$. A function $u\in L^\infty(0,T;H)$ with $\Psi\circ u\in L^1(0,T)$ is called a \emph{variational solution} to~\eqref{eq:abstract} if for every $z\in\mathcal K_\Psi$
\begin{equation}\label{eq:VI}
\frac12\|u(\tau)-z(\tau)\|^2+\int_0^\tau\Psi(u)\,dt\leq\frac12\|u_0-z(0)\|^2+\int_0^\tau\Psi(z)\,dt+\int_0^\tau\big(g-\partial_tz,u-z\big)\,dt
\end{equation}
holds for a.e.\ $\tau\in(0,T)$.
\end{defn}

Let $\Psi=\Phi^\bc$ be the energy of $\vp\in\cI_{p,q}$, with $\ell=0$ if $\bc=\Neu$, and let $H=L^2(\Omega;\R^N)$. The function $t\mapsto V^\bc(z(t))$ is lower semicontinuous for $z\in W^{1,1}(0,T;H)$, since $V^\bc$ is the energy of the integrand $\xi\mapsto|\xi|$ on $\RNn$ and Corollary~\ref{cor:lsc} applies. By~\eqref{eq:coercive-V}, every $z\in\mathcal K_\Psi$ satisfies $\int_0^TV^\bc(z(t))\,dt<\infty$. For $p=1$, the upper bound in~\eqref{eq:coercive} gives the converse, so that $\mathcal K_\Psi$ consists exactly of the $z\in W^{1,1}(0,T;H)$ with $\int_0^TV^\bc(z(t))\,dt<\infty$. For $p>1$, every $z\in\mathcal K_\Psi$ belongs to $L^p(0,T;W^{1,p}_\bc)$: by~\eqref{eq:coercive-p}, $\int_0^T\|\nabla z(t)\|^p_{L^p}\,dt<\infty$, and by~\eqref{eq:poincare}, $\|z(t)\|_{L^p}$ is bounded by $\|\nabla z(t)\|_{L^p}$ and $\sup_t\|z(t)\|_{L^1}$ up to a constant; the measurability follows from the continuity of $z\colon[0,T]\to H$ and Pettis' theorem, since $W^{1,p}_\bc$ is separable and reflexive.

For linear growth, $g=0$ and $\bc=\Neu$, the notion has the form of~\cite[Definition~1.1]{Sch19} without the lower-order term; there, $\nu|\xi|\leq\vp(x,\xi)\leq L(1+|\xi|)$ is assumed. In this case, $\mathcal K_\Psi$ is the class of comparison maps of~\cite{Sch19}; for linear growth, $\bc=\Dir$ and zero boundary values, it is that of~\cite{BDSS19}. For $p>1$, cf.~\cite{BDM13}.

For $v\in L^\infty(0,T;H)$, $w\in H$ and $h>0$, we use the time mollification
\begin{equation*}
\mol{v}{h}^w(t):=e^{-t/h}w+\frac1h\int_0^te^{(s-t)/h}v(s)\,ds,\qquad t\in[0,T]\,,
\end{equation*}
cf.\ \cite[Section~2.4]{Sch19} and the references therein.

\begin{lem}\label{lem:timemollifier}
Let $v\in L^\infty(0,T;H)$, $w\in H$ and $h>0$.
\begin{enumerate}[label=(\alph*)]
\item $\mol{v}{h}^w\in W^{1,\infty}(0,T;H)$, $\mol{v}{h}^w(0)=w$, $\partial_t\mol{v}{h}^w=\frac1h(v-\mol{v}{h}^w)$ a.e., and $\sup_t\|\mol{v}{h}^w(t)\|\leq\max\{\|w\|,\|v\|_{L^\infty(0,T;H)}\}$.
\item If $h_j\downarrow0$ and $(w_j)$ is bounded in $H$, then $\mol{v}{h_j}^{w_j}\to v$ in $L^2(0,T;H)$. If, in addition, $v\in C([0,T];H)$ and $w_j\to v(0)$ in $H$, then $\mol{v}{h_j}^{w_j}\to v$ in $C([0,T];H)$.
\item Let $\Psi$ be convex, lower semicontinuous and proper, $\Psi\circ v\in L^1(0,T)$ and $w\in D(\Psi)$. Then, for every $t\in[0,T]$,
\begin{equation*}
\Psi\big(\mol{v}{h}^w(t)\big)\leq e^{-t/h}\Psi(w)+\frac1h\int_0^te^{(s-t)/h}\Psi(v(s))\,ds\,.
\end{equation*}
Consequently, $\mol{v}{h}^w\in\mathcal K_\Psi$ and, for every $\tau\in[0,T]$,
\begin{equation*}
\int_0^\tau\Psi\big(\mol{v}{h}^w\big)\,dt\leq h\,\Psi(w)^++\int_0^\tau\big(1-e^{(s-\tau)/h}\big)\Psi(v(s))\,ds\,.
\end{equation*}
\end{enumerate}
\end{lem}

\begin{proof}
Throughout, we use that $\mol{v}{h}^w(t)$ is an average of $w$ and of the values of $v$ on $(0,t)$. For $t\in[0,T]$ let
\begin{equation*}
\mu_t:=e^{-t/h}\delta_0+\frac1he^{(s-t)/h}\,ds\llcorner(0,t]\,.
\end{equation*}
Since $\frac1h\int_0^te^{(s-t)/h}\,ds=1-e^{-t/h}$, $\mu_t$ is a probability measure on $[0,t]$. With $V(0):=w$ and $V(s):=v(s)$ for $s\in(0,t]$, we have $\mol{v}{h}^w(t)=\int_{[0,t]}V\,d\mu_t$ as a Bochner integral.

(a) By the representation as an average, $\|\mol{v}{h}^w(t)\|\leq\max\{\|w\|,\|v\|_{L^\infty(0,T;H)}\}$ for every $t\in[0,T]$, and $\mol{v}{h}^w(0)=w$. Writing $\mol{v}{h}^w(t)=e^{-t/h}\big(w+\frac1h\int_0^te^{s/h}v(s)\,ds\big)$, we see that $\mol{v}{h}^w$ is Lipschitz continuous, and the product rule gives $\partial_t\mol{v}{h}^w=-\frac1h\mol{v}{h}^w+\frac1hv$ a.e. In particular, $\partial_t\mol{v}{h}^w\in L^\infty(0,T;H)$.

(b) For a fixed initial value $w_j=w$ see also~\cite[Lemma~2.7]{Sch19}. We first treat a fixed initial value $w$ and write the mollification as an average of translations. This gives the convergence in $L^2$ for $w=0$ and the uniform convergence for $w=v(0)$. Varying initial values are then compared with these two cases. We extend $v$ by $v(s):=w$ for $s<0$. Since $\frac1h\int_{-\infty}^0e^{(s-t)/h}\,ds=e^{-t/h}$, the substitution $s=t-h\sigma$ gives
\begin{equation}\label{eq:translations}
\mol{v}{h}^w(t)=\frac1h\int_{-\infty}^te^{(s-t)/h}v(s)\,ds=\int_0^\infty e^{-\sigma}v(t-h\sigma)\,d\sigma\qquad\text{for }t\in[0,T]\,.
\end{equation}

\emph{Convergence in $L^2$ for $w=0$.} For $w=0$, the extension of $v$ to $(-\infty,0)$ is by zero. We extend $v$ by zero also to $(T,\infty)$. This does not change~\eqref{eq:translations}, which involves only values of $v$ on $(-\infty,T]$, and $v\in L^2(\R;H)$. Since $\int_0^\infty e^{-\sigma}\,d\sigma=1$, Minkowski's inequality gives
\begin{equation*}
\|\mol{v}{h}^0-v\|_{L^2(0,T;H)}\leq\int_0^\infty e^{-\sigma}\|v(\cdot-h\sigma)-v\|_{L^2(\R;H)}\,d\sigma\,.
\end{equation*}
As $h\downarrow0$, the norms on the right tend to zero for every $\sigma$ by the continuity of translations in $L^2(\R;H)$, and they are bounded by $2\|v\|_{L^2(\R;H)}$. By dominated convergence, $\mol{v}{h}^0\to v$ in $L^2(0,T;H)$.

\emph{Convergence in $C([0,T];H)$ for $w=v(0)$.} Let $v\in C([0,T];H)$. The extension by $v(0)$ is bounded and uniformly continuous on $(-\infty,T]$, with a modulus of continuity $\omega$. By~\eqref{eq:translations}, $\|\mol{v}{h}^{v(0)}(t)-v(t)\|\leq\int_0^\infty e^{-\sigma}\omega(h\sigma)\,d\sigma$ for all $t\in[0,T]$. Since $\omega$ is bounded and $\omega(h\sigma)\to0$ as $h\downarrow0$, the right-hand side tends to zero by dominated convergence.

\emph{Varying initial values.} For $w\in H$, the integrals over $v$ cancel, and
\begin{equation*}
\big\|\mol{v}{h_j}^{w_j}(t)-\mol{v}{h_j}^{w}(t)\big\|=e^{-t/h_j}\|w_j-w\|\qquad\text{for }t\in[0,T]\,.
\end{equation*}
If $(w_j)$ is bounded, we take $w:=0$. The right-hand side tends to zero in $L^2(0,T)$, since $\int_0^Te^{-2t/h_j}\,dt\leq h_j/2$. Since $\mol{v}{h_j}^{0}\to v$ in $L^2(0,T;H)$, the first assertion follows. If $v\in C([0,T];H)$ and $w_j\to v(0)$, we take $w:=v(0)$. Then the right-hand side is bounded by $\|w_j-v(0)\|$, which tends to zero, uniformly in $t$, and $\mol{v}{h_j}^{v(0)}\to v$ in $C([0,T];H)$.

(c) \emph{The pointwise inequality.} This is Jensen's inequality for $\Psi$ and the probability measure $\mu_t$, which we prove by means of affine minorants. Since $\Psi$ is bounded from below by a continuous affine function and $V$ is bounded, $\Psi(V)^-$ is bounded, and hence $\mu_t$-integrable. For every continuous affine function $a\leq\Psi$ we have
\begin{equation*}
a\big(\mol{v}{h}^w(t)\big)=\int_{[0,t]}a(V)\,d\mu_t\leq\int_{[0,t]}\Psi(V)\,d\mu_t=e^{-t/h}\Psi(w)+\frac1h\int_0^te^{(s-t)/h}\Psi(v(s))\,ds\,,
\end{equation*}
because continuous affine functions commute with averages. Since $\Psi$ is convex, lower semicontinuous and proper, it is the pointwise supremum of its continuous affine minorants. Taking the supremum over $a$ gives the first inequality.

\emph{Integration in time.} We integrate the first inequality over $(0,\tau)$. The integral of the first term is at most $h\Psi(w)^+$, since $0\leq\int_0^\tau e^{-t/h}\,dt\leq h$. For the second term, Fubini's theorem gives
\begin{equation*}
\int_0^\tau\frac1h\int_0^te^{(s-t)/h}\Psi(v(s))\,ds\,dt=\int_0^\tau\Psi(v(s))\int_s^\tau\frac1he^{(s-t)/h}\,dt\,ds=\int_0^\tau\big(1-e^{(s-\tau)/h}\big)\Psi(v(s))\,ds\,.
\end{equation*}
This proves the second inequality. Its right-hand side is finite. By (a) and the affine lower bound for $\Psi$, the function $\Psi\circ\mol{v}{h}^w$ is bounded from below. Hence $\Psi\circ\mol{v}{h}^w\in L^1(0,T)$. Together with (a), this gives $\mol{v}{h}^w\in\mathcal K_\Psi$.
\end{proof}

The following proposition identifies variational and strong solutions. Parts (b) and (c) adapt~\cite[Lemmas~A.3 and~A.5]{Sch19} and do not use Theorem~\ref{thm:brezis}; the area-strict convergence of time mollifications~\cite[Lemma~A.2]{Sch19} is replaced by the Jensen-type inequality of Lemma~\ref{lem:timemollifier}\,(c).

\begin{prop}\label{prop:identification}
Let $u_0\in\overline{D(\Psi)}$ and $g\in L^2(0,T;H)$.
\begin{enumerate}[label=(\alph*)]
\item The strong solution $u$ to~\eqref{eq:abstract} satisfies $\Psi\circ u\in L^1(0,T)$ and~\eqref{eq:VI} for every $z\in\mathcal K_\Psi$ and every $\tau\in[0,T]$. In particular, $u$ is a variational solution.
\item Every variational solution to~\eqref{eq:abstract} has a representative in $C([0,T];H)$ with value $u_0$ at $t=0$, and this representative satisfies~\eqref{eq:VI} for every $z\in\mathcal K_\Psi$ and every $\tau\in[0,T]$.
\item There is at most one variational solution to~\eqref{eq:abstract}.
\end{enumerate}
In particular, the strong solution is the unique variational solution.
\end{prop}

\begin{proof}
Since $u_0\in\overline{D(\Psi)}$, there are $w_j\in D(\Psi)$ with $w_j\to u_0$ in $H$. Choosing $h_j\downarrow0$ sufficiently fast, for instance with $h_j\leq1/(j(1+\Psi(w_j)^+))$, we may fix $h_j\downarrow0$ and $w_j\in D(\Psi)$ with
\begin{equation}\label{eq:data}
w_j\to u_0\qquad\text{and}\qquad h_j\Psi(w_j)^+\to0\,.
\end{equation}
Continuity and uniqueness are proved by inserting time mollifications with initial value $w_j$ and parameter $h_j$ as comparison maps in~\eqref{eq:VI}. These maps belong to $\mathcal K_\Psi$ even if $u_0\notin D(\Psi)$, and the term with their time derivative has a favorable sign.

\emph{Step 1: Strong solutions are variational solutions.} Let $u$ be the strong solution and $\delta\in(0,T)$. By Theorem~\ref{thm:brezis}, $u\in W^{1,2}(\delta,T;H)$, and $g-\partial_tu\in\partial\Psi(u)$ a.e. Let $z\in\mathcal K_\Psi$. For a.e.\ $t\in(\delta,T)$ we have $\Psi(z(t))<\infty$, and the definition of the subdifferential, $(g-\partial_tu,z-u)\leq\Psi(z)-\Psi(u)$, gives
\begin{equation}\label{eq:differential-VI}
\begin{split}
\frac12\frac{d}{dt}\|u-z\|^2&=(\partial_tu-\partial_tz,u-z)=(\partial_tu-g,u-z)+(g-\partial_tz,u-z)\\
&\leq\Psi(z)-\Psi(u)+(g-\partial_tz,u-z)\,.
\end{split}
\end{equation}

We first show $\Psi\circ u\in L^1(0,T)$. We choose $z\equiv w$ with a fixed $w\in D(\Psi)$ and integrate~\eqref{eq:differential-VI} over $(\delta,T)$. This gives
\begin{equation*}
\int_\delta^T\Psi(u)\,dt\leq T|\Psi(w)|+\frac12\|u(\delta)-w\|^2+\int_0^T\|g\|\,\|u-w\|\,dt\,,
\end{equation*}
which is bounded independently of $\delta$, since $u\in C([0,T];H)$. Moreover, $\Psi\circ u$ is bounded from below on $[0,T]$, since $\Psi$ has a continuous affine minorant and $u$ is bounded. By monotone convergence as $\delta\downarrow0$, $\Psi\circ u\in L^1(0,T)$.

For general $z\in\mathcal K_\Psi$ and $\tau\in(0,T]$, we integrate~\eqref{eq:differential-VI} over $(\delta,\tau)$ with $\delta<\tau$:
\begin{equation*}
\frac12\|u(\tau)-z(\tau)\|^2+\int_\delta^\tau\Psi(u)\,dt\leq\frac12\|u(\delta)-z(\delta)\|^2+\int_\delta^\tau\Psi(z)\,dt+\int_\delta^\tau(g-\partial_tz,u-z)\,dt\,.
\end{equation*}
As $\delta\downarrow0$, $u(\delta)\to u_0$ and $z(\delta)\to z(0)$ in $H$, and the functions $\Psi\circ u$, $\Psi\circ z$ and $(g-\partial_tz,u-z)$ are integrable over $(0,T)$. This yields~\eqref{eq:VI} for every $\tau\in(0,T]$, and for $\tau=0$ it is an equality. This proves (a).

\emph{Step 2: Continuity.} Let $u$ be a variational solution, and let $z_j:=\mol{u}{h_j}^{w_j}$. By Lemma~\ref{lem:timemollifier}, $z_j\in\mathcal K_\Psi\cap C([0,T];H)$ and $z_j(0)=w_j$. We estimate the right-hand side of~\eqref{eq:VI} for $z=z_j$. Since $\partial_tz_j=(u-z_j)/h_j$, we have $(\partial_tz_j,u-z_j)=\frac1{h_j}\|u-z_j\|^2\geq0$, and therefore
\begin{equation*}
\int_0^\tau(g-\partial_tz_j,u-z_j)\,dt\leq\int_0^\tau(g,u-z_j)\,dt\leq\|g\|_{L^2(0,T;H)}\|u-z_j\|_{L^2(0,T;H)}\,.
\end{equation*}
Since $\Psi$ is bounded from below by a continuous affine function and $u\in L^\infty(0,T;H)$, the number $c:=\operatorname{ess\,sup}_t\Psi(u(t))^-$ is finite. By the second inequality of Lemma~\ref{lem:timemollifier}\,(c) with $v=u$, $w=w_j$ and $h=h_j$, in which the integral $\int_0^\tau\Psi(u)\,ds$ cancels,
\begin{equation*}
\int_0^\tau\big(\Psi(z_j)-\Psi(u)\big)\,dt\leq h_j\Psi(w_j)^+-\int_0^\tau e^{(s-\tau)/h_j}\Psi(u(s))\,ds\leq h_j\big(\Psi(w_j)^++c\big)\,,
\end{equation*}
because $\int_0^\tau e^{(s-\tau)/h_j}\,ds\leq h_j$. Inserting these bounds in~\eqref{eq:VI} with $z=z_j$, we obtain, for all $j$ and a.e.\ $\tau\in(0,T)$,
\begin{equation*}
\frac12\|u(\tau)-z_j(\tau)\|^2\leq\frac12\|u_0-w_j\|^2+h_j\big(\Psi(w_j)^++c\big)+\|g\|_{L^2(0,T;H)}\|u-z_j\|_{L^2(0,T;H)}\,.
\end{equation*}
The right-hand side does not depend on $\tau$. It tends to zero by~\eqref{eq:data} and since $z_j\to u$ in $L^2(0,T;H)$ by Lemma~\ref{lem:timemollifier}\,(b). Hence $z_j\to u$ in $L^\infty(0,T;H)$. Since $z_j\in C([0,T];H)$, the sequence $(z_j)$ is a Cauchy sequence in $C([0,T];H)$; its limit is a representative of $u$ in $C([0,T];H)$, whose value at $t=0$ is $\lim_jw_j=u_0$.

For this representative and a fixed $z\in\mathcal K_\Psi$, both sides of~\eqref{eq:VI} are continuous in $\tau$, since $u,z\in C([0,T];H)$ and the integrands are integrable. Since~\eqref{eq:VI} holds for a.e.\ $\tau$, it holds for every $\tau\in[0,T]$. This proves (b).

\emph{Step 3: Uniqueness.} Let $u_1,u_2$ be variational solutions and $v:=\frac12(u_1+u_2)$. We insert the time mollifications of the mean $v$ in both variational inequalities and add. For this, we first check the hypotheses of Lemma~\ref{lem:timemollifier}\,(c) for $v$. We have $v\in L^\infty(0,T;H)$, and $\Psi\circ v\leq\frac12(\Psi\circ u_1+\Psi\circ u_2)$ by convexity. As $\Psi\circ v$ is also bounded from below, $\Psi\circ v\in L^1(0,T)$. By Lemma~\ref{lem:timemollifier}, $z_j:=\mol{v}{h_j}^{w_j}\in\mathcal K_\Psi$ with $z_j(0)=w_j$ and $\partial_tz_j=(v-z_j)/h_j$. Let $\tau\in(0,T)$ be such that~\eqref{eq:VI} holds for $u_1$ and $u_2$ with every $z_j$; this is true for a.e.\ $\tau$. Since $(u_1-z_j)+(u_2-z_j)=2(v-z_j)$, the sum of the last terms in the two inequalities is
\begin{equation*}
2\int_0^\tau(g-\partial_tz_j,v-z_j)\,dt=2\int_0^\tau(g,v-z_j)\,dt-\frac2{h_j}\int_0^\tau\|v-z_j\|^2\,dt\,.
\end{equation*}
Adding the two inequalities, we obtain
\begin{align*}
\sum_{i=1}^2\frac12\|u_i(\tau)-z_j(\tau)\|^2&\leq\|u_0-w_j\|^2+\int_0^\tau\big(2\Psi(z_j)-\Psi(u_1)-\Psi(u_2)\big)\,dt\\
&\quad+2\int_0^\tau(g,v-z_j)\,dt-\frac2{h_j}\int_0^\tau\|v-z_j\|^2\,dt\,.
\end{align*}
We let $j\to\infty$. The last term is nonpositive. The first term on the right tends to zero by~\eqref{eq:data}, and the third one tends to zero, since $z_j\to v$ in $L^2(0,T;H)$ by Lemma~\ref{lem:timemollifier}\,(b). For the second term, we use Lemma~\ref{lem:timemollifier}\,(c). Since $0\leq1-e^{(s-\tau)/h_j}\leq1$ and $1-e^{(s-\tau)/h_j}\to1$ for $s<\tau$, dominated convergence gives
\begin{align*}
\limsup_{j\to\infty}\int_0^\tau2\Psi(z_j)\,dt&\leq\lim_{j\to\infty}\Big(2h_j\Psi(w_j)^++2\int_0^\tau\big(1-e^{(s-\tau)/h_j}\big)\Psi(v(s))\,ds\Big)\\
&=2\int_0^\tau\Psi(v)\,dt\leq\int_0^\tau\big(\Psi(u_1)+\Psi(u_2)\big)\,dt\,.
\end{align*}
Hence the limit superior of the right-hand side is at most zero. Consequently, $\|u_i(\tau)-z_j(\tau)\|\to0$ for $i=1,2$, and therefore $u_1(\tau)=u_2(\tau)$. Since this holds for a.e.\ $\tau$, we obtain $u_1=u_2$. This proves (c), and the last assertion of the proposition follows from (a) and (c).
\end{proof}

In the following, variational solutions are always identified with their continuous representatives.

\subsection{Consequences of Mosco convergence}

For $\lambda>0$ and $y\in H$ we denote by
\begin{equation*}
J_\lambda y:=\operatorname*{argmin}_{w\in H}\Big\{\Psi(w)+\frac1{2\lambda}\|w-y\|^2\Big\},\qquad\Psi^\lambda(y):=\min_{w\in H}\Big\{\Psi(w)+\frac1{2\lambda}\|w-y\|^2\Big\}
\end{equation*}
the resolvent of $\partial\Psi$ and the Moreau--Yosida approximation of $\Psi$, respectively. Recall that $\Psi^\lambda$ is convex and Fr\'echet differentiable with $\nabla\Psi^\lambda=\frac1\lambda(I-J_\lambda)$, that $J_\lambda$ is nonexpansive, and that $\Psi^\lambda\uparrow\Psi$ pointwise as $\lambda\downarrow0$, see~\cite{Bre73,Att84}. We write $J^k_\lambda$ and $\Psi^\lambda_k$ for the corresponding objects associated with $\Psi_k$.

\begin{lem}\label{lem:moscoconsequences}
Let $\Psi_k,\Psi\colon H\to(-\infty,\infty]$ be convex, lower semicontinuous and proper, suppose that $\Psi_k$ converges to $\Psi$ in the sense of Mosco in $H$, and that there is $c_0\geq0$ with $\Psi_k\geq-c_0$ on $H$ for all $k$.
\begin{enumerate}[label=(\alph*)]
\item For all $\lambda>0$ and $y\in H$, we have $J^k_\lambda y\to J_\lambda y$ in $H$ and $\Psi^\lambda_k(y)\to\Psi^\lambda(y)$.
\item Let $\tau\in(0,T]$ and $v_k\weakto v$ weakly in $L^2(0,\tau;H)$. Then
\begin{equation*}
\int_0^\tau\Psi(v)\,dt\leq\liminf_{k\to\infty}\int_0^\tau\Psi_k(v_k)\,dt\,.
\end{equation*}
\end{enumerate}
\end{lem}

Part (a) is contained in~\cite[Theorem~3.26]{Att84}, and part (b) is a variant of~\cite[Corollaire~1.17]{Att78}, cf.\ also~\cite{GT16}; for the convenience of the reader we include short proofs.

\begin{proof}
(a) Let $y_k:=J^k_\lambda y$ and $\hat w:=J_\lambda y$. We compare the minimizer $y_k$ with a recovery sequence for $\hat w$.

\emph{Upper bound.} By (M2) there are $w_k\to\hat w$ with $\limsup_k\Psi_k(w_k)\leq\Psi(\hat w)$. By minimality of $y_k$,
\begin{equation*}
\Psi_k(y_k)+\frac1{2\lambda}\|y_k-y\|^2\leq\Psi_k(w_k)+\frac1{2\lambda}\|w_k-y\|^2\,,
\end{equation*}
and the limit superior of the right-hand side is at most $\Psi(\hat w)+\frac1{2\lambda}\|\hat w-y\|^2=\Psi^\lambda(y)$. In particular, the left-hand side is bounded from above. Since $\Psi_k\geq-c_0$, the sequence $(y_k)$ is bounded.

\emph{Identification of the weak limit.} We note that (M1) also holds along subsequences: if $y_{k_l}\weakto\hat y$, we apply (M1) to the sequence which equals $y_{k_l}$ for $k=k_l$ and $\hat y$ for all other $k$. Let now $\hat y$ be the weak limit of a subsequence of $(y_k)$, which we do not relabel. By (M1) and the weak lower semicontinuity of the norm,
\begin{equation*}
\Psi(\hat y)+\frac1{2\lambda}\|\hat y-y\|^2\leq\liminf_{k\to\infty}\Big(\Psi_k(y_k)+\frac1{2\lambda}\|y_k-y\|^2\Big)\leq\Psi^\lambda(y)\,.
\end{equation*}
Hence $\hat y$ is a minimizer in the definition of $\Psi^\lambda(y)$, and $\hat y=\hat w$ since the minimizer is unique.

\emph{Strong convergence.} Let $\alpha_k:=\Psi_k(y_k)$ and $\beta_k:=\frac1{2\lambda}\|y_k-y\|^2$, and let $\alpha:=\Psi(\hat w)$ and $\beta:=\frac1{2\lambda}\|\hat w-y\|^2$. We have shown that $\liminf_k\alpha_k\geq\alpha$, $\liminf_k\beta_k\geq\beta$ and $\limsup_k(\alpha_k+\beta_k)\leq\alpha+\beta$, where $\alpha$ and $\beta$ are finite. Therefore
\begin{equation*}
\limsup_{k\to\infty}\beta_k\leq\limsup_{k\to\infty}(\alpha_k+\beta_k)-\liminf_{k\to\infty}\alpha_k\leq\beta\,,
\end{equation*}
so that $\beta_k\to\beta$, and $\alpha_k\to\alpha$ in the same way. Thus $\|y_k-y\|\to\|\hat w-y\|$. Together with $y_k-y\weakto\hat w-y$, this gives $y_k\to\hat w$ strongly in $H$, and $\Psi^\lambda_k(y)=\alpha_k+\beta_k\to\alpha+\beta=\Psi^\lambda(y)$. Since every subsequence of the original sequence has a further subsequence with these properties, and the limits do not depend on the subsequence, the whole sequences converge.

(b) We bound $\Psi_k$ from below by its Moreau--Yosida approximation, which we linearize at $v(t)$. The coefficients of the linearization converge strongly by (a), so that the weak convergence of $(v_k)$ suffices to pass to the limit.

Fix $\lambda>0$. Since $\Psi^\lambda_k\leq\Psi_k$, and since $\Psi^\lambda_k$ is convex and differentiable, for a.e.\ $t\in(0,\tau)$
\begin{equation}\label{eq:linearization}
\Psi_k(v_k(t))\geq\Psi^\lambda_k(v_k(t))\geq\Psi^\lambda_k(v(t))+\big(\nabla\Psi^\lambda_k(v(t)),v_k(t)-v(t)\big)\,.
\end{equation}

\emph{Convergence of the coefficients.} By (a) and $\nabla\Psi^\lambda_k=\frac1\lambda(I-J^k_\lambda)$, we have $\Psi^\lambda_k(v(t))\to\Psi^\lambda(v(t))$ and $\nabla\Psi^\lambda_k(v(t))\to\nabla\Psi^\lambda(v(t))$ in $H$ for a.e.\ $t$. We look for majorants. Fix an element $w^*$ of $D(\Psi)$, and let $w_k\to w^*$ be as in (M2). For all $y\in H$, the definition of $\Psi^\lambda_k$ gives
\begin{equation*}
-c_0\leq\Psi^\lambda_k(y)\leq\Psi_k(w_k)+\frac1{2\lambda}\|y-w_k\|^2\leq C\big(1+\|y\|^2\big)
\end{equation*}
for all sufficiently large $k$, with a constant $C$ which does not depend on $k$ and $y$, because $(\|w_k\|)_k$ is bounded and $\limsup_k\Psi_k(w_k)\leq\Psi(w^*)<\infty$. Furthermore, since $J^k_\lambda$ is nonexpansive, $\|J^k_\lambda y\|\leq\|y\|+\|J^k_\lambda0\|$, and hence
\begin{equation*}
\|\nabla\Psi^\lambda_k(y)\|=\frac1\lambda\|y-J^k_\lambda y\|\leq\frac1\lambda\big(2\|y\|+\|J^k_\lambda0\|\big)\,,
\end{equation*}
where $(J^k_\lambda0)_k$ is bounded by (a). Since $v\in L^2(0,\tau;H)$, we may apply dominated convergence. The integrals $\int_0^\tau\Psi^\lambda_k(v)\,dt$ converge to $\int_0^\tau\Psi^\lambda(v)\,dt$, and $\nabla\Psi^\lambda_k(v)\to\nabla\Psi^\lambda(v)$ strongly in $L^2(0,\tau;H)$.

\emph{The limit $k\to\infty$.} We integrate~\eqref{eq:linearization} over $(0,\tau)$. Since $v_k-v\weakto0$ weakly in $L^2(0,\tau;H)$, the integral of the last term, which is the inner product in $L^2(0,\tau;H)$ of a strongly and a weakly convergent sequence, tends to zero. Hence
\begin{equation*}
\liminf_{k\to\infty}\int_0^\tau\Psi_k(v_k)\,dt\geq\int_0^\tau\Psi^\lambda(v)\,dt\qquad\text{for every }\lambda>0\,.
\end{equation*}

\emph{The limit $\lambda\downarrow0$.} By (M2) and $\Psi_k\geq-c_0$, also $\Psi\geq-c_0$, and hence $\Psi^\lambda\geq-c_0$ for all $\lambda>0$. Since $\Psi^\lambda\uparrow\Psi$ pointwise as $\lambda\downarrow0$, monotone convergence gives $\int_0^\tau\Psi^\lambda(v)\,dt\to\int_0^\tau\Psi(v)\,dt$, which proves (b).
\end{proof}

\begin{rem}
Assume \textup{(H0)}--\textup{(H2)} and that $\vp$ satisfies \textup{(D)}. By Corollary~\ref{cor:lsc}, Theorem~\ref{thm:mosco}\,(b) with $r=2$, the bounds~\eqref{eq:coercive} and~\eqref{eq:coercive-p}, and Lemma~\ref{lem:moscoconsequences}\,(a), the minimizers of $v\mapsto\Phi^\bc_k(v)+\frac1{2\lambda}\|v-f\|^2_{L^2}$, such as the Rudin--Osher--Fatemi problems~\eqref{eq:ROF}, converge in $L^2(\Omega;\R^N)$ to those for $\Phi^\bc$.
\end{rem}

\subsection{Application to flows with linear and \texorpdfstring{$(p,q)$}{(p,q)}-growth}
From now on, we let $H:=L^2(\Omega;\R^N)$ and $\bc\in\{\Dir,\Neu\}$, and we assume that $\vp_k,\vp$ satisfy (H0), (H1) and (H2). By Corollary~\ref{cor:lsc}, $\Phi^\bc_k$ and $\Phi^\bc$ are convex, lower semicontinuous and proper on $H$ with dense domains, and $\inf_k\inf_H\Phi^\bc_k\geq-\|\psi\|_{L^1}$ by~\eqref{eq:coercive} and~\eqref{eq:coercive-p}. Formally, $\partial_tu+\partial\Phi^\bc(u)\ni g$ is~\eqref{eq:intro} with $u=0$ on $\partial\Omega$ if $\bc=\Dir$ and $D_z\vp(x,\nabla u)\nu_\Omega=0$ if $\bc=\Neu$; for a characterization of $\partial\Phi^\bc$ for integrands with linear growth by means of Anzellotti's pairing~\cite{Anz83} we refer to~\cite{ABCM01a,ABCM01b,ACM04,BS15}. By Theorem~\ref{thm:brezis} and Proposition~\ref{prop:identification}, for all $u_0\in H$ and $g\in L^2(0,T;H)$ there is exactly one variational solution, and it is the strong solution.

\begin{thm}\label{thm:flows}
Assume in addition that $\vp$ satisfies \textup{(D)}. Let $u_{0,k}\to u_0$ in $L^2(\Omega;\R^N)$ and $g_k\to g$ in $L^2(0,T;L^2(\Omega;\R^N))$, and let $u_k$ and $u$ be the variational solutions to~\eqref{eq:abstract} with data $(\Phi^\bc_k,u_{0,k},g_k)$ and $(\Phi^\bc,u_0,g)$, respectively. Then $u_k\to u$ in $C([0,T];L^2(\Omega;\R^N))$.
\end{thm}

\begin{proof}
By Theorem~\ref{thm:mosco}\,(b) with $r=2$, $\Phi^\bc_k$ converges to $\Phi^\bc$ in the sense of Mosco in $H$. By Corollary~\ref{cor:lsc}, applied to $\vp_k$ and to $\vp$, these functionals are convex, lower semicontinuous and proper, and their effective domains are dense in $H$. Hence the initial data are admissible in Theorem~\ref{thm:attouch}. By Proposition~\ref{prop:identification}, $u_k$ and $u$ are the strong solutions, and Theorem~\ref{thm:attouch} gives the claim.
\end{proof}

The direct proof of Theorem~\ref{thm:stability} below uses only the variational inequality~\eqref{eq:VI}, Lemma~\ref{lem:timemollifier}, Proposition~\ref{prop:identification}, Lemma~\ref{lem:moscoconsequences}\,(b) together with Theorem~\ref{thm:mosco}\,(b), and Lemma~\ref{lem:timeapprox}; Theorem~\ref{thm:brezis} enters only through the existence of solutions, via Proposition~\ref{prop:identification}\,(a).

We call
\begin{equation*}
\mathcal Z^\bc:=\Big\{z\in W^{1,1}(0,T;L^2(\Omega;\R^N)):\ z(t)\in\Lip_\bc\text{ for all }t\in[0,T],\ \sup_{t\in[0,T]}\|\nabla z(t)\|_{L^\infty(\Omega)}<\infty\Big\}
\end{equation*}
the class of \emph{regular comparison maps} on $[0,T]$. Let $z\in\mathcal Z^\bc$ and $R:=\max\{1,\sup_t\|\nabla z(t)\|_{L^\infty}\}$. Since $z(t)\in\Lip_\bc$, we have $\Phi^\bc_k(z(t))=\int_\Omega\vp_k(x,\nabla z(t))\,dx$ for all $k$ and $t$, and similarly for $\Phi^\bc$. By (L$_{q_k}$) and $q_k\leq Q$, we have $|\Phi^\bc_k(z(t))|\leq\|\psi\|_{L^1}+L\,\Leb(\Omega)R^Q$ for all $k$ and $t$, and the same bound holds for $\Phi^\bc$. Hence $\mathcal Z^\bc\subset\mathcal K_{\Phi^\bc_k}\cap\mathcal K_{\Phi^\bc}$ for all $k$. Moreover, for fixed $t$, (H1) gives $\vp_k(x,\nabla z(t))\to\vp(x,\nabla z(t))$ for a.e.\ $x$, with the integrable majorant $\psi+LR^Q$, so that $\Phi^\bc_k(z(t))\to\Phi^\bc(z(t))$. These functions of $t$ are bounded uniformly in $k$, and dominated convergence in $t$ gives
\begin{equation}\label{eq:regularcomparison}
\Phi^\bc_k(z(\cdot))\to\Phi^\bc(z(\cdot))\quad\text{in }L^1(0,T)\qquad\text{for every }z\in\mathcal Z^\bc\,.
\end{equation}

If all $\vp_k$ have linear growth, the same argument with the majorant $\psi+L|\nabla z(t)|$ gives~\eqref{eq:regularcomparison} for every $z\in W^{1,1}(0,T;L^2(\Omega;\R^N))$ with $z(t)\in W^{1,1}_\bc$ for a.e.\ $t$ and $\int_0^T\|\nabla z(t)\|_{L^1}\,dt<\infty$; in particular, such $z$ belong to $\mathcal K_{\Phi^\bc_k}\cap\mathcal K_{\Phi^\bc}$. For general comparison maps,~\eqref{eq:regularcomparison} fails, even under (H0)--(H2):

\begin{example}\label{ex:comparison}
Let $n=N=1$, $\Omega=(-1,1)$, $\vp(x,\xi):=2|\xi|$ and $\vp_k(x,\xi):=\big(2+\max\{0,1-k|x|\}\big)|\xi|$ for $k\geq2$. Then (H0) holds with $p_k=q_k=p=q=Q=1$, $\psi=0$, $L=3$, $\nu=1$ and $\ell=0$, (H1) holds for every $x\neq0$, and (H2) holds by Proposition~\ref{prop:H2}\,(b), since $\vp_k\geq\vp$. The constant map $z(t):=\mathbf 1_{(0,1/2)}$ belongs to $\mathcal K_{\Phi^\bc_k}\cap\mathcal K_{\Phi^\bc}$, and its jumps at $0$ and at $\frac12$ give $\Phi^\bc_k(z(t))=3+2=5$ for all $k$ and $t$, whereas $\Phi^\bc(z(t))=4$. The difference arises at the jump point $x=0$, a Lebesgue null set on which (H1) gives no information.
\end{example}

Hence comparison maps have to be approximated by regular ones. The next lemma shows that hypothesis (D) of Definition~\ref{def:density} provides such approximations, although it concerns only maps which do not depend on time.

\begin{lem}\label{lem:timeapprox}
Let $\vp\in\cI_{p,q}$, with $\ell=0$ if $\bc=\Neu$, satisfy \textup{(D)}, and let $z\in W^{1,1}(0,T;L^2(\Omega;\R^N))$ with $\Phi^\bc\circ z\in L^1(0,T)$. Then there exist $z_j\in\mathcal Z^\bc$, $j\in\N$, with the following properties:
\begin{enumerate}[label=(\roman*)]
\item $z_j(t)\to z(t)$ in $L^2(\Omega;\R^N)$ for every $t\in[0,T]$;
\item $\sup_{j\in\N}\sup_{t\in[0,T]}\|z_j(t)\|_{L^2(\Omega)}<\infty$;
\item $\partial_tz_j\to\partial_tz$ in $L^1(0,T;L^2(\Omega;\R^N))$;
\item $\Phi^\bc(z_j(\cdot))\to\Phi^\bc(z(\cdot))$ in $L^1(0,T)$.
\end{enumerate}
\end{lem}

\begin{proof}
We interpolate affinely in time between Lipschitz approximations of finitely many values of $z$. Convexity bounds the energy of the interpolation from above by the interpolation of the energies, and lower semicontinuity gives the bound from below. The nodes have to be chosen such that the interpolation of the energies converges in $L^1(0,T)$.

We write $\|\cdot\|$ for the norm of $H$, $\Psi$ for the restriction of $\Phi^\bc$ to $H$, and $c_0:=\|\psi\|_{L^1(\Omega)}$. By Corollary~\ref{cor:lsc}, $\Psi$ is convex and lower semicontinuous, and $\Psi\geq-c_0$ by~\eqref{eq:coercive} and~\eqref{eq:coercive-p}. Let $z\in W^{1,1}(0,T;H)$ with $f:=\Psi\circ z\in L^1(0,T)$ be given. We extend $f$ by zero to $\R$ and set
\begin{align*}
\omega_f(\Delta)&:=\sup_{|h|\leq\Delta}\int_\R|f(s+h)-f(s)|\,ds\,,\\
\omega_z(\Delta)&:=\sup\big\{\|z(s)-z(s')\|:\ s,s'\in[0,T],\ |s-s'|\leq\Delta\big\}\,.
\end{align*}
Both quantities tend to zero as $\Delta\downarrow0$, by the continuity of translations in $L^1(\R)$ and by the uniform continuity of $z\colon[0,T]\to H$.

\emph{Step 1: Choice of the nodes.} Let $m\geq2$ be an integer and $\Delta:=T/m$. For $\sigma\in(0,\Delta)$ we consider the nodes $s_i:=\sigma+i\Delta$, $i=0,\dots,m-1$, which lie in $(0,T)$. Given values $g_0,\dots,g_{m-1}$ in a vector space, let $I_\sigma[g_0,\dots,g_{m-1}]\colon[0,T]\to\operatorname{span}\{g_0,\dots,g_{m-1}\}$ be the function which equals $g_i$ at $s_i$, is affine on each interval $[s_{i-1},s_i]$, and is constant on $[0,s_0]$ and on $[s_{m-1},T]$. For every $s\in[0,T]$, its value at $s$ is a convex combination of at most two of the $g_i$, and the corresponding nodes satisfy $|s_i-s|\leq\Delta$.

Since $f$ is finite a.e., for a.e.\ $\sigma\in(0,\Delta)$ all values $f(s_i)$ are finite. For such $\sigma$ let $f_\sigma:=I_\sigma[f(s_0),\dots,f(s_{m-1})]$. Then
\begin{equation*}
|f_\sigma(s)-f(s)|\leq\sum_{i:\,|s_i-s|\leq\Delta}|f(s_i)-f(s)|\qquad\text{for a.e.\ }s\in(0,T)\,,
\end{equation*}
because $f_\sigma(s)$ is a convex combination of values $f(s_i)$ with $|s_i-s|\leq\Delta$.
We integrate over $s\in(0,T)$ and average over $\sigma\in(0,\Delta)$. As $\sigma$ runs through $(0,\Delta)$ and $i$ through $\{0,\dots,m-1\}$, the nodes $y=\sigma+i\Delta$ run through $(0,T)$ once, up to finitely many points. Hence
\begin{align*}
\frac1\Delta\int_0^\Delta\|f_\sigma-f\|_{L^1(0,T)}\,d\sigma&\leq\frac1\Delta\int_0^T\int_0^T\mathbf 1_{\{|y-s|\leq\Delta\}}|f(y)-f(s)|\,dy\,ds\\
&\leq\frac1\Delta\int_{-\Delta}^\Delta\int_\R|f(s+h)-f(s)|\,ds\,dh\leq2\omega_f(\Delta)\,.
\end{align*}
Hence $\|f_\sigma-f\|_{L^1(0,T)}\leq2\omega_f(\Delta)$ holds on a set of $\sigma\in(0,\Delta)$ of positive measure, and this set contains some $\sigma$ for which all $f(s_i)$ are finite. We fix such a $\sigma$ for every $m$. Thus $\Delta$, $\sigma$, the nodes $s_i$ and $f_\sigma$ depend on $m$, as do the maps $w_i$ below; we do not indicate this in the notation.

\emph{Step 2: Definition of the approximations.} Since $z(s_i)\in H$ and $\Psi(z(s_i))=f(s_i)<\infty$, (D) provides $w_i\in\Lip_\bc$ with
\begin{equation*}
\|w_i-z(s_i)\|\leq\Delta^2\qquad\text{and}\qquad|\Psi(w_i)-f(s_i)|\leq\Delta\qquad\text{for }i=0,\dots,m-1\,.
\end{equation*}
We set $z_m:=I_\sigma[w_0,\dots,w_{m-1}]$. The function $z_m\colon[0,T]\to H$ is Lipschitz continuous. Since $\Lip_\bc$ is a linear space and $z_m(s)$ is a convex combination of the finitely many maps $w_i$, we have $z_m(s)\in\Lip_\bc$ and $\|\nabla z_m(s)\|_{L^\infty}\leq\max_i\|\nabla w_i\|_{L^\infty}$ for all $s\in[0,T]$. Thus $z_m\in\mathcal Z^\bc$. We verify the properties (i)--(iv) for the sequence $(z_m)$ as $m\to\infty$.

\emph{Step 3: Properties \textup{(i)--(iii)}.} Let $s\in[0,T]$. Since $z_m(s)$ is a convex combination of maps $w_i$ with $|s_i-s|\leq\Delta$, and since $\|w_i-z(s)\|\leq\Delta^2+\omega_z(\Delta)$ for these $i$, we have $\|z_m(s)-z(s)\|\leq\Delta^2+\omega_z(\Delta)$. Hence $z_m\to z$ in $C([0,T];H)$, which gives (i) and (ii).

For (iii), we compare $\partial_tz_m$ with the mean values of $\partial_tz$ between consecutive nodes. For $g\in L^1(0,T;H)$, let $A_mg$ be the function which on each interval $(s_{i-1},s_i)$ equals the mean value of $g$ over this interval, and which vanishes on $(0,s_0)\cup(s_{m-1},T)$. Then $\|A_mg\|_{L^1(0,T;H)}\leq\|g\|_{L^1(0,T;H)}$. If $g\in C([0,T];H)$, then $A_mg\to g$ in $L^1(0,T;H)$, because $A_mg-g$ tends to zero uniformly on $(s_0,s_{m-1})$, is bounded by $\sup\|g\|$ on the complement, and the complement has measure $\Delta$. Since $C([0,T];H)$ is dense in $L^1(0,T;H)$ and the $A_m$ are contractions, $A_mg\to g$ for every $g\in L^1(0,T;H)$.

We apply this with $g=\partial_tz$. On each interval $(s_{i-1},s_i)$ we have, since $\int_{s_{i-1}}^{s_i}\partial_tz\,ds=z(s_i)-z(s_{i-1})$ and $\|w_i-z(s_i)\|\leq\Delta^2$ for all $i$,
\begin{equation*}
\partial_tz_m=\frac{w_i-w_{i-1}}\Delta\,,\qquad A_m\partial_tz=\frac{z(s_i)-z(s_{i-1})}\Delta\,,\qquad\|\partial_tz_m-A_m\partial_tz\|\leq\frac{2\Delta^2}\Delta=2\Delta\,,
\end{equation*}
and both functions vanish on $(0,s_0)\cup(s_{m-1},T)$. Therefore $\|\partial_tz_m-\partial_tz\|_{L^1(0,T;H)}\leq2\Delta T+\|A_m\partial_tz-\partial_tz\|_{L^1(0,T;H)}\to0$.

\emph{Step 4: Property \textup{(iv)}.} By convexity of $\Psi$ and the choice of the $w_i$,
\begin{equation*}
\Psi(z_m(s))\leq I_\sigma[\Psi(w_0),\dots,\Psi(w_{m-1})](s)\leq f_\sigma(s)+\Delta\qquad\text{for all }s\in[0,T]\,.
\end{equation*}
Hence the positive parts satisfy $\int_0^T(\Psi(z_m)-f)^+\,ds\leq\|f_\sigma-f\|_{L^1(0,T)}+\Delta T\leq2\omega_f(\Delta)+\Delta T\to0$. For the negative parts, (i) and the lower semicontinuity of $\Psi$ give $\liminf_m\Psi(z_m(s))\geq f(s)$ for every $s$, so that $(\Psi(z_m(s))-f(s))^-\to0$ whenever $f(s)<\infty$. Moreover, $(\Psi(z_m)-f)^-\leq f+c_0$, because $\Psi\geq-c_0$, and $f+c_0\in L^1(0,T)$. By dominated convergence, $\int_0^T(\Psi(z_m)-f)^-\,ds\to0$. Thus $\Psi\circ z_m\to\Psi\circ z$ in $L^1(0,T)$.
\end{proof}

\begin{thm}\label{thm:stability}
Assume in addition that $\vp$ satisfies \textup{(D)}. Let $u_{0,k}\to u_0$ in $L^2(\Omega;\R^N)$ and $g_k\to g$ in $L^2(0,T;L^2(\Omega;\R^N))$, and let $u_k$ and $u$ be the variational solutions to~\eqref{eq:abstract} with data $(\Phi^\bc_k,u_{0,k},g_k)$ and $(\Phi^\bc,u_0,g)$, respectively. Then
\begin{enumerate}[label=(\alph*)]
\item $u_k(t)\to u(t)$ in $L^2(\Omega;\R^N)$ for every $t\in[0,T]$, and $u_k\to u$ in $L^s(0,T;L^2(\Omega;\R^N))$ for every $s\in[1,\infty)$;
\item $\int_0^t\Phi^\bc_k(u_k(s))\,ds\to\int_0^t\Phi^\bc(u(s))\,ds$ for every $t\in[0,T]$.
\end{enumerate}
\end{thm}

\begin{proof}
We write $\Psi_k:=\Phi^\bc_k$, $\Psi:=\Phi^\bc$, $c_0:=\|\psi\|_{L^1}$, and $\|\cdot\|$ for the norm of $L^2(\Omega;\R^N)$. By Corollary~\ref{cor:lsc}, $\Psi_k$ and $\Psi$ are convex, lower semicontinuous and proper, and by~\eqref{eq:coercive} and~\eqref{eq:coercive-p}, $\Psi_k\geq-c_0$ and $\Psi\geq-c_0$ on $H$. By Theorem~\ref{thm:brezis} and Proposition~\ref{prop:identification}\,(a), the variational solutions $u_k$ and $u$ exist, and by Proposition~\ref{prop:identification}\,(b), they belong to $C([0,T];H)$ and satisfy~\eqref{eq:VI} for every $\tau\in[0,T]$ and every comparison map in $\mathcal K_{\Psi_k}$ and $\mathcal K_\Psi$, respectively.

Steps 1--3 identify the weak$^*$ limit of $(u_k)$ as $u$: we pass to the limit in~\eqref{eq:VI} for regular comparison maps, for which the energies converge by~\eqref{eq:regularcomparison}, and then use Lemma~\ref{lem:timeapprox} and uniqueness. Step 4 upgrades this to strong convergence by testing with time mollifications of $u$ itself.

\emph{Step 1: Energy bound and weak$^*$ limit.} The constant map $z\equiv0$ belongs to $\mathcal K_{\Psi_k}$, and $|\Psi_k(0)|\leq c_0$ by (L$_{q_k}$). We choose $z\equiv0$ in~\eqref{eq:VI} for $u_k$:
\begin{equation}\label{eq:energy-bound}
\frac12\|u_k(\tau)\|^2+\int_0^\tau\Psi_k(u_k)\,dt\leq\frac12\|u_{0,k}\|^2+c_0T+\int_0^\tau(g_k,u_k)\,dt\qquad\text{for all }\tau\in[0,T]\,.
\end{equation}
Since $\Psi_k\geq-c_0$, this gives
\begin{equation*}
\frac12\|u_k(\tau)\|^2\leq\frac12\|u_{0,k}\|^2+2c_0T+\|g_k\|_{L^1(0,T;H)}\sup_{t\in[0,T]}\|u_k(t)\|\qquad\text{for all }\tau\in[0,T]\,.
\end{equation*}
Let $S_k:=\sup_t\|u_k(t)\|$, which is finite since $u_k\in C([0,T];H)$. We take the supremum over $\tau$ and use Young's inequality $\|g_k\|_{L^1(0,T;H)}S_k\leq\|g_k\|_{L^1(0,T;H)}^2+\frac14S_k^2$. This gives $\frac14S_k^2\leq\frac12\|u_{0,k}\|^2+2c_0T+\|g_k\|_{L^1(0,T;H)}^2$. As $(u_{0,k})$ and $(g_k)$ are bounded in $H$ and in $L^2(0,T;H)$, we obtain $\sup_kS_k<\infty$. Then~\eqref{eq:energy-bound} with $\tau=T$ gives $\sup_k\int_0^T\Psi_k(u_k)\,dt<\infty$.

Passing to a subsequence, $u_k\wsto\tilde u$ weakly$^*$ in $L^\infty(0,T;H)$, and in particular $u_k\weakto\tilde u$ weakly in $L^2(0,\tau;H)$ for every $\tau\in(0,T]$. By Theorem~\ref{thm:mosco}\,(b) with $r=2$, $\Psi_k$ converges to $\Psi$ in the sense of Mosco in $H$. This also holds along the subsequence, since (H0)--(H2) are inherited by subsequences, so that Lemma~\ref{lem:moscoconsequences}\,(b) applies. It gives $\int_0^T\Psi(\tilde u)\,dt\leq\liminf_k\int_0^T\Psi_k(u_k)\,dt<\infty$. Since $\Psi\geq-c_0$, we have $\Psi\circ\tilde u\in L^1(0,T)$.

\emph{Step 2: The variational inequality for $\tilde u$ and regular comparison maps.} Let $z\in\mathcal Z^\bc$. Since $\mathcal Z^\bc\subset\mathcal K_{\Psi_k}\cap\mathcal K_\Psi$, the map $z$ is an admissible comparison map for every $u_k$ and for the limit problem. At this stage we only know weak$^*$ convergence of $(u_k)$, which gives no information on $u_k(\tau)$ for fixed $\tau$. We therefore average~\eqref{eq:VI} over short time intervals.

Let $t_0\in(0,T)$ and $\delta\in(0,T-t_0)$. For $\tau\in(t_0,t_0+\delta)$ we have $\int_0^\tau\Psi_k(u_k)\,dt\geq\int_0^{t_0}\Psi_k(u_k)\,dt-c_0\delta$, since $\Psi_k\geq-c_0$. Averaging~\eqref{eq:VI} for $u_k$ over $\tau\in(t_0,t_0+\delta)$, we obtain
\begin{align*}
&\frac1\delta\int_{t_0}^{t_0+\delta}\frac12\|u_k-z\|^2\,d\tau+\int_0^{t_0}\Psi_k(u_k)\,dt\\
&\qquad\leq\frac12\|u_{0,k}-z(0)\|^2+c_0\delta+\frac1\delta\int_{t_0}^{t_0+\delta}\Big(\int_0^\tau\Psi_k(z)\,dt+\int_0^\tau(g_k-\partial_tz,u_k-z)\,dt\Big)\,d\tau\,.
\end{align*}
We let $k\to\infty$ along the subsequence and consider the terms separately.

\emph{Left-hand side.} The first term is convex and continuous in $u_k\in L^2(t_0,t_0+\delta;H)$, hence weakly lower semicontinuous. For the second one, we have $\int_0^{t_0}\Psi(\tilde u)\,dt\leq\liminf_k\int_0^{t_0}\Psi_k(u_k)\,dt$ by Lemma~\ref{lem:moscoconsequences}\,(b).

\emph{Right-hand side.} We have $u_{0,k}\to u_0$ in $H$. By~\eqref{eq:regularcomparison}, $\int_0^\tau\Psi_k(z)\,dt\to\int_0^\tau\Psi(z)\,dt$ uniformly in $\tau$. For the last term, we fix $\tau$ and write
\begin{equation*}
\int_0^\tau(g_k-\partial_tz,u_k-z)\,dt=\int_0^\tau(g_k-g,u_k-z)\,dt+\int_0^\tau(g-\partial_tz,u_k-z)\,dt\,.
\end{equation*}
The first integral tends to zero, since $g_k\to g$ in $L^2(0,T;H)$ and $(u_k)$ is bounded in $L^\infty(0,T;H)$. The second one tends to $\int_0^\tau(g-\partial_tz,\tilde u-z)\,dt$, since $g-\partial_tz\in L^1(0,T;H)$ and $u_k\wsto\tilde u$ weakly$^*$ in $L^\infty(0,T;H)=L^1(0,T;H)^*$. As these integrals are bounded uniformly in $k$ and $\tau$, their averages over $\tau$ converge by dominated convergence.

Altogether,
\begin{align*}
&\frac1\delta\int_{t_0}^{t_0+\delta}\frac12\|\tilde u-z\|^2\,d\tau+\int_0^{t_0}\Psi(\tilde u)\,dt\\
&\qquad\leq\frac12\|u_0-z(0)\|^2+c_0\delta+\frac1\delta\int_{t_0}^{t_0+\delta}\Big(\int_0^\tau\Psi(z)\,dt+\int_0^\tau(g-\partial_tz,\tilde u-z)\,dt\Big)\,d\tau\,.
\end{align*}
We let $\delta\downarrow0$. If $t_0$ is a Lebesgue point of $\tau\mapsto\|\tilde u(\tau)-z(\tau)\|^2$, the first term tends to $\frac12\|\tilde u(t_0)-z(t_0)\|^2$. The inner integrals on the right are continuous in $\tau$, so that their averages converge to their values at $\tau=t_0$. The resulting inequality is~\eqref{eq:VI} for $\tilde u$ at $\tau=t_0$, with initial datum $u_0$ and right-hand side $g$. Since a.e.\ $t_0\in(0,T)$ is a Lebesgue point, the inequality~\eqref{eq:VI} holds for $\tilde u$, for every $z\in\mathcal Z^\bc$ and a.e.\ $\tau\in(0,T)$.

\emph{Step 3: General comparison maps; identification of the limit.} Let $z\in\mathcal K_\Psi$. By Lemma~\ref{lem:timeapprox}, there exist $z_j\in\mathcal Z^\bc$ with the properties (i)--(iv) stated there: $z_j(t)\to z(t)$ in $H$ for every $t$, $\sup_j\sup_t\|z_j(t)\|<\infty$, $\partial_tz_j\to\partial_tz$ in $L^1(0,T;H)$, and $\Psi\circ z_j\to\Psi\circ z$ in $L^1(0,T)$. By Step 2, for a.e.\ $\tau$,~\eqref{eq:VI} holds for $\tilde u$ and every $z_j$. We let $j\to\infty$ for such a $\tau$. By (i), $\|\tilde u(\tau)-z_j(\tau)\|\to\|\tilde u(\tau)-z(\tau)\|$ and $z_j(0)\to z(0)$. By (iv), $\int_0^\tau\Psi(z_j)\,dt\to\int_0^\tau\Psi(z)\,dt$. For the terms with the time derivative, we add and subtract $(\partial_tz,\tilde u-z_j)$ and obtain
\begin{align*}
&\Big|\int_0^\tau\big[(\partial_tz_j,\tilde u-z_j)-(\partial_tz,\tilde u-z)\big]\,dt\Big|\\
&\qquad\leq\|\partial_tz_j-\partial_tz\|_{L^1(0,T;H)}\|\tilde u-z_j\|_{L^\infty(0,T;H)}+\int_0^T\|\partial_tz\|\,\|z_j-z\|\,dt\longrightarrow0\,.
\end{align*}
Here the first term tends to zero by (iii) and (ii), and the second one by (i), (ii) and dominated convergence with the majorant $C\|\partial_tz\|$. In the same way, $\big|\int_0^\tau(g,z-z_j)\,dt\big|\leq\int_0^T\|g\|\,\|z_j-z\|\,dt\to0$, so that $\int_0^\tau(g,\tilde u-z_j)\,dt\to\int_0^\tau(g,\tilde u-z)\,dt$.

Hence~\eqref{eq:VI} holds for $\tilde u$, for every $z\in\mathcal K_\Psi$ and a.e.\ $\tau$. By Step 1, $\tilde u\in L^\infty(0,T;H)$ and $\Psi\circ\tilde u\in L^1(0,T)$, so that $\tilde u$ is a variational solution, and $\tilde u=u$ by Proposition~\ref{prop:identification}\,(c). Since the limit is independent of the subsequence, the whole sequence satisfies $u_k\wsto u$ weakly$^*$ in $L^\infty(0,T;H)$.

\emph{Step 4: Strong convergence and convergence of the energies.} For $\tau=0$ there is nothing to prove, since $u_k(0)=u_{0,k}\to u_0=u(0)$. Fix $\tau\in(0,T]$. For $z\in C([0,T];H)$ and $z'\in\mathcal K_\Psi$ let
\begin{align*}
\mathcal L_k(z)&:=\frac12\|u_k(\tau)-z(\tau)\|^2+\int_0^\tau\Psi_k(u_k)\,dt,\\
\mathcal R(z')&:=\frac12\|u_0-z'(0)\|^2+\int_0^\tau\Psi(z')\,dt+\int_0^\tau(g-\partial_tz',u-z')\,dt\,.
\end{align*}
These are the left-hand side of~\eqref{eq:VI} for $u_k$ and the right-hand side of~\eqref{eq:VI} for the limit problem. Our aim is the inequality $\limsup_k\mathcal L_k(u)\leq\int_0^\tau\Psi(u)\,dt$. Formally, this is $\limsup_k\mathcal L_k(z)\leq\mathcal R(z)$ for $z=u$, in which the first and the last term of $\mathcal R$ vanish. However, $u$ is not known to belong to $W^{1,1}(0,T;H)$, so that it cannot be inserted as a comparison map. We therefore show $\limsup_k\mathcal L_k(z)\leq\mathcal R(z)$ first for $z\in\mathcal Z^\bc$ and then for $z\in\mathcal K_\Psi$, and finally we let $z$ approach $u$ along time mollifications of $u$.

\emph{Dependence of $\mathcal L_k$ on $z$.} When we pass from $\mathcal Z^\bc$ to $\mathcal K_\Psi$, and from $\mathcal K_\Psi$ to $u$, the argument of $\mathcal L_k$ is replaced by a nearby map. For this we use that $\mathcal L_k(z)$ depends on $z$ only through $z(\tau)$. Let $\theta>0$. We have $\frac12\|a+b\|^2\leq\frac{1+\theta}2\|a\|^2+\frac{1+\theta^{-1}}2\|b\|^2$ for $a,b\in H$. We use this with $a:=u_k(\tau)-z'(\tau)$ and $b:=z'(\tau)-z(\tau)$. Moreover, $\int_0^\tau\Psi_k(u_k)\,dt\geq-c_0T$ implies $\int_0^\tau\Psi_k(u_k)\,dt\leq(1+\theta)\int_0^\tau\Psi_k(u_k)\,dt+\theta c_0T$. Adding both inequalities, we have, for all $z,z'\in C([0,T];H)$,
\begin{equation}\label{eq:theta}
\mathcal L_k(z)\leq(1+\theta)\mathcal L_k(z')+\theta c_0T+\frac{1+\theta^{-1}}2\|z(\tau)-z'(\tau)\|^2\,.
\end{equation}

\emph{Regular comparison maps.} Let first $z\in\mathcal Z^\bc\subset\mathcal K_{\Psi_k}\cap\mathcal K_\Psi$. By~\eqref{eq:VI} for $u_k$ at the fixed time $\tau$,
\begin{equation*}
\mathcal L_k(z)\leq\frac12\|u_{0,k}-z(0)\|^2+\int_0^\tau\Psi_k(z)\,dt+\int_0^\tau(g_k-\partial_tz,u_k-z)\,dt\,.
\end{equation*}
By~\eqref{eq:regularcomparison} and the weak$^*$ convergence of the whole sequence $(u_k)$ to $u$, the right-hand side converges to $\mathcal R(z)$, as in Step 2. Hence
\begin{equation}\label{eq:limsup}
\limsup_{k\to\infty}\mathcal L_k(z)\leq\mathcal R(z)\,.
\end{equation}

\emph{General comparison maps.} Let now $z\in\mathcal K_\Psi$ be arbitrary, and let $z_j\in\mathcal Z^\bc$ be as in Step~3. The limits obtained there for the terms on the right-hand side of~\eqref{eq:VI} hold for every $\tau$, and $\tilde u=u$. Hence $\mathcal R(z_j)\to\mathcal R(z)$, and $z_j(\tau)\to z(\tau)$ by property (i). Applying~\eqref{eq:theta} with $z'=z_j$ and~\eqref{eq:limsup} to $z_j$, we find
\begin{equation*}
\limsup_{k\to\infty}\mathcal L_k(z)\leq(1+\theta)\mathcal R(z_j)+\theta c_0T+\frac{1+\theta^{-1}}2\|z(\tau)-z_j(\tau)\|^2\,.
\end{equation*}
Letting first $j\to\infty$ and then $\theta\downarrow0$, we see that~\eqref{eq:limsup} holds for every $z\in\mathcal K_\Psi$.

\emph{Time mollifications of $u$.} As in the proof of Proposition~\ref{prop:identification}, we now choose $h_j\downarrow0$ and $w_j\in D(\Psi)$ such that $w_j\to u_0$ and $h_j\Psi(w_j)^+\to0$, and we set $z^{(j)}:=\mol{u}{h_j}^{w_j}$. By Lemma~\ref{lem:timemollifier}, $z^{(j)}\in\mathcal K_\Psi$ and $\partial_tz^{(j)}=(u-z^{(j)})/h_j$. Hence $(\partial_tz^{(j)},u-z^{(j)})\geq0$, and
\begin{equation*}
\mathcal R(z^{(j)})\leq\frac12\|u_0-w_j\|^2+\int_0^\tau\Psi(z^{(j)})\,dt+\int_0^\tau\big(g,u-z^{(j)}\big)\,dt\,.
\end{equation*}
We let $j\to\infty$. The first term tends to zero. The last one tends to zero, since $z^{(j)}\to u$ in $L^2(0,T;H)$ by Lemma~\ref{lem:timemollifier}\,(b). By Lemma~\ref{lem:timemollifier}\,(c) and dominated convergence,
\begin{equation*}
\limsup_{j\to\infty}\int_0^\tau\Psi(z^{(j)})\,dt\leq\lim_{j\to\infty}\Big(h_j\Psi(w_j)^++\int_0^\tau\big(1-e^{(s-\tau)/h_j}\big)\Psi(u(s))\,ds\Big)=\int_0^\tau\Psi(u)\,dt\,.
\end{equation*}
Hence $\limsup_j\mathcal R(z^{(j)})\leq\int_0^\tau\Psi(u)\,dt$. Since $u\in C([0,T];H)$ and $w_j\to u_0=u(0)$, the second part of Lemma~\ref{lem:timemollifier}\,(b) gives $z^{(j)}(\tau)\to u(\tau)$.

\emph{Conclusion.} Applying~\eqref{eq:theta} with $z=u$ and $z'=z^{(j)}$, and using~\eqref{eq:limsup} for $z^{(j)}$, we obtain
\begin{equation*}
\limsup_{k\to\infty}\mathcal L_k(u)\leq(1+\theta)\mathcal R(z^{(j)})+\theta c_0T+\frac{1+\theta^{-1}}2\|u(\tau)-z^{(j)}(\tau)\|^2\,.
\end{equation*}
Letting $j\to\infty$ and then $\theta\downarrow0$, we arrive at
\begin{equation*}
\limsup_{k\to\infty}\Big(\frac12\|u_k(\tau)-u(\tau)\|^2+\int_0^\tau\Psi_k(u_k)\,dt\Big)\leq\int_0^\tau\Psi(u)\,dt\,.
\end{equation*}
On the other hand, $\liminf_k\int_0^\tau\Psi_k(u_k)\,dt\geq\int_0^\tau\Psi(u)\,dt$ by Lemma~\ref{lem:moscoconsequences}\,(b). Since the first term in the parentheses is nonnegative, both inequalities together give $\int_0^\tau\Psi_k(u_k)\,dt\to\int_0^\tau\Psi(u)\,dt$ and $u_k(\tau)\to u(\tau)$ in $H$. As $\tau\in[0,T]$ was arbitrary, this proves (b) and the first assertion in (a). Since $\sup_k\sup_t\|u_k(t)\|<\infty$, the convergence in $L^s(0,T;H)$ follows by dominated convergence.
\end{proof}

\begin{rem}
The proof of Theorem~\ref{thm:stability} uses maximal monotone operator theory only for the existence of $u_k$ and $u$; Lemma~\ref{lem:moscoconsequences} uses only Moreau--Yosida approximations. The same structure underlies~\cite{BDSS19,Sch19}, where the existence for the approximating problems is established separately, the lower bound is obtained from Reshetnyak's theorem and compactness, and the energy convergence of comparison maps from mollification lemmas, which are replaced here by Lemma~\ref{lem:timeapprox}.
\end{rem}

Attouch's theorem~\cite[Th\'eor\`eme~2.1]{Att78} contains more than Theorem~\ref{thm:attouch}: it also gives convergence of the time derivatives and of the energies.

\begin{cor}\label{cor:attouch}
Under the assumptions of Theorem~\ref{thm:flows}, the following holds.
\begin{enumerate}[label=(\alph*)]
\item $\sqrt t\,\partial_tu_k\to\sqrt t\,\partial_tu$ in $L^2(0,T;L^2(\Omega;\R^N))$, and
\begin{equation*}
\sup_{t\in(0,T]}t\,\big|\Phi^\bc_k(u_k(t))-\Phi^\bc(u(t))\big|\to0\,,\qquad\int_0^T\big|\Phi^\bc_k(u_k)-\Phi^\bc(u)\big|\,dt\to0\,;
\end{equation*}
\item if, in addition, $\Phi^\bc_k(u_{0,k})\to\Phi^\bc(u_0)<\infty$, then $\partial_tu_k\to\partial_tu$ in $L^2(0,T;L^2(\Omega;\R^N))$ and $\Phi^\bc_k(u_k)\to\Phi^\bc(u)$ uniformly on $[0,T]$.
\end{enumerate}
\end{cor}

\begin{proof}
As in the proof of Theorem~\ref{thm:flows}, $\Phi^\bc_k$ converges to $\Phi^\bc$ in the sense of Mosco in $L^2(\Omega;\R^N)$, and $u_k$ and $u$ are the strong solutions. In~\cite[Th\'eor\`eme~2.1]{Att78}, the right-hand sides are assumed to converge in $L^1(0,T;H)$ and, after multiplication by $\sqrt t$, in $L^2(0,T;H)$; both follow from $g_k\to g$ in $L^2(0,T;H)$. Parts~1$^\circ$ and~3$^\circ$ of this theorem give (a) and (b), respectively; part~3$^\circ$ requires in addition the convergence of the initial energies and $g_k\to g$ in $L^2(0,T;H)$.
\end{proof}

By the last assertion of Theorem~\ref{thm:mosco}\,(b) with $r=2$, every $u_0$ with $\Phi^\bc(u_0)<\infty$ admits $u_{0,k}\to u_0$ in $L^2(\Omega;\R^N)$ with $\Phi^\bc_k(u_{0,k})\to\Phi^\bc(u_0)$, as required in~(b).

\subsection*{Acknowledgment}
The author would like to thank Leah Kurki Sch\"atzler (Faculdade de Ci\^encias, Universidade de Lisboa, Portugal) for inspiring discussions.

\subsection*{Declarations}
\emph{Funding.} This research received no specific grant from any funding agency.

\emph{Competing interests.} The author has no competing interests to declare.

\emph{Data availability.} Data sharing is not applicable to this article, as no datasets were generated or analyzed during the current study.

\emph{Use of generative AI.} During the preparation of this manuscript, the author used Claude (Anthropic) to assist with literature searches, with drafting and editing parts of the text, the proofs and the \LaTeX{} source, and with checking proofs and references. The main ideas of this work are the author's own. The author reviewed and edited all content and takes full responsibility for the content of the publication.


\begin{thebibliography}{10}

\bibitem{AV94}
R.~Acar and C.~R. Vogel.
\newblock Analysis of bounded variation penalty methods for ill-posed problems.
\newblock {\em Inverse Problems}, 10(6):1217--1229, 1994.

\bibitem{ABF03}
E.~Acerbi, G.~Bouchitt{\'e}, and I.~Fonseca.
\newblock Relaxation of convex functionals: the gap problem.
\newblock {\em Ann. Inst. H. Poincar\'e Anal. Non Lin\'eaire}, 20(3):359--390,
  2003.

\bibitem{AF03}
R.~A. Adams and J.~J.~F. Fournier.
\newblock {\em Sobolev spaces}, volume 140 of {\em Pure and Applied
  Mathematics}.
\newblock Elsevier/Academic Press, Amsterdam, second edition, 2003.

\bibitem{AFP00}
L.~Ambrosio, N.~Fusco, and D.~Pallara.
\newblock {\em Functions of bounded variation and free discontinuity problems}.
\newblock Oxford Mathematical Monographs. The Clarendon Press, Oxford
  University Press, New York, 2000.

\bibitem{ABCM01a}
F.~Andreu, C.~Ballester, V.~Caselles, and J.~M. Maz{\'o}n.
\newblock The {D}irichlet problem for the total variation flow.
\newblock {\em J. Funct. Anal.}, 180(2):347--403, 2001.

\bibitem{ABCM01b}
F.~Andreu, C.~Ballester, V.~Caselles, and J.~M. Maz{\'o}n.
\newblock Minimizing total variation flow.
\newblock {\em Differential Integral Equations}, 14(3):321--360, 2001.

\bibitem{ACM04}
F.~Andreu-Vaillo, V.~Caselles, and J.~M. Maz{\'o}n.
\newblock {\em Parabolic quasilinear equations minimizing linear growth
  functionals}, volume 223 of {\em Progress in Mathematics}.
\newblock Birkh{\"a}user Verlag, Basel, 2004.

\bibitem{Anz83}
G.~Anzellotti.
\newblock Pairings between measures and bounded functions and compensated
  compactness.
\newblock {\em Ann. Mat. Pura Appl. (4)}, 135(1):293--318, 1983.

\bibitem{Anz86}
G.~Anzellotti.
\newblock On the minima of functionals with linear growth.
\newblock {\em Rend. Sem. Mat. Univ. Padova}, 75:91--110, 1986.

\bibitem{Att78}
H.~Attouch.
\newblock Convergence de fonctionnelles convexes.
\newblock In {\em Journ{\'e}es d'{A}nalyse {N}on {L}in{\'e}aire ({P}roc.
  {C}onf., {B}esan{\c{c}}on, 1977)}, volume 665 of {\em Lecture Notes in
  Math.}, pages 1--40. Springer, Berlin, 1978.

\bibitem{Att84}
H.~Attouch.
\newblock {\em Variational convergence for functions and operators}.
\newblock Applicable Mathematics Series. Pitman (Advanced Publishing Program),
  Boston, MA, 1984.

\bibitem{BDS20}
A.~K. Balci, L.~Diening, and M.~Surnachev.
\newblock New examples on {L}avrentiev gap using fractals.
\newblock {\em Calc. Var. Partial Differential Equations}, 59(5):Art. 180,
  2020.

\bibitem{BOS22}
A.~K. Balci, C.~Ortner, and J.~Storn.
\newblock Crouzeix--{R}aviart finite element method for non-autonomous
  variational problems with {L}avrentiev gap.
\newblock {\em Numer. Math.}, 151(4):779--805, 2022.

\bibitem{BNS14}
S.~Bartels, R.~H. Nochetto, and A.~J. Salgado.
\newblock Discrete total variation flows without regularization.
\newblock {\em SIAM J. Numer. Anal.}, 52(1):363--385, 2014.

\bibitem{BS15}
L.~Beck and T.~Schmidt.
\newblock Convex duality and uniqueness for {BV}-minimizers.
\newblock {\em J. Funct. Anal.}, 268(10):3061--3107, 2015.

\bibitem{BCN02}
G.~Bellettini, V.~Caselles, and M.~Novaga.
\newblock The total variation flow in {$\mathbb{R}^N$}.
\newblock {\em J. Differential Equations}, 184(2):475--525, 2002.

\bibitem{Bil03}
M.~Bildhauer.
\newblock {\em Convex variational problems. {L}inear, nearly linear and
  anisotropic growth conditions}, volume 1818 of {\em Lecture Notes in Math.}
\newblock Springer, Berlin, 2003.

\bibitem{BC98}
P.~Blomgren and T.~F. Chan.
\newblock Color {TV}: total variation methods for restoration of vector-valued
  images.
\newblock {\em IEEE Trans. Image Process.}, 7(3):304--309, 1998.

\bibitem{BDM13}
V.~B{\"o}gelein, F.~Duzaar, and P.~Marcellini.
\newblock Parabolic systems with {$p,q$}-growth: a variational approach.
\newblock {\em Arch. Ration. Mech. Anal.}, 210(1):219--267, 2013.

\bibitem{BDM14}
V.~B{\"o}gelein, F.~Duzaar, and P.~Marcellini.
\newblock Existence of evolutionary variational solutions via the calculus of
  variations.
\newblock {\em J. Differential Equations}, 256(12):3912--3942, 2014.

\bibitem{BDM15}
V.~B{\"o}gelein, F.~Duzaar, and P.~Marcellini.
\newblock A time dependent variational approach to image restoration.
\newblock {\em SIAM J. Imaging Sci.}, 8(2):968--1006, 2015.

\bibitem{BDSS19}
V.~B{\"o}gelein, F.~Duzaar, L.~Sch{\"a}tzler, and C.~Scheven.
\newblock Existence for evolutionary problems with linear growth by stability
  methods.
\newblock {\em J. Differential Equations}, 266(11):7709--7748, 2019.

\bibitem{BDS16}
V.~B{\"o}gelein, F.~Duzaar, and C.~Scheven.
\newblock The total variation flow with time dependent boundary values.
\newblock {\em Calc. Var. Partial Differential Equations}, 55(4):Art. 108,
  2016.

\bibitem{Bor25}
M.~Borowski.
\newblock Smoothness of weight sharply discards {L}avrentiev's gap for double
  phase functionals, 2025.
\newblock Preprint, pp.~1--22, \url{https://arxiv.org/abs/2509.06567}.

\bibitem{BBCLM}
M.~Borowski, P.~Bousquet, I.~Chlebicka, B.~Lledos, and B.~Miasojedow.
\newblock Discarding {L}avrentiev's gap in non-autonomous and non-convex
  variational problems.
\newblock {\em Ann. Sc. Norm. Super. Pisa Cl. Sci. (5)}, 2026.
\newblock Published online, DOI 10.2422/2036-2145.202601\_014.

\bibitem{BCDM24}
M.~Borowski, I.~Chlebicka, F.~De~Filippis, and B.~Miasojedow.
\newblock Absence and presence of {L}avrentiev's phenomenon for double phase
  functionals upon every choice of exponents.
\newblock {\em Calc. Var. Partial Differential Equations}, 63(2):Art. 35, 2024.

\bibitem{Bou87}
G.~Bouchitt{\'e}.
\newblock Convergence et relaxation de fonctionnelles du calcul des variations
  {\`a} croissance lin{\'e}aire. {A}pplication {\`a} l'homog{\'e}n{\'e}isation
  en plasticit{\'e}.
\newblock {\em Ann. Fac. Sci. Toulouse Math. (5)}, 8(1):7--36, 1986/87.

\bibitem{Bou23}
P.~Bousquet.
\newblock Non occurence of the {L}avrentiev gap for multidimensional autonomous
  problems.
\newblock {\em Ann. Sc. Norm. Super. Pisa Cl. Sci. (5)}, 24(3):1611--1670,
  2023.

\bibitem{Bre73}
H.~Brezis.
\newblock {\em Op{\'e}rateurs maximaux monotones et semi-groupes de
  contractions dans les espaces de {H}ilbert}, volume~5 of {\em North-Holland
  Mathematics Studies}.
\newblock North-Holland Publishing Co., Amsterdam-London, 1973.

\bibitem{Bre11}
H.~Brezis.
\newblock {\em Functional analysis, {S}obolev spaces and partial differential
  equations}.
\newblock Universitext. Springer, New York, 2011.

\bibitem{BGS22}
M.~Bul{\'\i}{\v{c}}ek, P.~Gwiazda, and J.~Skrzeczkowski.
\newblock On a range of exponents for absence of {L}avrentiev phenomenon for
  double phase functionals.
\newblock {\em Arch. Ration. Mech. Anal.}, 246(1):209--240, 2022.

\bibitem{But89}
G.~Buttazzo.
\newblock {\em Semicontinuity, relaxation and integral representation in the
  calculus of variations}, volume 207 of {\em Pitman Research Notes in
  Mathematics Series}.
\newblock Longman Scientific \& Technical, Harlow, 1989.

\bibitem{BM92}
G.~Buttazzo and V.~J. Mizel.
\newblock Interpretation of the {L}avrentiev phenomenon by relaxation.
\newblock {\em J. Funct. Anal.}, 110(2):434--460, 1992.

\bibitem{BJK26}
S.-S. Byun, H.~Jung, and H.~Kim.
\newblock Absence of the {L}avrentiev phenomenon for generalized double-phase
  functionals with variable matrix weights.
\newblock {\em Proc. Amer. Math. Soc.}, 154(6):2509--2518, 2026.

\bibitem{CCCNP10}
A.~Chambolle, V.~Caselles, D.~Cremers, M.~Novaga, and T.~Pock.
\newblock An introduction to total variation for image analysis.
\newblock In M.~Fornasier, editor, {\em Theoretical Foundations and Numerical
  Methods for Sparse Recovery}, volume~9 of {\em Radon Ser. Comput. Appl.
  Math.}, pages 263--340. Walter de Gruyter, Berlin, 2010.

\bibitem{CL97}
A.~Chambolle and P.-L. Lions.
\newblock Image recovery via total variation minimization and related problems.
\newblock {\em Numer. Math.}, 76(2):167--188, 1997.

\bibitem{CP16}
A.~Chambolle and T.~Pock.
\newblock An introduction to continuous optimization for imaging.
\newblock {\em Acta Numer.}, 25:161--319, 2016.

\bibitem{CGZG19}
I.~Chlebicka, P.~Gwiazda, and A.~Zatorska-Goldstein.
\newblock Parabolic equation in time and space dependent anisotropic
  {M}usielak--{O}rlicz spaces in absence of {L}avrentiev's phenomenon.
\newblock {\em Ann. Inst. H. Poincar\'e C Anal. Non Lin\'eaire},
  36(5):1431--1465, 2019.

\bibitem{CT12}
I.~Ciotir and J.~M. T{\"o}lle.
\newblock Convergence of invariant measures for singular stochastic diffusion
  equations.
\newblock {\em Stochastic Process. Appl.}, 122(4):1998--2017, 2012.

\bibitem{CT13}
I.~Ciotir and J.~M. T{\"o}lle.
\newblock Corrigendum to ``{C}onvergence of invariant measures for singular
  stochastic diffusion equations''.
\newblock {\em Stochastic Process. Appl.}, 123(3):1178--1181, 2013.

\bibitem{DM80}
G.~Dal~Maso.
\newblock Integral representation on {${\rm BV}(\Omega)$} of {$\Gamma$}-limits
  of variational integrals.
\newblock {\em Manuscripta Math.}, 30(4):387--416, 1979/80.

\bibitem{DM93}
G.~Dal~Maso.
\newblock {\em An introduction to {$\Gamma$}-convergence}, volume~8 of {\em
  Progress in Nonlinear Differential Equations and their Applications}.
\newblock Birkh{\"a}user Boston, Inc., Boston, MA, 1993.

\bibitem{DSV16}
J.~C. De~los Reyes, C.-B. Sch{\"o}nlieb, and T.~Valkonen.
\newblock The structure of optimal parameters for image restoration problems.
\newblock {\em J. Math. Anal. Appl.}, 434(1):464--500, 2016.

\bibitem{DT84}
F.~Demengel and R.~Temam.
\newblock Convex functions of a measure and applications.
\newblock {\em Indiana Univ. Math. J.}, 33(5):673--709, 1984.

\bibitem{DHR11}
Y.~Dong, M.~Hinterm{\"u}ller, and M.~M. Rincon-Camacho.
\newblock Automated regularization parameter selection in multi-scale total
  variation models for image restoration.
\newblock {\em J. Math. Imaging Vision}, 40(1):82--104, 2011.

\bibitem{EHH24}
M.~Eleuteri, P.~Harjulehto, and P.~H{\"a}st{\"o}.
\newblock Minimizers of abstract generalized {O}rlicz--bounded variation
  energy.
\newblock {\em Math. Methods Appl. Sci.}, 47(15):11795--11809, 2024.

\bibitem{ELM04}
L.~Esposito, F.~Leonetti, and G.~Mingione.
\newblock Sharp regularity for functionals with {$(p,q)$} growth.
\newblock {\em J. Differential Equations}, 204(1):5--55, 2004.

\bibitem{FP03}
X.~Feng and A.~Prohl.
\newblock Analysis of total variation flow and its finite element
  approximations.
\newblock {\em ESAIM Math. Model. Numer. Anal.}, 37(3):533--556, 2003.

\bibitem{FvOP05}
X.~Feng, M.~von Oehsen, and A.~Prohl.
\newblock Rate of convergence of regularization procedures and finite element
  approximations for the total variation flow.
\newblock {\em Numer. Math.}, 100(3):441--456, 2005.

\bibitem{FM93}
I.~Fonseca and S.~M{\"u}ller.
\newblock Relaxation of quasiconvex functionals in {${\rm
  BV}(\Omega,\mathbb{R}^p)$} for integrands {$f(x,u,\nabla u)$}.
\newblock {\em Arch. Ration. Mech. Anal.}, 123(1):1--49, 1993.

\bibitem{FHKM14}
Y.~Fujishima, J.~Habermann, J.~Kinnunen, and M.~Masson.
\newblock Stability for parabolic quasiminimizers.
\newblock {\em Potential Anal.}, 41(3):983--1004, 2014.

\bibitem{GT16}
B.~Gess and J.~M. T{\"o}lle.
\newblock Stability of solutions to stochastic partial differential equations.
\newblock {\em J. Differential Equations}, 260(6):4973--5025, 2016.

\bibitem{GK19}
U.~Gianazza and C.~Klaus.
\newblock {$p$}-parabolic approximation of total variation flow solutions.
\newblock {\em Indiana Univ. Math. J.}, 68(5):1519--1550, 2019.

\bibitem{GMS79}
M.~Giaquinta, G.~Modica, and J.~Sou{\v{c}}ek.
\newblock Functionals with linear growth in the calculus of variations. {I}.
\newblock {\em Comment. Math. Univ. Carolin.}, 20(1):143--156, 1979.

\bibitem{Giu84}
E.~Giusti.
\newblock {\em Minimal surfaces and functions of bounded variation}, volume~80
  of {\em Monographs in Mathematics}.
\newblock Birkh{\"a}user Verlag, Basel, 1984.

\bibitem{GS64}
C.~Goffman and J.~Serrin.
\newblock Sublinear functions of measures and variational integrals.
\newblock {\em Duke Math. J.}, 31(1):159--178, 1964.

\bibitem{HZ94}
R.~Hardt and X.~Zhou.
\newblock An evolution problem for linear growth functionals.
\newblock {\em Comm. Partial Differential Equations}, 19(11--12):1879--1907,
  1994.

\bibitem{HH21}
P.~Harjulehto and P.~H{\"a}st{\"o}.
\newblock Double phase image restoration.
\newblock {\em J. Math. Anal. Appl.}, 501(1):Art. 123832, 2021.

\bibitem{HR17}
M.~Hinterm{\"u}ller and C.~N. Rautenberg.
\newblock Optimal selection of the regularization function in a weighted total
  variation model. {P}art {I}: {M}odelling and theory.
\newblock {\em J. Math. Imaging Vision}, 59(3):498--514, 2017.

\bibitem{HRWL17}
M.~Hinterm{\"u}ller, C.~N. Rautenberg, T.~Wu, and A.~Langer.
\newblock Optimal selection of the regularization function in a weighted total
  variation model. {P}art {II}: {A}lgorithm, its analysis and numerical tests.
\newblock {\em J. Math. Imaging Vision}, 59(3):515--533, 2017.

\bibitem{HS06}
M.~Hinterm{\"u}ller and G.~Stadler.
\newblock An infeasible primal-dual algorithm for total bounded variation-based
  inf-convolution-type image restoration.
\newblock {\em SIAM J. Sci. Comput.}, 28(1):1--23, 2006.

\bibitem{Jes23}
M.~Jesenko.
\newblock Closure result for {$\Gamma$}-limits of functionals with linear
  growth.
\newblock {\em Ann. Mat. Pura Appl. (4)}, 202(5):2333--2343, 2023.

\bibitem{JS14}
M.~Jesenko and B.~Schmidt.
\newblock Closure and commutability results for {$\Gamma$}-limits and the
  geometric linearization and homogenization of multiwell energy functionals.
\newblock {\em SIAM J. Math. Anal.}, 46(4):2525--2553, 2014.

\bibitem{JDT76}
J.-L. Joly and F.~de~Th{\'e}lin.
\newblock Convergence of convex integrals in {$\mathcal{L}^p$} spaces.
\newblock {\em J. Math. Anal. Appl.}, 54(1):230--244, 1976.

\bibitem{Juu05}
P.~Juutinen.
\newblock {$p$}-harmonic approximation of functions of least gradient.
\newblock {\em Indiana Univ. Math. J.}, 54(4):1015--1030, 2005.

\bibitem{KKO26}
B.~Kim, Y.~Kim, and J.~Oh.
\newblock Absence of the {L}avrentiev phenomenon for parabolic double phase
  problems, 2026.
\newblock Preprint, pp.~1--17, \url{https://arxiv.org/abs/2603.14235}.

\bibitem{KP10}
J.~Kinnunen and M.~Parviainen.
\newblock Stability for degenerate parabolic equations.
\newblock {\em Adv. Calc. Var.}, 3(1):29--48, 2010.

\bibitem{KS22}
J.~Kinnunen and C.~Scheven.
\newblock On the definition of solution to the total variation flow.
\newblock {\em Calc. Var. Partial Differential Equations}, 61(1):Art. 40, 2022.

\bibitem{KRS25}
L.~Koch, M.~Ruf, and M.~Sch{\"a}ffner.
\newblock On the {L}avrentiev gap for convex, vectorial integral functionals.
\newblock {\em J. Funct. Anal.}, 288(5):Art. 110793, 2025.

\bibitem{KR10a}
J.~Kristensen and F.~Rindler.
\newblock Characterization of generalized gradient {Y}oung measures generated
  by sequences in {$W^{1,1}$} and {BV}.
\newblock {\em Arch. Ration. Mech. Anal.}, 197(2):539--598, 2010.

\bibitem{KR10b}
J.~Kristensen and F.~Rindler.
\newblock Relaxation of signed integral functionals in {BV}.
\newblock {\em Calc. Var. Partial Differential Equations}, 37(1--2):29--62,
  2010.

\bibitem{KR12}
J.~Kristensen and F.~Rindler.
\newblock Erratum to: {C}haracterization of generalized gradient {Y}oung
  measures generated by sequences in {$W^{1,1}$} and {BV}.
\newblock {\em Arch. Ration. Mech. Anal.}, 203(2):693--700, 2012.

\bibitem{KP13}
K.~Kunisch and T.~Pock.
\newblock A bilevel optimization approach for parameter learning in variational
  models.
\newblock {\em SIAM J. Imaging Sci.}, 6(2):938--983, 2013.

\bibitem{Lav27}
M.~Lavrentieff.
\newblock Sur quelques probl{\`e}mes du calcul des variations.
\newblock {\em Ann. Mat. Pura Appl. (4)}, 4(1):7--28, 1927.

\bibitem{LT78}
A.~Lichnewsky and R.~Temam.
\newblock Pseudosolutions of the time-dependent minimal surface problem.
\newblock {\em J. Differential Equations}, 30(3):340--364, 1978.

\bibitem{LP15}
T.~Lukkari and M.~Parviainen.
\newblock Stability of degenerate parabolic {C}auchy problems.
\newblock {\em Commun. Pure Appl. Anal.}, 14(1):201--216, 2015.

\bibitem{Mar86}
P.~Marcellini.
\newblock On the definition and the lower semicontinuity of certain quasiconvex
  integrals.
\newblock {\em Ann. Inst. H. Poincar\'e Anal. Non Lin\'eaire}, 3(5):391--409,
  1986.

\bibitem{MRS14}
J.~M. Maz{\'o}n, J.~D. Rossi, and S.~Segura~de Le{\'o}n.
\newblock Functions of least gradient and 1-harmonic functions.
\newblock {\em Indiana Univ. Math. J.}, 63(4):1067--1084, 2014.

\bibitem{Mey26}
D.~Meyer.
\newblock Total {$\mathbb{A}$}-variation flows.
\newblock {\em Ann. Mat. Pura Appl. (4)}, 205(5):2819--2856, 2026.

\bibitem{MR21}
G.~Mingione and V.~R{\u{a}}dulescu.
\newblock Recent developments in problems with nonstandard growth and
  nonuniform ellipticity.
\newblock {\em J. Math. Anal. Appl.}, 501(1):Art. 125197, 2021.

\bibitem{MSW17}
S.~Moll, K.~Shirakawa, and H.~Watanabe.
\newblock Energy dissipative solutions to the {K}obayashi--{W}arren--{C}arter
  system.
\newblock {\em Nonlinearity}, 30(7):2752--2784, 2017.

\bibitem{Mos69}
U.~Mosco.
\newblock Convergence of convex sets and of solutions of variational
  inequalities.
\newblock {\em Adv. Math.}, 3(4):510--585, 1969.

\bibitem{Res68}
{\relax Yu}.~G. Reshetnyak.
\newblock Weak convergence of completely additive vector functions on a set.
\newblock {\em Siberian Math. J.}, 9(6):1039--1045, 1968.

\bibitem{Rin11}
F.~Rindler.
\newblock {\em Lower semicontinuity and {Y}oung measures for integral
  functionals with linear growth}.
\newblock PhD thesis, University of Oxford, 2011.

\bibitem{Roc70}
R.~T. Rockafellar.
\newblock {\em Convex analysis}, volume~28 of {\em Princeton Mathematical
  Series}.
\newblock Princeton University Press, Princeton, NJ, 1970.

\bibitem{ROF92}
L.~I. Rudin, S.~Osher, and E.~Fatemi.
\newblock Nonlinear total variation based noise removal algorithms.
\newblock {\em Phys. D}, 60(1--4):259--268, 1992.

\bibitem{Sch19}
L.~Sch{\"a}tzler.
\newblock Existence for evolutionary {N}eumann problems with linear growth by
  stability results.
\newblock {\em Ann. Acad. Sci. Fenn. Math.}, 44(2):1055--1092, 2019.

\bibitem{Sch15}
T.~Schmidt.
\newblock Strict interior approximation of sets of finite perimeter and
  functions of bounded variation.
\newblock {\em Proc. Amer. Math. Soc.}, 143(5):2069--2084, 2015.

\bibitem{SW15}
S.~Segura~de Le{\'o}n and C.~M. Webler.
\newblock Global existence and uniqueness for the inhomogeneous 1-{L}aplace
  evolution equation.
\newblock {\em NoDEA Nonlinear Differential Equations Appl.}, 22(5):1213--1246,
  2015.

\bibitem{Sin16}
T.~Singer.
\newblock Existence of weak solutions of parabolic systems with {$p,q$}-growth.
\newblock {\em Manuscripta Math.}, 151(1--2):87--112, 2016.

\bibitem{SS11}
E.~Spadaro and U.~Stefanelli.
\newblock A variational view at the time-dependent minimal surface equation.
\newblock {\em J. Evol. Equ.}, 11(4):793--809, 2011.

\bibitem{SWBMW04}
G.~Steidl, J.~Weickert, T.~Brox, P.~Mr{\'a}zek, and M.~Welk.
\newblock On the equivalence of soft wavelet shrinkage, total variation
  diffusion, total variation regularization, and {SIDE}s.
\newblock {\em SIAM J. Numer. Anal.}, 42(2):686--713, 2004.

\bibitem{SC03}
D.~Strong and T.~Chan.
\newblock Edge-preserving and scale-dependent properties of total variation
  regularization.
\newblock {\em Inverse Problems}, 19(6):S165--S187, 2003.

\bibitem{Toe26}
J.~M. T{\"o}lle.
\newblock Convergence of solutions to the $p$-{L}aplace evolution equation as
  $p$ goes to $1$.
\newblock In {\em Topics on Irregular Stochastic Analysis ({W}orkshop on
  {I}rregular {S}tochastic {A}nalysis, {C}ortona, 23--27 {J}une 2025)},
  Springer INdAM Series. Springer, 2026.
\newblock To appear, pp.~1--12, \url{https://arxiv.org/abs/1103.0229}.

\bibitem{CDS17}
C.~Van~Chung, J.~C. De~los Reyes, and C.-B. Sch{\"o}nlieb.
\newblock Learning optimal spatially-dependent regularization parameters in
  total variation image denoising.
\newblock {\em Inverse Problems}, 33(7):Art. 074005, 2017.

\bibitem{VO96}
C.~R. Vogel and M.~E. Oman.
\newblock Iterative methods for total variation denoising.
\newblock {\em SIAM J. Sci. Comput.}, 17(1):227--238, 1996.

\bibitem{Zhi87}
V.~V. Zhikov.
\newblock Averaging of functionals of the calculus of variations and elasticity
  theory.
\newblock {\em Math. USSR-Izv.}, 29(1):33--66, 1987.

\end{thebibliography}
\end{document}